\documentclass{article}

\usepackage[margin=1in]{geometry}
\usepackage[T1]{fontenc}
\usepackage[utf8]{inputenc}

\usepackage{amsmath,amssymb,amsthm}
\usepackage{bm,booktabs}
\usepackage{algorithm,algpseudocode}
\usepackage{graphicx,caption}

\usepackage[square,numbers]{natbib}
\usepackage{xcolor}
\usepackage{hyperref}
\hypersetup{
  CJKbookmarks=true,
  bookmarksnumbered=true,
  bookmarksopen=true,
  colorlinks=true,
  urlcolor=blue,
  linkcolor=blue,
  citecolor=red,
  anchorcolor=red
}

\def\R{\mathbb{R}}

\def\P{\mathbb{P}}
\def\E{\mathbb{E}}
\def\bN{\mathbb{N}}
\def\N{\mathcal{N}}
\def\cA{\mathcal{A}}
\def\cE{\mathcal{E}}
\def\cF{\mathcal{F}}
\def\cG{\mathcal{G}}
\def\cH{\mathcal{H}}
\def\cI{\mathcal{I}}

\def\cL{\mathcal{L}}
\def\cP{\mathcal{P}}

\def\eps{\varepsilon}
\def\d{\mathrm{d}}
\def\II{I\!I}
\def\III{I\!I\!I}
\DeclareMathOperator{\Var}{Var}
\DeclareMathOperator{\mmse}{\mathsf{mmse}}
\DeclareMathOperator{\SURE}{\mathsf{SURE}}
\DeclareMathOperator{\subExp}{\mathsf{subExp}}
\DeclareMathOperator{\Reg}{\mathsf{Reg}}
\DeclareMathOperator{\TotReg}{\mathsf{TotReg}}
\DeclareMathOperator{\Poi}{Poi}

\DeclareMathOperator{\Bayes}{\mathsf{Bayes}}
\DeclareMathOperator{\Rob}{\mathsf{Robbins}}
\DeclareMathOperator{\mono}{\mathsf{mono}}
\DeclareMathOperator*{\argmin}{arg\,min}
\newcommand{\Unif}{\text{\rm Unif}}
\newcommand{\pnorm}[2]{\lVert #1\rVert_{#2}}
\newcommand{\bigpnorm}[2]{\big\lVert#1\big\rVert_{#2}}
\newcommand{\floor}[1]{\left\lfloor{#1} \right\rfloor}
\newcommand{\ceil}[1]{\left\lceil{#1} \right\rceil}

\numberwithin{equation}{section}

\theoremstyle{plain}
\newtheorem{thm}{Theorem}[section]
\newtheorem{lemma}[thm]{Lemma}
\newtheorem{remark}[thm]{Remark}
\newtheorem{corollary}[thm]{Corollary}
\newtheorem{proposition}[thm]{Proposition}

\title{Poisson empirical Bayes via Stein's unbiased risk estimation}
\author{Xander Brick \quad  Yanjun Han \quad Uriel Mart\'inez Le\'on \quad Yandi Shen}

\begin{document}
\maketitle

\begin{abstract}
We study empirical Bayes estimation of Poisson means under squared error loss, where the goal is to approximate the Bayes rule under an unknown prior from the observed counts. We develop a unified approach based on empirical risk minimization, in which the estimator minimizes a Poisson analogue of Stein's unbiased risk estimate (SURE) over a class of decision rules that encodes structural properties of the Bayes rule. We establish general regret bounds for such SURE-based estimators and use them to study how the complexity of this class affects the regret. As a proof of concept, we consider three classes, imposing boundedness, monotonicity, and Bayes form, respectively. For compactly supported and subexponential priors, all three estimators attain the minimax regret rate. For priors with a bounded $p$th moment with $p>1$, a regularized Bayes-form estimator attains the minimax rate up to logarithmic factors, without knowledge of $p$ or the moment bound, and its regret is polynomially smaller than that of the monotone estimator for uniform priors on intervals growing with the sample size. Corresponding bounds hold in the compound decision setting, where we also prove that Robbins' classical estimator attains the minimax regret rate for bounded means without clipping. 
\end{abstract}

\setcounter{tocdepth}{2}
\tableofcontents

\section{Introduction}\label{sec:Introduction}

Many estimation problems involve a large number of parameters, with little information available about each of them. The empirical Bayes (EB) approach, introduced by Robbins \cite{Robbins56}, models the parameters as independent draws from an unknown prior and asks how well the Bayes rule under this prior can be approximated using the observations alone. It is closely related to his earlier theory of compound decisions \cite{neyman_asymptotically_1951}, in which the parameters are fixed and the benchmark is the best rule that is applied separately to each observation: the average risk of such a rule equals its Bayes risk under the empirical distribution of the parameters \cite{zhang_compound_2003}. In this paper, we study both formulations for one of Robbins' original examples, the estimation of Poisson means, and develop a unified approach to constructing and analyzing estimators through empirical risk minimization.

We begin with the EB formulation. Let $\theta_1,\ldots,\theta_n$ be independent draws from an unknown prior $G_\star$ on $\R_+$ and, given these means, let $Y_i\sim\Poi(\theta_i)$ be independent counts; we write $(\theta,Y)$ for a generic such pair. For a prior $G$ on $\R_+$, let $\E_G$ denote the expectation when the means are drawn from $G$, and let
\begin{align*}
f_G(y) := \int_{\R_+}e^{-\theta}\frac{\theta^y}{y!}\,G(\d\theta), \qquad y\in\bN,
\end{align*}
be the marginal probability mass function (pmf) of $Y$. Under squared error loss, the risk of a decision rule $f:\bN\to\R_+$ is
\begin{align}\label{eq:Bayes-Risk}
\E_G\big(f(Y)-\theta\big)^2 = \E_G\Big[f^2(Y)-2\theta f(Y)+\theta^2\Big],
\end{align}
which is minimized by the Bayes rule, that is, the posterior mean
\begin{align}\label{eq:bayes_estimator}
\theta_G(y) := \E_G\big[\theta\mid Y=y\big] = (y+1)\frac{f_G(y+1)}{f_G(y)}.
\end{align}
We denote the risk of $\theta_G$ by $\mmse(G)$.

Since the prior $G_\star$ is unknown, the Bayes rule $\theta_{G_\star}$ is not available, and a natural measure of the performance of an estimator is its regret, defined as its excess risk over that of $\theta_{G_\star}$. More precisely, let $\widehat f=\widehat f(\cdot;Y^n)$ denote a decision rule constructed from the observed sample $Y^n=(Y_1,\ldots,Y_n)$, and let $(\theta,Y)$ be an independent test pair drawn from the same model. Provided that $\mmse(G_\star)<\infty$, the EB regret of $\widehat f$ is defined as
\begin{align}\label{eq:EB_regret}
\Reg(\widehat f; G_\star) := \E_{G_\star}\big[\big(\widehat f(Y) - \theta\big)^2\big] - \mmse(G_\star) = \E_{G_\star}\big[\big(\widehat f(Y) - \theta_{G_\star}(Y)\big)^2\big].
\end{align}

The form of the Bayes rule \eqref{eq:bayes_estimator} suggests two classical approaches to EB estimation, termed $f$-modeling and $g$-modeling by Efron \cite{efron2014two}. In $f$-modeling, one estimates the marginal pmf $f_{G_\star}$ and substitutes the estimate into \eqref{eq:bayes_estimator}; Robbins' classical estimator \cite{Robbins56} uses the empirical distribution of the observed counts, and later variants smooth it or make it monotone \cite{maritz1969empirical,vanhouwelingen1977monotonizing,brown2013poisson}. In $g$-modeling, one constructs an estimate $\widehat G$ of the prior $G_\star$ and applies the Bayes rule $\theta_{\widehat G}$; a canonical example is the nonparametric maximum likelihood estimator (NPMLE) \cite{kiefer1956consistency,laird1978nonparametric,jiang2009general}, which belongs to the family of minimum-distance estimators \cite{jana_optimal_2025}. In the Poisson model, $g$-modeling is therefore a special case of $f$-modeling, in which the estimated marginal is restricted to Poisson mixtures and the resulting rule is itself a Bayes rule. For compactly supported and subexponential priors, this additional structure does not improve the rate of regret, as Robbins' estimator and several minimum-distance estimators all attain the minimax rates \cite{polyanskiy2021sharp,jana_optimal_2025}. In contrast, for heavy-tailed priors with a bounded $p$th moment, a regularized NPMLE is rate optimal up to logarithmic factors, whereas Robbins' estimator is suboptimal by a polynomial factor \cite{shen2022empirical}.

Both approaches estimate $\theta_{G_\star}$ through a distribution, the marginal or the prior, and differ in how much of the structure of a Bayes rule the resulting estimator inherits. In this paper, we take a complementary route and impose the structure on the decision rule itself. Our starting point is Stein's unbiased risk estimate (SURE) for normal means \cite{stein1981estimation}, a classical idea that has since been widely used to select estimators and tuning parameters \cite{donoho1995adapting,efron2004estimation,xie2012sure}. In the Poisson model, its analogue follows from the identity \cite[Equation~(5.1)]{hudson1978natural}
\begin{align*}
\E_G\big[\theta f(Y)\big]=\E_G\big[Yf(Y-1)\big],
\end{align*}
where $Yf(Y-1)$ is understood as $0$ when $Y=0$. Applying it to the cross term in \eqref{eq:Bayes-Risk} shows that, whenever the terms are integrable,
\begin{align}\label{eq:SURE_def}
\SURE(f) := \frac{1}{n}\sum_{i=1}^n \Big[f^2(Y_i) - 2Y_if(Y_i-1)\Big]
\end{align}
is an unbiased estimate of the risk of $f$ under $G_\star$, up to the term $\E_{G_\star}[\theta^2]$ which does not depend on $f$. Given a class $\cF$ of decision rules, we therefore estimate $\theta_{G_\star}$ by approximately minimizing \eqref{eq:SURE_def} over $\cF$, and call $\cF$ the \emph{fitting class} and the resulting rule a \emph{SURE-based estimator}. The fitting class is the modeling choice of this approach: it determines how much of the structure of a Bayes rule is imposed on the estimator, just as the choice between $f$-modeling and $g$-modeling does. This is an instance of empirical risk minimization, for which classical results in statistical learning theory relate the excess risk to the complexity of the underlying function class \cite{mendelson2002rademacher,bartlett2005local,bartlett2006empirical,koltchinskii2006local,wainwright2019high}. This naturally motivates the following question:
\begin{align*}
\text{\emph{How does the complexity of the fitting class $\cF$ affect the regret of the SURE-based estimator?}}
\end{align*}

To address this question, we develop a unified analysis of SURE-based estimators, built on the classical localization argument for nonparametric least squares. It yields regret bounds for approximate minimizers over general fitting classes, which need not be convex, in both the EB and the compound settings (Theorems~\ref{thm:eb_light} and~\ref{thm:comp_light}). As a proof of concept, we apply it to the following three fitting classes, which impose increasing structure on the decision rule.
\begin{itemize}
\item \textbf{Unstructured SURE.} The class of all functions $f:\bN\to[0,K]$, for some $K>0$. Since \eqref{eq:SURE_def} is a sum over $y\in\bN$ of terms that depend on $f$ only through $f(y)$, it is minimized separately at each $y$, and the minimizer is Robbins' estimator clipped at $K$ on the observed counts; see \eqref{eq:robbins_clipped}.
\item \textbf{Monotone SURE.} The class of all nonnegative, nondecreasing functions on $\bN$, which contains the Bayes rule $\theta_G$ of every prior $G$. This estimator was previously studied by Jana et al.~\cite{jana2023empirical}.
\item \textbf{Bayes-form SURE.} The class of all Bayes rules $\theta_G$. This is a $g$-modeling procedure, in which the prior is fitted by minimizing SURE instead of maximizing the likelihood.
\end{itemize}
When $G_\star$ is supported on $[0,K]$, all three classes contain the Bayes rule $\theta_{G_\star}$, so that the three estimators differ only in the complexity of the class over which they are fitted. Our main results for these classes are as follows.
\begin{enumerate}
\item \textbf{Light-tailed priors.} For priors supported on a fixed interval $[0,M]$ with $M\geq1$ and for subexponential priors, all three estimators attain the minimax regret rates of \cite[Theorem~2]{polyanskiy2021sharp}, namely $(\log n/\log\log n)^2/n$ and $\log^3n/n$, respectively (Corollary~\ref{cor:light-EB-examples}, with $K\geq M$ fixed in the first case and $K$ of order $\log n$ in the second). For the monotone class, this recovers the rates of \cite[Theorem~1]{jana2023empirical} by a different argument and for approximate minimizers. For such priors, the structure of the fitting class thus plays no role in the rate.
\item \textbf{Heavy-tailed priors.} Following \cite{jiang2009general,shen2022empirical}, we consider priors with $\E_{G_\star}[\theta^p]\leq M_p$. For fixed $p>1$ and $M_p>0$, a regularized version of the Bayes-form SURE estimator attains the minimax regret rate $n^{-2(p-1)/(2p+1)}$ of \cite[Theorem~3]{shen2022empirical} up to logarithmic factors, without knowledge of $p$ or $M_p$ (Theorem~\ref{thm:eb_finite_moment}). Here the structure of the fitting class matters: over priors supported on $[0,M]$, where $M$ may grow with $n$, the same estimator has regret at most $M^{3/2}/n$ up to logarithmic factors \eqref{eq:bounded_EB_rate}, whereas the monotone SURE estimator has regret of order at least $M^3/n$ under the uniform prior on $[0,M]$ (Theorem~\ref{thm:monotone-class-lower-bound}). The two rates differ by a polynomial factor when $M=n^{\alpha}$ with $0<\alpha<1/3$.
\item \textbf{Compound decisions.} When the means $\theta_1,\ldots,\theta_n$ are fixed, the regret is measured against the separable oracle, that is, the Bayes rule under the empirical distribution of the means. We prove that the rates for light-tailed priors and for priors with a bounded $p$th moment continue to hold, with these conditions imposed on the empirical distribution of the means (Corollary~\ref{cor:light-comp-examples} and Theorem~\ref{thm:comp_finite_moment}). In addition, we show that Robbins' classical estimator (without any clipping) attains the minimax compound regret rate over means in a fixed interval $[0,M]$ (Theorem~\ref{thm:compound_robbins}), which answers a question left open in \cite[Section~4]{polyanskiy2021sharp} for bounded means.
\end{enumerate}
Section~\ref{sec:experiments} complements these results with an algorithm for the Bayes-form SURE estimator, adapted from the Wasserstein--Fisher--Rao gradient flow of \cite{yan2024learning}, and with numerical comparisons between SURE and likelihood-based methods on simulated and NBA data.

We emphasize that the SURE-based approach is not meant to replace the $f$- and $g$-modeling paradigm, or to outperform state-of-the-art procedures such as the NPMLE, but to complement it. The two viewpoints overlap, since Robbins' estimator is both the prototypical $f$-modeling estimator and, up to clipping, the unstructured SURE estimator; it is the latter characterization that leads to our bound on its compound regret. The SURE viewpoint is also flexible: any structural constraint on the decision rule can be imposed through the choice of the fitting class, and the resulting estimator is covered by the same analysis. Earlier works study SURE minimization over one class at a time, notably the monotone class in the Poisson model \cite{jana2023empirical} and the Bayes-form class in the Gaussian model \cite{ghosh2025stein}, whereas our analysis treats general fitting classes in a unified way. Moreover, neither of these works considers heavy-tailed priors, which are essential for the question above: for light-tailed priors, all three classes are rate optimal, and the fitting class affects the rate only beyond this regime, as in the comparison of $f$-modeling and $g$-modeling in \cite{shen2022empirical}.

\subsection{Related work}

\paragraph{Empirical Bayes and compound decisions.}
Since the foundational work of Robbins~\cite{neyman_asymptotically_1951,Robbins56}, a central question in the theory of EB and compound decisions has been the rate at which a data-driven rule approaches the risk of the oracle; see, e.g., \cite{singh1979empirical,zhang1997empirical,zhang_compound_2003,li2005convergence}. In the Gaussian model, following the empirical Bayes
interpretation of Stein shrinkage by Efron and Morris~
\cite{efron1973stein}, both kernel-based $f$-modeling and
likelihood-based $g$-modeling have been shown to enjoy strong
oracle guarantees~\cite{brown2009nonparametric,jiang2009general},
with recent work obtaining sharp regret bounds for compactly
supported priors~\cite{chen2026sharp,hundrieser2026minimax}.
The theory of NPMLE-based denoising has also been extended to
multivariate settings with homoscedastic and heteroscedastic
errors~\cite{saha2020nonparametric,soloff2025multivariate}.
Koenker and Mizera~\cite{koenker2014convex} explored convex
optimization approaches to mixture likelihood fitting and to
marginal density estimation under a monotonicity constraint
on the resulting Bayes rule.
A complementary line of work uses optimal transport to
construct denoisers that mitigate the overshrinkage of
posterior means by imposing distributional constraints
on the denoised estimates~
\cite{garciatrillos2024perspective,jaffe2025constrained}. In the Poisson model, early attempts to improve the finite-sample performance of Robbins' estimator include smoothing and imposing monotonicity on the estimated rule~\cite{maritz1969empirical,vanhouwelingen1977monotonizing,brown2013poisson}. The sharp minimax regret rates for light-tailed priors were established by Polyanskiy and Wu~\cite{polyanskiy2021sharp} and attained by both Robbins' estimator and minimum-distance estimators~\cite{jana_optimal_2025}. Under moment constraints, Shen and Wu~\cite{shen2022empirical} showed that rate-optimal marginal density estimation in Hellinger distance leads to near-optimal regret for regularized $g$-modeling but need not do so for general $f$-modeling. Our results provide an alternative route to optimal rates (up to logarithmic factors in the heavy-tailed setting) by minimizing the risk estimate directly, and show that imposing monotonicity alone need not suffice to attain the optimal rate. In the compound decision setting, a related line of work compares the risks of the separable and permutation-equivariant oracles~\cite{greenshtein2009asymptotic,han2026approximate,han2025besting,liang_2026_sharp_meanfield_analysis}; here we focus on regret relative to the separable oracle.

\paragraph{Stein's unbiased risk estimation.}
Beyond its original application to normal mean estimation~\cite{stein1981estimation}, SURE has been widely used for choosing estimators and tuning parameters, including wavelet thresholding~\cite{donoho1995adapting}, prediction-error estimation and model selection~\cite{efron2004estimation,tibshirani2019excess}, and low-rank matrix denoising~\cite{candes2013unbiased,bigot2017generalized}. Extensions beyond Gaussian noise are based on identities for exponential families~\cite{hudson1978natural}, with applications to regularization and Poisson image denoising~\cite{eldar2009generalized,luisier2011image}. Of particular relevance to simultaneous estimation, Xie et al.~\cite{xie2012sure,xie2016optimal} established the asymptotic optimality of unbiased-risk minimization within parametric and semiparametric classes of shrinkage rules, first for heteroscedastic normal means and then for distributions with quadratic variance functions, including Poisson. More recently, Barbehenn and Zhao~\cite{barbehenn2022nonparametric} formulated the Gaussian sequence problem as penalized nonparametric regression, allowing shape and smoothness constraints on the decision rule. Ghosh et al.~\cite{ghosh2025stein} studied SURE minimization over Bayes-form rules in the Gaussian model, exploiting its equivalence to score matching and establishing near-parametric regret bounds for compactly supported priors and oracle inequalities under misspecification. In the Poisson model, Jana et al.~\cite{jana2023empirical} directly incorporated monotonicity into the SURE minimization problem and established minimax-optimal regret rates in one dimension for light-tailed priors; Kang et al.~\cite{kang2026function} subsequently extended this approach to more general functionals. Our work studies minimization over more general classes, including Bayes-form rules, and develops regret guarantees in the heavy-tailed and compound settings.

\paragraph{Nonparametric least squares and empirical process theory.}
Our analysis draws on the classical theory of nonparametric least squares and minimum contrast estimation~\cite{vandegeer1990estimating,birge1993rates}. A central idea in this literature is to control the error of an empirical risk minimizer via a fixed-point inequality involving the complexity of a neighborhood of the population minimizer, rather than that of the entire fitting class; see, e.g., the work on Rademacher complexities and empirical minimization~\cite{mendelson2002rademacher,bartlett2005local,bartlett2006empirical,koltchinskii2006local} and the treatment of nonparametric least squares and localization in~\cite[Chapters~13--14]{wainwright2019high}. For squared loss, Liang et al.~\cite{liang2015learning} introduced offset Rademacher complexity, which exploits the quadratic structure of the loss to achieve localization. Jana et al.~\cite{jana2023empirical} adapted this approach to monotone Poisson EB estimation. In contrast, we start from the least-squares basic inequality and localize the two empirical processes arising in the analysis of the Poisson SURE objective. This allows us to study approximate minimizers even over fitting classes that need not be convex. Our comparison of different fitting classes is also related to the literature on risk bounds and adaptation for shape-constrained least squares, particularly isotonic regression~\cite{zhang2002risk,chatterjee2015risk,guntuboyina2018nonparametric}.

\subsection*{Paper organization}

Section~\ref{sec:Main-Results} defines the SURE-based estimators and states our regret bounds in the EB and compound settings, each with a proof sketch. Section~\ref{sec:experiments} describes the computation of the estimators and reports the numerical experiments. Sections~\ref{section:eb_light_proof}--\ref{section:comp_heavy_proof} prove Theorems~\ref{thm:eb_light}, \ref{thm:eb_finite_moment}, \ref{thm:monotone-class-lower-bound}, \ref{thm:comp_light} and~\ref{thm:comp_finite_moment}, in that order. Appendix~\ref{sec:auxiliary} collects the concentration and entropy bounds used in these proofs, and Appendix~\ref{sec:poisson_charlier} the facts on Poisson--Charlier polynomials. Appendix~\ref{section:Robbins_Compound_Regret} proves the compound regret bound for Robbins' classical estimator (Theorem~\ref{thm:compound_robbins}). Appendix~\ref{sec:light-cor-proofs} proves Corollaries~\ref{cor:light-EB-examples} and~\ref{cor:light-comp-examples}, and Appendix~\ref{app:exp_details} gives further details of the experiments.

\subsection*{Notation}

We write $\R_+=[0,\infty)$, $\bN=\{0,1,\ldots\}$ and $[n]=\{1,\ldots,n\}$. For real numbers $a$ and $b$, $a\vee b=\max\{a,b\}$, $a\wedge b=\min\{a,b\}$ and $(a)_+=a\vee0$. For a set $A\subseteq\R$, $\cP(A)$ denotes the collection of probability measures supported on $A$, and $\delta_\theta$ denotes the point mass at $\theta$. For a vector $\theta^n=(\theta_1,\ldots,\theta_n)\in\R_+^n$, we denote its empirical distribution by
\begin{equation}\label{eq:theta_empirical}
G_n := \frac{1}{n}\sum_{i=1}^n \delta_{\theta_i}.
\end{equation}

In addition to $\E_G$ introduced above, $\P_G$ denotes the corresponding probability, and $\P_\theta$ and $\E_\theta$ denote probability and expectation when $Y\sim\Poi(\theta)$ for a fixed $\theta\geq0$. For a function $h:\bN\to\R$, we write
\begin{align}\label{eq:En_notation}
\E_n[h]:=\frac{1}{n}\sum_{i=1}^n h(Y_i), \qquad \E_G [h] := \sum_{y\geq 0}h(y)f_G(y).
\end{align}
When $h$ depends on the sample $Y^n$, $\E_G[h]$ is the expectation over an independent observation from $f_G$, conditionally on $Y^n$.

For positive quantities $a$ and $b$, we write $a\asymp b$ if $ca\leq b\leq Ca$ for universal constants $c,C>0$. In the proofs, $C,C',c,\ldots$ denote positive universal constants whose values may change from line to line, unless their dependence on other parameters is indicated, as in $C=C(M)$. All logarithms are natural.


\subsection*{Use of AI tools}

The problems studied in this paper, the main results and their proofs are due to the authors. Generative AI tools were used to help write the code for the numerical experiments in Section~\ref{sec:experiments}, to check the manuscript for errors and inconsistencies, and to assist with the writing. The authors have verified all proofs and numerical results, and take full responsibility for the content of the paper.

\section{Main results}\label{sec:Main-Results}

\subsection{Preliminaries on SURE}\label{subsec:preliminary_sure}

We start by formally introducing the SURE-based estimator. Recall from the introduction that, up to the term $\E[\theta^2]$, the risk (\ref{eq:Bayes-Risk}) of a decision rule $f$ admits the unbiased estimator $\SURE(f)$ in (\ref{eq:SURE_def}). Given a class $\cF$ of functions $f: \bN \rightarrow \R_+$, let $\widetilde f$ be an approximate SURE minimizer satisfying
\begin{align}\label{eq:erm_obj}
\SURE(\widetilde f) \leq \inf_{f\in \cF}\SURE(f) + \eta_n, \qquad \eta_n = n^{-3}.
\end{align}
Such a minimizer exists whenever $\inf_{f\in \cF} \SURE(f) > -\infty$ and need not be unique. We allow an approximate minimizer to account for classes $\cF$ where the infimum may not be attained (see (\ref{eq:bayes_class}) below for an example).

For each approximate minimizer $\widetilde f$ of (\ref{eq:erm_obj}), we construct an estimator using the following post-processing rule. Let
\begin{align*}
S := \{Y_1,\ldots,Y_n\}, \quad S_{-} := \{Y_i-1:Y_i \geq 1\}.
\end{align*}
Note that the SURE objective in (\ref{eq:SURE_def}) depends only on the rule's values in  $S \cup S_{-}$, while for values outside that set, $\widetilde f$ can take any value allowed by the function class $\cF$.  These values still affect the EB regret (\ref{eq:EB_regret}), since a fresh observation may fall outside $S \cup S_{-}$. To specify them, for each chosen approximate minimizer $\widetilde f$, define $\widehat f: \bN \rightarrow \R_+$ by the following piecewise constant extension:
\begin{align}\label{eq:extension}
\widehat f(y) := 
\begin{cases}
0 & y < \min (S \cup S_-),\\
\widetilde f\big(\max\{x \in S \cup S_-: x\leq y\}\big) & y \geq \min (S \cup S_-). 
\end{cases}
\end{align}
That is, $\widehat f(y)=0$ for $y$ below the smallest element of $S\cup S_-$, and otherwise $\widehat f(y)$ is the value of $\widetilde f$ at the largest element of $S\cup S_-$ not exceeding $y$. By construction,
\begin{align}\label{eq:post_1}
\widehat f(y) = \widetilde f(y), \quad y \in S \cup S_-
\end{align}
so that $\SURE(\widehat f) = \SURE(\widetilde f)$, and
\begin{align}\label{eq:post_2}
\pnorm{\widehat f}{\infty} := \max_{y\in \bN} \big|\widehat f(y)\big| = \max_{y\in S \cup S_-} \big|\widetilde f(y)\big| = \max_{y\in S \cup S_-} \big|\widehat f(y)\big| .
\end{align}
We call $\widehat f$ the SURE-based estimator associated with the fitting class $\cF$. In general, it need not belong to $\cF$, and our theory below uses only the identity $\SURE(\widehat f)=\SURE(\widetilde f)$ and the norm $\pnorm{\widehat f}{\infty}$ in \eqref{eq:post_2}.

We now formally define the three fitting classes introduced in the introduction.
\begin{itemize}
\item (Unstructured SURE) For any $K > 0$, let
\begin{align}\label{eq:robbins_class}
\cF^{\Rob, K} := \Big\{f: \bN \rightarrow [0,K]\Big\}.
\end{align}
The name comes from Robbins' classical estimator \cite{Robbins56}. Let
\begin{align*}
N_{Y^n}(y):=\sum_{i=1}^n \bm{1}\{Y_i=y\}
\end{align*}
denote the number of observations in $Y^n$ equal to $y$. Robbins' estimator is
\begin{align}\label{eq:robbins_intro}
\widehat f^{\Rob}(y) := (y+1)\frac{N_{Y^n}(y+1)}{N_{Y^n}(y)}, \qquad y\in S,
\end{align}
which is well defined since $N_{Y^n}(y)\geq 1$ for $y\in S$. To see the connection, we rewrite \eqref{eq:SURE_def} as
\begin{align}\label{eq:sure_equivalent}
\SURE(f) = \frac{1}{n} \sum_{y\ge 0} \Big(N_{Y^n}(y)f(y)^2 - 2(y+1)N_{Y^n}(y+1)f(y)\Big).
\end{align}
The summand with index $y$ depends on $f$ only through $f(y)$. For $y\in S$ it is a strictly convex quadratic in $f(y)$ whose minimizer over $\R$ is $\widehat f^{\Rob}(y)$. For $y\in S_-\backslash S$ it equals $-2(y+1)N_{Y^n}(y+1)f(y)$, which is linear and strictly decreasing in $f(y)$. For $y\notin S\cup S_-$ it is zero. Consequently, an exact SURE minimizer $\widetilde f$ over $\cF^{\Rob,K}$ exists, and its values on $S \cup S_-$ are uniquely determined by
\begin{align}\label{eq:robbins_clipped}
\widetilde f(y) =
\begin{cases}
\min\big\{K, \widehat f^{\Rob}(y)\big\} & y \in S,\\
K & y \in S_- \backslash S.
\end{cases}
\end{align}
On the observed counts, the unstructured SURE estimator is therefore Robbins' estimator clipped at $K$, and it coincides with $\widehat f^{\Rob}$ on $S$ once $K\geq\max_{y\in S}\widehat f^{\Rob}(y)$. The restriction $K<\infty$ is needed for the EB regret analysis: without it, the infimum of \eqref{eq:sure_equivalent} is $-\infty$ whenever $S_-\backslash S\neq\emptyset$. For compound regret, however, we can drop this restriction since only the values of $\widehat f$ on $S$ matter (see Appendix~\ref{section:Robbins_Compound_Regret}).
\item (Monotone SURE) The posterior mean $\theta_G$ of (\ref{eq:bayes_estimator}) is nondecreasing for every prior $G$, which motivates the class
\begin{align*}
\cF^{\mono} := \Big\{f: \bN \rightarrow \R_+: f(y+1)\geq f(y) \text{ for all } y\in \bN\Big\}.
\end{align*}
Unlike $\cF^{\Rob,K}$, this class needs no upper bound: an exact SURE minimizer over $\cF^{\mono}$ exists, and its values on $S \cup S_-$ are uniquely determined and piecewise constant \cite[Lemma 1]{jana2023empirical}.
\item (Bayes-form SURE) For $K\in (0, \infty]$, define the class of Bayes rules
\begin{align}\label{eq:bayes_class}
\cF^{\Bayes,K} := \Big\{\theta_G: G \in \cP([0,K])\Big\},
\end{align}
where $\theta_G$ is given by \eqref{eq:bayes_estimator}, with the convention $\theta_{\delta_0}\equiv 0$. Every $\theta_G$ is nonnegative and nondecreasing, so $\theta_G(Y_i-1)\leq\theta_G(Y_i)$ and
\begin{align}\label{eq:sure_justification}
\SURE(\theta_G) \geq \frac{1}{n}\sum_{i=1}^n \big(\theta_G^2(Y_i) - 2Y_i\theta_G(Y_i)\big) \geq -\frac{1}{n}\sum_{i=1}^n Y_i^2.
\end{align}
The infimum of $\SURE$ over $\cF^{\Bayes,K}$ is therefore finite, and an approximate minimizer satisfying \eqref{eq:erm_obj} exists, also for $K=\infty$. An exact minimizer may fail to exist, because $G \mapsto \theta_G$ is not weakly continuous at $G = \delta_0$.\footnote{\postdisplaypenalty=10000 For example, suppose that $Y^n$ consists of $N_0>0$ zeros and $N_2>0$ twos, and write $r_j := \theta_G(j)$. Then
\begin{align*}
n \SURE(\theta_G) = N_0 r_0^2 + N_2(r_2^2 - 4r_1).
\end{align*}
For $G \neq \delta_0$ we have $r_0 > 0$ and $0 < r_1 \leq r_2 \leq K$, so with $a := \min\{2,K\}$,
\begin{align*}
n \SURE(\theta_G) \geq N_0 r_0^2 + N_2(r_2^2 - 4r_2) \geq N_0 r_0^2 + N_2(a^2 - 4a) > N_2(a^2 - 4a),
\end{align*}
while $n \SURE(\theta_{\delta_0}) = 0 > N_2(a^2 - 4a)$. The mixtures $G_{a,\eps} = (1-\eps)\delta_0 + \eps \delta_a$ have $r_1=r_2=a$ and $r_0\to0$ as $\eps \downarrow 0$, so $n\SURE(\theta_{G_{a,\eps}}) \rightarrow N_2(a^2-4a)$ and the infimum is not attained.}
\end{itemize}

The rest of this section states our regret bounds for the SURE-based estimators. Section \ref{subsec:eb_regret} treats the EB setting for both light-tailed priors and those with a bounded $p$th moment, and Section~\ref{subsec:compound_regret} gives the corresponding bounds in the compound setting. Full proofs are in Sections~\ref{section:eb_light_proof}--\ref{section:comp_heavy_proof}.

\subsection{EB setting}\label{subsec:eb_regret}

\subsubsection{Light-tailed priors}

We first give a high-probability bound on the regret of the SURE-based estimator $\widehat f$ in \eqref{eq:extension}, conditional on the training sample $Y^n$. The proof is given in Section~\ref{section:eb_light_proof}.

\begin{thm}\label{thm:eb_light}
Let $G_\star$ be a prior on $\R_+$ with $\mmse(G_\star)<\infty$. Fix $\delta\in(0,1)$. Suppose that there exist deterministic levels $\theta_{\max},f_{\max},y_{\max}$ with $y_{\max}\wedge f_{\max}\geq\theta_{\max}\geq1$ such that
\begin{align}\label{eq:number_condition}
\P_{G_\star}(\theta>\theta_{\max})\vee\P_{G_\star}(Y>y_{\max})\vee\P_{G_\star}\Big(\pnorm{\widehat f}{\infty}>f_{\max}\Big)\leq\frac{\delta}{6n}.
\end{align}
Suppose further that $\theta_{\bar G_\star}\in\cF$, where $\bar G_\star=G_\star(\cdot\mid\theta\leq\theta_{\max})$. Then, with probability at least $1-\delta$ over $Y^n$,
\begin{align}\label{eq:light_EB_hp}
\notag &\E_{G_\star}\Big[\big(\widehat f(Y)-\theta_{G_\star}(Y)\big)^2\mid Y^n\Big]\\
&\quad\leq C\frac{(y_{\max}\vee f_{\max})^2\theta_{\max}+(y_{\max}\vee f_{\max})f_{\max}\log(1/\delta)}{n}
+\E_{G_\star}\big[\theta^2\bm{1}_{\theta>\theta_{\max}}\big]
\end{align}
for some universal constant $C>0$. Here $Y$ is a fresh count independent of $Y^n$.
\end{thm}

A few remarks are in order.
\begin{itemize}
\item The three deterministic levels $\theta_{\max}$, $y_{\max}$ and $f_{\max}$ bound $\theta$, $Y$ and $\pnorm{\widehat f}{\infty}$, respectively. For fixed $n$ and failure probability, $\theta_{\max}$ and $y_{\max}$ can be chosen based on $G_\star$ alone, whereas $f_{\max}$ also depends on the fitting class $\cF$.
\item The condition $\theta_{\bar G_\star}\in\cF$ supplies the rule against which $\widehat f$ is compared in the SURE objective (\ref{eq:SURE_def}), i.e., 
\begin{align*}
\SURE(\widehat f)=\SURE(\widetilde f)\leq\SURE(\theta_{\bar G_\star})+\eta_n,
\end{align*}
which the proof converts into a bound on the distance between $\widehat f$ and $\theta_{\bar G_\star}$.\footnote{We compare with $\theta_{\bar G_\star}$ for two reasons. First, $0\leq\theta_{\bar G_\star}\leq\theta_{\max}$, whereas $\theta_{G_\star}$ is unbounded when $G_\star$ has unbounded support and then does not belong to, e.g., $\cF^{\Rob,K}$ or $\cF^{\Bayes,K}$. Second, Lemma~\ref{lem:light-truncation} allows us to transfer the bound to $G_\star$ at the cost of a tail term.}
\item For fixed $\delta$, the first term on the right side of \eqref{eq:light_EB_hp} is of order $(y_{\max}\vee f_{\max})^2\theta_{\max}/n$. When $f_{\max}\leq y_{\max}$, as is the case for the monotone class $\cF^{\mono}$ in Corollary~\ref{cor:light-EB-examples}, this reduces to $y_{\max}^2\theta_{\max}/n$ and depends only on the prior $G_\star$.
\end{itemize}

We now specialize Theorem~\ref{thm:eb_light} to two families of light-tailed priors and integrate \eqref{eq:light_EB_hp} to bound the EB regret \eqref{eq:EB_regret}. The proof is given in Appendix~\ref{sec:light-cor-proofs}.

\begin{corollary}\label{cor:light-EB-examples}
For $K>0$, let $\widehat f^{\Rob,K}$, $\widehat f^{\mono}$ and $\widehat f^{\Bayes,K}$ be the SURE-based estimators associated with $\cF^{\Rob,K}$, $\cF^{\mono}$ and $\cF^{\Bayes,K}$, respectively, that is, the extensions \eqref{eq:extension} of approximate minimizers satisfying \eqref{eq:erm_obj} over these classes.
\begin{enumerate}
\item Fix $M\geq1$ and any $K\geq M$. Then there exists $C=C(M)>0$ such that, for all sufficiently large $n$ depending only on $M$, uniformly over $G_\star \in \cP([0,M])$,
\begin{align*}
\Reg(\widehat f^{\Rob,K}; G_\star) \vee \Reg(\widehat f^{\Bayes, K};G_\star) \leq \frac{C}{n}\Big(\frac{\log n}{\log \log n}\vee K\Big)^2, \quad \Reg(\widehat f^{\mono}; G_\star) \leq \frac{C}{n}\Big(\frac{\log n}{\log \log n}\Big)^2.
\end{align*}
\item For $s>0$, define 
\begin{align}\label{eq:subexp_class}
\cG_{\subExp(s)} := \Big\{G\in\cP(\R_+):\P_G(\theta \geq t) \leq 2e^{-t/s},\quad \forall t \geq 0 \Big\}.
\end{align}
Let $K_n := C_0\log n$ for a sufficiently large constant $C_0=C_0(s)>0$. Then there exists $C = C(s) > 0$ such that, for all sufficiently large $n$ depending only on $s$, uniformly over $G_\star \in \cG_{\subExp(s)}$,
\begin{align}\label{eq:subexp_eb}
\Reg(\widehat f^{\Rob, K_n};G_\star) \vee \Reg(\widehat f^{\mono};G_\star) \vee \Reg(\widehat f^{\Bayes, K_n};G_\star) &\leq C \frac{\log^3 n}{n}.
\end{align}
\end{enumerate}
\end{corollary}

For $G_\star\in\cP([0,M])$, Corollary~\ref{cor:light-EB-examples} shows that the monotone SURE estimator has regret of order $(\log n/\log\log n)^2/n$, which is the minimax rate \cite[Theorem 2]{polyanskiy2021sharp}. This recovers the rate that \cite[Theorem 1]{jana2023empirical} proves for the exact minimizer, and extends it to the approximate minimizers satisfying \eqref{eq:erm_obj}. The proof is also different: \cite{jana2023empirical} bound the offset Rademacher complexity of \cite{liang2015learning}, whereas Theorem~\ref{thm:eb_light} follows the classical localization argument for nonparametric least squares (see the proof sketch below for more details). The unstructured and Bayes-form SURE estimators attain the same rate whenever $K\leq\log n/\log\log n$, while for larger $K$, the bound is of order $K^2/n$. This dependence on $K$ comes from the choice $f_{\max}=K$ in the proof of Corollary~\ref{cor:light-EB-examples}, which uses the fact that every element of $\cF^{\Rob,K}$ and $\cF^{\Bayes,K}$ is \emph{deterministically} bounded by $K$. A high-probability bound on $\pnorm{\widehat f}{\infty}$ that exploits the structure of each class would give a smaller $f_{\max}$, and hence a weaker dependence on $K$; we do not pursue this refinement here. For $G_\star\in\cG_{\subExp(s)}$ with a fixed $s>0$, $(\theta_{\max}, y_{\max},f_{\max})$ can all be taken to be $O(\log n)$ for each of the three estimators and lead to regret of order $\log^3 n/n$, which is again the minimax rate \cite[Theorem 2]{polyanskiy2021sharp}.

We conclude this section with a proof sketch of Theorem~\ref{thm:eb_light}, which is based on the classical analysis of nonparametric least squares through localized empirical processes \cite{bartlett2005local,koltchinskii2006local,wainwright2019high}, applied to the SURE objective \eqref{eq:SURE_def}. Fix a comparator $q\in\cF$. Since $\SURE(\widehat f)\leq\SURE(q)+\eta_n$ by \eqref{eq:erm_obj}, expanding the square gives the basic inequality
\begin{align}\label{eq:eb-light-proof-sketch}
\E_n\big[\delta_{\widehat f}^2\big] \leq 2\E_n\big[H_{\widehat f}\big]+\eta_n,  
\end{align}
where $\delta_f:=q-f$, $\E_n$ is defined in \eqref{eq:En_notation}, and
\begin{align}\label{eq:H_light_sketch}
H_f(Y):=q(Y)\delta_f(Y)-Y\delta_f(Y-1).
\end{align}
We take $q=\theta_{\bar G_\star}$ and work conditional on all $n$ training means being at most $\theta_{\max}$, so that the counts are i.i.d.\ with pmf $f_{\bar G_\star}$. Poisson integration by parts gives $\E_{\bar G_\star}[H_f]=0$, so it suffices to bound $(\E_n-\E_{\bar G_\star})H_f$ uniformly over a neighborhood of $q$. For $r>0$, let $W(r)$ denote its supremum over all $f:\bN\to[0,f_{\max}]$ with $\E_n[\delta_f^2]\leq r^2$. On the event $\pnorm{\widehat f}{\infty}\leq f_{\max}$, the monotonicity of $W(r)/r$ and the basic inequality \eqref{eq:eb-light-proof-sketch} give $\E_n[\delta_{\widehat f}^2]\leq r^2+2\eta_n$ for every $r$ such that $W(r)\leq r^2/2$ (Lemma~\ref{lem:Wbound-implies-error-bound}).

The bound on $W(r)$ has three ingredients:
\begin{enumerate}
\item By Lemma~\ref{lem:constraint_light}, the empirical constraint $\E_n[\delta_f^2]\leq r^2$ implies its population version on the counts $Y\leq y_{\max}$. For any $t\in(0,1)$, with probability at least $1-t$, uniformly over $f:\bN\to[0,f_{\max}]$,
\begin{align}\label{eq:eb-light-norm-sketch}
\E_{\bar G_\star}\Big[\delta_f(Y)^2\bm{1}\{Y\leq y_{\max}\}\Big] \leq 2\E_n\big[\delta_f^2\big] + C\frac{f_{\max}^2}{n}\big(\theta_{\max}+\log(1/t)\big).
\end{align}
\item The two summands of $H_f$ have second moments controlled by the left side of \eqref{eq:eb-light-norm-sketch}: using $q\leq\theta_{\max}\leq y_{\max}$ for the first summand, and by $Y^2\leq y_{\max}Y$ and Poisson integration by parts for the second,
\begin{align}\label{eq:eb-light-moment-sketch}
&\E_{\bar G_\star}\Big[q(Y)^2\delta_f(Y)^2\bm{1}\{Y\leq y_{\max}\}\Big] \vee \E_{\bar G_\star}\Big[Y^2\delta_f(Y-1)^2\bm{1}\{Y\leq y_{\max}\}\Big] \notag\\
&\quad \leq y_{\max}\theta_{\max}\E_{\bar G_\star}\Big[\delta_f(Y)^2\bm{1}\{Y\leq y_{\max}\}\Big].
\end{align}
\item By \eqref{eq:number_condition} we may restrict to the counts $Y\leq y_{\max}$, so that the functions in the supremum are supported on at most $y_{\max}+1$ points, and the local Rademacher complexity of any such class is at most $\sqrt{(y_{\max}+1)/n}$ times its radius in $L^2(f_{\bar G_\star})$ via a simple Cauchy--Schwarz argument (Lemma~\ref{lemma:cauchy-schwarz}). 
\end{enumerate}
Combining the three ingredients with Talagrand's inequality (Theorem~\ref{thm:talagrand}), we obtain, for each $r>0$ and $t=\delta/10$, with conditional probability at least $1-4t$,
\begin{align*}
\bm{1}_{\cE_1}W(r)\leq \frac{r^2}{4}+C\frac{(y_{\max}\vee f_{\max})^2\theta_{\max}+(y_{\max}\vee f_{\max})f_{\max}\log(1/t)}{n},
\end{align*}
where $\cE_1=\{\max_i Y_i\leq y_{\max},\ \pnorm{\widehat f}{\infty}\leq f_{\max}\}$. Taking $r^2$ to be four times the second term gives $W(r)\leq r^2/2$ on $\cE_1$. Applying \eqref{eq:eb-light-norm-sketch} to $\widehat f$ then bounds the population error on $Y\leq y_{\max}$ by a constant multiple of $r^2$, at the cost of an additional failure probability $t$. By \eqref{eq:number_condition}, the probability that any training mean or count exceeds its level or that $\pnorm{\widehat f}{\infty}>f_{\max}$ is at most $\delta/2$. Finally, Lemma~\ref{lem:light-truncation} transfers the bound for a fresh observation under $\bar G_\star$ to one under $G_\star$, yielding \eqref{eq:light_EB_hp}.

\subsubsection{Heavy-tailed priors}

For light-tailed priors, Corollary \ref{cor:light-EB-examples} shows that even the completely unstructured SURE estimator attains the minimax rate. We now consider the class of heavy-tailed priors with only a moment condition. For $p \geq 1$ and $M_p \geq 0$, following \cite{jiang2009general,shen2022empirical}, consider the $p$th moment class\footnote{It is only meaningful to consider $p \geq 1$ since the worst case Bayes risk is infinite for $p < 1$; see \cite[Remark 4]{shen2022empirical}.}
\begin{align}\label{eq:finite_moment_class}
\cG_p(M_p) := \Big\{G\in\cP(\R_+):\int\theta^pG(\d\theta) \leq M_p\Big\}.
\end{align}

Under such a prior, $f_G(y)$ could be small at a much larger number of counts $y$, at which the Bayes rule $\theta_G(y)=(y+1)f_G(y+1)/f_G(y)$ is a ratio of two small probabilities. To stabilize this ratio, we add a regularization parameter $\rho>0$ to both probabilities and define the regularized Bayes rule
\begin{align}\label{eq:reg_bayes_rule}
\theta_G(y;\rho) := (y+1)\frac{f_G(y+1) + \rho}{f_G(y) + \rho},
\end{align}
which equals the convex combination of $\theta_G(y)$ of \eqref{eq:bayes_estimator} and $y+1$ with weight $f_G(y)/(f_G(y) + \rho)$; see \cite{jiang2009general,shen2022empirical,han2025besting} for related regularized quantities. The corresponding SURE fitting class is
\begin{align*}
\cF^{\Bayes,\rho} := \Big\{\theta_G(\cdot;\rho) : G\in\cP(\R_+)\Big\},
\end{align*}
with no bound on the support of $G$. Let $\widehat G$ be an approximate SURE minimizer over this class, i.e.,
\begin{align}\label{eq:sure_heavy_tail}
\SURE(\theta_{\widehat G}(\cdot;\rho)) \leq \inf_{G \in \cP(\R_+)}\SURE(\theta_{G}(\cdot;\rho)) + \eta_n,\qquad \eta_n = n^{-3},
\end{align}
and define the regularized Bayes-form SURE estimator
\begin{align*}
\widehat f^{\Bayes,\rho}(y) :=\theta_{\widehat G}(y;\rho), \qquad y\in \bN.
\end{align*}
Such a $\widehat G$ exists (although we do not claim its uniqueness), since $\theta_G(\cdot;\rho)$ is nonnegative and nondecreasing by Lemma~\ref{lem:diff_ineq}, hence the lower bound \eqref{eq:sure_justification} continues to hold with $\theta_G(\cdot;\rho)$ in place of $\theta_G$. Here we use the regularized Bayes rule $\theta_{\widehat G}(\cdot;\rho)$ directly on all of $\bN$, without applying the piecewise constant extension \eqref{eq:extension} of Section~\ref{subsec:preliminary_sure}.

The following theorem bounds its regret uniformly over $\cG_p(M_p)$. Its proof is given in Section \ref{section:eb_heavy_proof}.

\begin{thm}\label{thm:eb_finite_moment}
There exist universal constants $B,C>0$ such that the following holds. Fix $p \geq 1$, $M_p\geq0$, and $n\geq3$. Let $\rho=n^{-B}$. Then, for the estimator $\widehat f^{\Bayes,\rho}$ defined above,
\begin{align}\label{eq:finite_moment_EB_rate}
\sup_{G_\star\in\cG_p(M_p)} \Reg(\widehat f^{\Bayes,\rho};G_\star) \leq C\Big(n^{-\frac{2(p-1)}{2p+1}}M_p^{\frac{3}{2p+1}} + \frac1n \Big)\log^7 n.
\end{align}
In particular, for every $M\geq 1$,
\begin{align}\label{eq:bounded_EB_rate}
\sup_{G_\star \in \cP([0,M])}\Reg(\widehat f^{\Bayes,\rho};G_\star) \leq C\frac{M^{3/2}}{n} \log^7 n.
\end{align}
\end{thm}

The moment condition is required only for the true prior $G_\star$, whereas the fitting class $\cF^{\Bayes,\rho}$ imposes no support bound on the candidate priors, and neither this class nor the choice $\rho=n^{-B}$ depends on $p$ or $M_p$. The estimator therefore adapts to both the moment order $p$ and the moment bound $M_p$. For fixed $p>1$ and $M_p>0$, the lower bound of \cite[Theorem 3]{shen2022empirical} shows that \eqref{eq:finite_moment_EB_rate} is minimax optimal up to logarithmic factors in its dependence on both $n$ and $M_p$, which also matches the performance of the NPMLE in \cite[Theorem 5]{shen2022empirical}.

In the light-tailed case, Corollary~\ref{cor:light-EB-examples} shows that the structure of the fitting class plays no role in the rate: all three classes, including the unstructured one, attain the minimax rate. It is natural to ask whether this remains true here, that is, whether a fitting class larger than $\cF^{\Bayes,\rho}$ still attains the rate of Theorem~\ref{thm:eb_finite_moment}. The following result shows that this is not the case for the monotone class $\cF^{\mono}\supseteq\cF^{\Bayes,\rho}$. Its proof is given in Section \ref{section:mono_lb_proof}.

\begin{thm}\label{thm:monotone-class-lower-bound}
Let $\widehat f^{\mono}$ be the extension \eqref{eq:extension} of an exact minimizer of the SURE objective \eqref{eq:SURE_def} over $\cF^{\mono}$, and let $U_M:=\Unif[0,M]$. There exist universal constants $A,M_0\geq1$ and $C>0$ such that, for every $M\geq M_0$ and every $n\geq AM^3$,
\begin{align*}
\Reg\big(\widehat f^{\mono};U_M\big) \geq C\frac{M^3}{n}.
\end{align*}
\end{thm}

Under the uniform prior $U_M$, \eqref{eq:bounded_EB_rate} bounds the regret of the regularized Bayes-form SURE estimator from above by $M^{3/2}/n$, up to logarithmic factors, whereas Theorem~\ref{thm:monotone-class-lower-bound} bounds the regret of the monotone SURE estimator from below by a constant multiple of $M^3/n$. In the common range $M_0\leq M\leq (n/A)^{1/3}$ of the two results, the ratio of the two bounds is therefore polynomial in $M$. The lower bound also shows that the cubic dependence on $M$ in the bound of \cite[Theorem 1]{jana2023empirical} cannot be improved. A numerical experiment confirms the two exponents of $M$ (see Table~\ref{tab:exp_uniform} below): with $n=16M^3$ and $M\in\{8,16,32,64\}$, the fitted exponents are $2.91$ for the monotone SURE estimator and $1.66$ for the Bayes-form SURE estimator, close to the theoretical values $3$ and $3/2$, and at $M=64$ the regret of the monotone SURE estimator is $70$ times larger. The NPMLE, whose regret bound in \cite{shen2022empirical} has the same exponent $3/2$, has fitted exponent $1.53$.

\begin{table}[!h]
\centering\small
\caption{$n\cdot\Reg$ under $U_M=\Unif[0,M]$ at $n=16M^3$ (up to $4.2\cdot10^6$), mean over $50$ samples, the fitted exponent of $M$, and the exponent in the theory: the lower bound of Theorem~\ref{thm:monotone-class-lower-bound} for the monotone SURE estimator, and upper bounds up to logarithms for the Bayes-form SURE estimator \eqref{eq:bounded_EB_rate} and the NPMLE~\cite[Theorem 5]{shen2022empirical}. The estimators are computed as in Section~\ref{sec:exp_algorithm}, with $10^4$ iterations of Algorithm~\ref{alg:wfr}.}
\label{tab:exp_uniform}
\begin{tabular}{l cccc cc}
\toprule
& $M=8$ & $16$ & $32$ & $64$ & fitted & theory\\
\midrule
monotone SURE & 381 & 2590 & 21600 & 157000 & 2.91 & 3 \\
Bayes SURE & 70.4 & 255 & 826 & 2230 & 1.66 & 3/2 \\
NPMLE & 66.5 & 234 & 675 & 1600 & 1.53 & 3/2 \\
\bottomrule
\end{tabular}
\end{table}

We conclude this section with a proof sketch of Theorem~\ref{thm:eb_finite_moment}, focusing on the difference from that of Theorem~\ref{thm:eb_light}. In the basic inequality \eqref{eq:eb-light-proof-sketch}, we take $q=\theta_{G_\star}(\cdot;\rho)\in\cF^{\Bayes,\rho}$, with the same $\delta_f = q - f$ and $H_f$ defined in \eqref{eq:H_light_sketch}. By Poisson integration by parts, $\E_{G_\star}[H_f]=\E_{G_\star}[(q-\theta_{G_\star})\delta_f]$, which need not vanish. We thus need to control both the approximation error of $q$ and the empirical process $(\E_n-\E_{G_\star})H_f$. For the approximation error, we show that for every integer $A\geq1$ (Lemma~\ref{lem:heavy_approximation}),
\begin{align}\label{eq:eb-heavy-approx-sketch}
\E_{G_\star}\big[(q-\theta_{G_\star})^2\big] \leq 4\rho A^2 + 3\E_{G_\star}\big[(Y+1)\bm{1}_{Y>A}\big].
\end{align}
Let $M\geq\log(1/\rho)$ be a parameter to be chosen at the end, and take $A=\ceil{C_A M}$ for a sufficiently large universal constant $C_A$. To bound the second term in \eqref{eq:eb-heavy-approx-sketch}, we use the moment condition to obtain
\begin{align*}
\E_{G_\star}\big[(q-\theta_{G_\star})^2\big] \leq C\big(\rho M^2+M_pM^{1-p}\big).
\end{align*}

For the empirical process, we restrict to the counts $Y\leq A$ in place of $Y\leq y_{\max}$ in Theorem~\ref{thm:eb_light}. The contribution of the counts above $A$ is controlled by the same tail expectation as in \eqref{eq:eb-heavy-approx-sketch}, up to logarithmic factors. Moreover, $W(r)$ is now the supremum over the star hull of $\cF^{\Bayes,\rho}$ around $q$ with $\E_n[\delta_f^2]\leq r^2$ (instead of over all $f_{\max}$-bounded functions as in the light-tailed case), and the goal is again to find $r$ such that $W(r)\leq cr^2$ for a sufficiently small universal constant $c>0$. The same fixed-point argument as in the light-tailed case then bounds $\E_n[\delta_{\widehat f}^2]$ by a constant multiple of $r^2$ plus the approximation and tail terms. With $L:=\log(nA/\rho)$, the three ingredients in the proof sketch of Theorem~\ref{thm:eb_light} are modified as follows.
\begin{enumerate}
\item Lemma~\ref{lem:constraint_light} no longer applies, since $G_\star$ is not compactly supported and $\delta_f$ is not uniformly bounded. Instead, the regularization gives the envelope $|\delta_f(y)|\leq C\sqrt{y+1}\log(1/\rho)$ (Lemma~\ref{lem:diff_ineq}), and Bernstein's inequality, together with the entropy bound in the third item below, shows that the empirical constraint $\E_n[\delta_f^2]\leq r^2$ implies its population version on $Y\leq A$ up to an additive term of order $A^{3/2}L^{9/2}/n$ (Lemma~\ref{lem:constraint_heavy}).
\item Bounding the two summands of $H_f$ separately as in \eqref{eq:eb-light-moment-sketch} would give a factor of order $A^2$, which is too large. We reduce it to $A$ (up to logarithmic factors) by writing
\begin{align}\label{eq:eb-heavy-decomp-sketch}
H_f(Y)=\underbrace{(q(Y)-Y)\delta_f(Y)}_{H_{f,1}(Y)} +\underbrace{Y\big(\delta_f(Y)-\delta_f(Y-1)\big)}_{H_{f,2}(Y)}.
\end{align}
For the first summand, Lemma~\ref{lem:diff_ineq} gives $|q(y)-y|\leq C\sqrt{y+1}\log(1/\rho)$, so that $H_{f,1}^2\leq CA\log^2(1/\rho)\,\delta_f^2$ on the counts $Y\leq A$. For the second summand, $H_{f,2}(Y)^2\leq AY(\delta_f(Y)-\delta_f(Y-1))^2$ on $Y\leq A$, which involves the discrete gradient of $\delta_f$, and the elementary bound $(a-b)^2\leq2a^2+2b^2$ would lose another factor of order $A$. Instead, we prove a \emph{reverse Poincar\'e inequality} for differences of regularized Bayes rules (Proposition~\ref{prop:reverse-poincare}), which implies that for every $f\in\cF^{\Bayes,\rho}$ and $Y\sim\Poi(\theta)$ with $\theta\leq8A$,
\begin{align*}
\E_\theta\Big[Y\big(\delta_f(Y)-\delta_f(Y-1)\big)^2\Big] \leq CL^3\,\E_\theta\big[\delta_f(Y)^2\big] + C\rho^2A^3.
\end{align*}
This is the main technical step of the proof, which relies on approximating $\theta_G(\cdot;\rho)$ by a polynomial whose degree is polylogarithmic in $\theta/\rho$ (Lemma~\ref{lemma:poly-approx}), and on the expansion of polynomials in the Poisson--Charlier basis (Lemma~\ref{lemma:reverse-Poincare}).
\item The Cauchy--Schwarz bound of Lemma~\ref{lemma:cauchy-schwarz} remains valid (since it holds for any class of functions supported on the $A+1$ counts), but would lead to a rate of order $A^2/n$. We use instead that the covering entropy of $\cF^{\Bayes,\rho}$ on $\{0,\ldots,A\}$ at resolution $e^{-10L}$ is at most $C\sqrt A L^{5/2}$ (Lemma~\ref{lem:reg_rho_entropy}).
\end{enumerate}
Combining this entropy bound with the factor $AL^3$ in the second moment bound gives the leading term $A^{3/2}L^{11/2}/n$ in the empirical process bound (Proposition~\ref{prop:W_heavy} and Lemma~\ref{lem:comparison}). In the main regime $M_p<n^{2p}$, we take $M=\max\{C_0\log n,(nM_p)^{2/(2p+1)}\}$ and $\rho=n^{-B}$ with $B, C_0$ sufficiently large. Then $M_pM^{1-p}\leq M^{3/2}/n$, $A\asymp M$, $L\leq C\log n$, and the regret is thus at most $CM^{3/2}\log^{11/2} n/n$, which gives \eqref{eq:finite_moment_EB_rate}.

\subsection{Compound setting}\label{subsec:compound_regret}

In the compound setting, the means form a deterministic vector $\theta^{n} = (\theta_1,\ldots,\theta_n) \in \R_+^n$, and we observe independent counts
\begin{align}\label{eq:compound_model}
Y_i \sim \Poi(\theta_i), \qquad i = 1,\ldots,n.
\end{align}
The goal is to estimate $\theta^n$ itself. Given a fitting class $\cF$, let $\widetilde f$ be an approximate SURE minimizer over $\cF$ satisfying \eqref{eq:erm_obj}, computed from $Y^n$ of \eqref{eq:compound_model}, and define the SURE-based compound estimator
\begin{align}\label{eq:erm_def}
\widehat\theta^n := \big(\widetilde f(Y_1),\ldots, \widetilde f(Y_n)\big).
\end{align}
The extension $\widehat f$ in \eqref{eq:extension} agrees with $\widetilde f$ on $Y^n$ by \eqref{eq:post_1}, so that $\widehat\theta^n=(\widehat f(Y_1),\ldots,\widehat f(Y_n))$ as well.

Motivated by the form (\ref{eq:erm_def}), we measure performance against the separable oracle \cite{neyman_asymptotically_1951,zhang_compound_2003,jiang2009general}, which knows $\theta^n$ but must apply a single fixed rule $f:\bN\to\R_+$ to every count. By the \emph{fundamental theorem of compound estimation} \cite{jiang2009general}, the average risk of such a rule equals its Bayes risk under prior $G_n$, i.e., 
\begin{align*}
\frac{1}{n}\sum_{i=1}^n \E_{\theta_i}\Big[\big(f(Y_i) - \theta_i\big)^2\Big] = \E_{G_n}\big[\big(f(Y) - \theta\big)^2\big],
\end{align*}
where $G_n$ is the empirical distribution of the means defined in \eqref{eq:theta_empirical}. It is therefore minimized by the Bayes rule $\theta_{G_n}$, with minimum value $\mmse(G_n)$, and the separable oracle estimator is
\begin{align*}
 \widehat \theta^{S,n} := \big(\theta_{G_n}(Y_1),\ldots,\theta_{G_n}(Y_n)\big).
\end{align*}
For any estimator $\widehat\theta^n: \bN^n \rightarrow \R_+^n$, we define its compound regret by
\begin{align}\label{eq:compound_regret}
\TotReg(\widehat\theta^n; \theta^{n}) := \frac{1}{n}\Big(\E_{\theta^{n}}\big[\bigpnorm{\widehat\theta^n - \theta^{n}}{}^2\big] - \E_{\theta^{n}}\big[\pnorm{\widehat\theta^{S,n} - \theta^{n}}{}^2\big]\Big) = \frac{1}{n}\E_{\theta^{n}}\big[\bigpnorm{\widehat\theta^n - \theta^{n}}{}^2\big] - \mmse(G_n),
\end{align}
where $\E_{\theta^n}$ denotes expectation under the compound model \eqref{eq:compound_model}. This is the compound regret of \cite[Eq.~(12)]{polyanskiy2021sharp} divided by $n$. It differs from the EB regret \eqref{eq:EB_regret} in two respects: the means are fixed, so that the benchmark is the Bayes risk under their empirical distribution $G_n$ instead of a prior $G_\star$; and the estimator is evaluated on the same counts $Y^n$ from which it is computed, instead of an independent test pair. The two notions are related at the level of minimax values: for any $\Theta\subseteq\R_+$, \cite[Lemma~5 and Proposition~3]{polyanskiy2021sharp} give
\begin{align}\label{eq:compound_vs_eb}
\inf_{\widehat\theta^n}\sup_{\theta^n\in\Theta^n}\TotReg(\widehat\theta^n;\theta^n) \geq \inf_{\widehat f}\sup_{G_\star\in\cP(\Theta)}\Reg(\widehat f;G_\star),
\end{align}
where $\widehat f$ is computed from $n-1$ observations on the right side. Lower bounds for the EB regret therefore carry over to the compound regret, which we exploit below to show the minimax optimality of SURE estimators. For a fixed estimator, however, an upper bound on one of the two regrets does not follow directly from an upper bound on the other, and we prove them separately.

\subsubsection[Light-tailed case]{Light-tailed case}

We begin with a high-probability bound on the excess loss of the SURE-based compound estimator $\widehat\theta^n$ in \eqref{eq:erm_def} over the separable oracle. Its proof is given in Section~\ref{section:comp_light_proof}.

\begin{thm}\label{thm:comp_light}
Fix $\delta\in(0,1)$ and $\theta^n\in\R_+^n$ with empirical distribution $G_n$ defined in \eqref{eq:theta_empirical}. Suppose that there exist three deterministic real numbers $\theta_{\max}, f_{\max},y_{\max}$ such that $y_{\max}\wedge f_{\max}\geq\theta_{\max}\geq1$ and
\begin{align}\label{eq:comp-light-conditions}
\P_{G_n}(\theta>\theta_{\max}) \vee \P_{G_n}(Y>y_{\max}) \vee \P_{\theta^n}\Big(\pnorm{\widehat f}{\infty}>f_{\max}\Big) \leq \frac{\delta}{6n},
\end{align}
where $\widehat f$ is the SURE-based estimator in \eqref{eq:extension}, computed from the counts \eqref{eq:compound_model}. Suppose that $\theta_{G_n}(\cdot)\in\cF$. Then, with probability at least $1-\delta$ over $Y^n$,
\begin{align}\label{eq:comp-light-regret}
\frac{1}{n}\Big(\bigpnorm{\widehat\theta^n-\theta^n}{}^2-\bigpnorm{\widehat\theta^{S,n}-\theta^n}{}^2\Big) \leq C\frac{(y_{\max}\vee f_{\max})^2\theta_{\max}+(y_{\max}\vee f_{\max})f_{\max}\log(1/\delta)}{n}
\end{align}
for some universal constant $C>0$.
\end{thm}

We compare Theorem~\ref{thm:comp_light} with the EB bound in Theorem~\ref{thm:eb_light}.
\begin{itemize}
\item The three levels play the same roles as in Theorem~\ref{thm:eb_light}. Since $G_n$ assigns mass at least $1/n$ to each $\theta_i$, the first bound in \eqref{eq:comp-light-conditions} is equivalent to $\max_{i\in[n]}\theta_i\leq\theta_{\max}$. For the second bound, $\P_{G_n}(Y>y_{\max})=\frac1n\sum_{i=1}^n\P_{\theta_i}(Y_i>y_{\max})$.
\item The condition $\theta_{G_n}\in\cF$ makes the separable oracle itself admissible in the SURE objective \eqref{eq:SURE_def}. Since $G_n$ is supported on $[0,\theta_{\max}]$, we have $0\leq\theta_{G_n}\leq\theta_{\max}$, and no truncation of $G_n$ is needed, in contrast to Theorem~\ref{thm:eb_light}.
\item The two losses on the left side of \eqref{eq:comp-light-regret} are evaluated on the same counts $Y^n$. The expectation of their difference, normalized by $n$, is the compound regret \eqref{eq:compound_regret}.
\end{itemize}

Integrating the tail bound in Theorem~\ref{thm:comp_light} gives the following corollary for the three fitting classes and the two families of means of Corollary~\ref{cor:light-EB-examples}. Its proof is given in Appendix~\ref{sec:light-cor-proofs}.

\begin{corollary}\label{cor:light-comp-examples}
For $K>0$, let $\widehat\theta^{\Rob,K,n}$, $\widehat\theta^{\mono,n}$ and $\widehat\theta^{\Bayes,K,n}$ be the SURE-based compound estimators \eqref{eq:erm_def} associated with $\cF^{\Rob,K}$, $\cF^{\mono}$ and $\cF^{\Bayes,K}$, respectively.
\begin{enumerate}
\item Fix $M\geq1$ and any $K\geq M$, and let $\Theta_M^n:=[0,M]^n$. Then there exists $C=C(M)>0$ such that, for all sufficiently large $n$ depending only on $M$, uniformly over $\theta^n\in\Theta_M^n$,
\begin{align*}
\TotReg(\widehat\theta^{\mono,n};\theta^n) &\leq \frac{C}{n}\Big(\frac{\log n}{\log\log n}\Big)^2,\\
\TotReg(\widehat\theta^{\Rob,K,n};\theta^n) \vee \TotReg(\widehat\theta^{\Bayes,K,n};\theta^n) &\leq \frac{C}{n}\Big(\frac{\log n}{\log\log n}\vee K\Big)^2.
\end{align*}
\item For $s>0$, define
\begin{align}
\Theta_{\subExp(s)}^n := \Big\{\theta^n\in\R_+^n: G_n([t,\infty))\leq2e^{-t/s},\quad \forall t\geq0\Big\},
\end{align}
where $G_n$ is defined in \eqref{eq:theta_empirical}. Let $K_n:=C_0\log n$ for a sufficiently large constant $C_0=C_0(s)>0$. Then there exists $C=C(s)>0$ such that, for all sufficiently large $n$ depending only on $s$, uniformly over $\theta^n\in\Theta_{\subExp(s)}^n$,
\begin{align}\label{eq:subexp_compound}
\TotReg(\widehat\theta^{\Rob,K_n,n};\theta^n) \vee \TotReg(\widehat\theta^{\mono,n};\theta^n) \vee \TotReg(\widehat\theta^{\Bayes,K_n,n};\theta^n) \leq C\frac{\log^3 n}{n}.
\end{align}
\end{enumerate}
\end{corollary}

The rates in Corollary~\ref{cor:light-comp-examples} are the same as in Corollary~\ref{cor:light-EB-examples}. Over $\Theta_M^n$, the monotone SURE estimator has compound regret of order $(\log n/\log\log n)^2/n$, and the unstructured and Bayes-form SURE estimators attain the same rate whenever $K\leq\log n/\log\log n$. As discussed in (\ref{eq:compound_vs_eb}), this rate is minimax optimal by Theorem~2 and Proposition~3 of \cite{polyanskiy2021sharp}. Over $\Theta_{\subExp(s)}^n$, all three SURE estimators have compound regret of order $\log^3 n/n$, which is again minimax optimal.\footnote{\cite[Proposition 4]{polyanskiy2021sharp} proves the corresponding reduction from compound to EB regret for the normal model with subgaussian priors. Its proof in \cite[Appendix D]{polyanskiy2021sharp} applies to the Poisson model and the class $\Theta_{\subExp(s)}^n$ after replacing $\exp(\theta_i^2/(C_1s))$ by $\exp(\theta_i/s)$ and the radius $\sqrt{C_2sn}$ by $2s\sqrt n$; combined with \cite[Theorem 2]{polyanskiy2021sharp}, it gives a lower bound of order $\log^3 n/n$.}

As shown in (\ref{eq:robbins_clipped}), the exact SURE minimizer over $\cF^{\Rob,K}$ is Robbins' estimator (\ref{eq:robbins_intro}) clipped at $K$, so for every fixed $K\geq M$ the clipped version of Robbins' estimator $\widehat\theta^{\Rob,K,n}$ attains the minimax compound regret rate over $\Theta_M^n$. As it turns out, this clipping is not needed: Theorem~\ref{thm:compound_robbins} in Appendix~\ref{section:Robbins_Compound_Regret} shows that Robbins' classical estimator
\begin{align*}
\widehat\theta_i^{\Rob,n} := \widehat f^{\Rob}(Y_i) = (Y_i+1)\frac{N_{Y^n}(Y_i+1)}{N_{Y^n}(Y_i)}, \qquad i\in[n],
\end{align*}
satisfies, for all $n\geq n_0(M)$,
\begin{align*}
\sup_{\theta^n\in\Theta_M^n}\TotReg(\widehat\theta^{\Rob,n};\theta^n) \leq \frac{C_M}{n}\Big(\frac{\log n}{\log\log n}\Big)^2 .
\end{align*}
In the EB setting, \cite[Theorem~2]{polyanskiy2021sharp} shows that Robbins' original estimator attains the minimax regret, and \cite[Section~4]{polyanskiy2021sharp} remarks that it is not obvious whether their analysis applies to the compound regret \eqref{eq:compound_regret}. Theorem~\ref{thm:compound_robbins} proves that Robbins' estimator attains the same rate in $\Theta_M^n$, by an argument that starts from the same SURE-based basic inequality (\ref{eq:eb-light-proof-sketch}) as our general analysis. We believe that the same holds for $\Theta_{\subExp(s)}^n$, but we do not pursue this here.

We conclude this subsection with a proof sketch of Theorem~\ref{thm:comp_light}. Fix a comparator $q\in\cF$, let $\delta_f=q-f$ as before, and define the compound loss relative to $q$,
\begin{align}\label{eq:comp-loss-sketch}
\phi_f(y,\theta) := (f(y)-\theta)^2-(q(y)-\theta)^2.
\end{align}
For a function $g$ of $(y,\theta)$, extend \eqref{eq:En_notation} as
\begin{align*}
\E_n[g]:=\frac1n\sum_{i=1}^ng(Y_i,\theta_i), \qquad \E_{G_n}[g]:=\frac1n\sum_{i=1}^n\E_{\theta_i}[g(Y,\theta_i)].
\end{align*}
Since $\theta_{G_n}$ is the Bayes rule under $G_n$, we have $\E_{G_n}[\phi_f]=\E_{G_n}[(f-\theta_{G_n})^2]-\E_{G_n}[(q-\theta_{G_n})^2]$ for every fixed $f$. Thus the compound regret decomposes as
\begin{align}\label{eq:comp-proof-sketch}
\TotReg(\widehat\theta^n;\theta^n) = \E_{\theta^n}[\E_n\phi_{\widehat f}]+\E_{G_n}[(q-\theta_{G_n})^2] = \underbrace{\E_{\theta^n}\Big[\E_{G_n}\big[(\widehat f-\theta_{G_n})^2\big]\Big]}_{(I)} + \underbrace{\E_{\theta^n}\Big[(\E_n-\E_{G_n})\phi_{\widehat f}\Big]}_{(\II)},
\end{align}
where $(I)$ is the EB regret of $\widehat f$ under the compound model \eqref{eq:compound_model}, and $(\II)$ is the expected fluctuation of the compound loss. For Theorem~\ref{thm:comp_light}, we take $q=\theta_{G_n}$ and bound the two terms before taking expectations. Indeed, the left side of \eqref{eq:comp-light-regret} is
\begin{align*}
\E_n\phi_{\widehat f}=\E_{G_n}\big[\delta_{\widehat f}^2\big]+(\E_n-\E_{G_n})\phi_{\widehat f}.
\end{align*}

The first term is the analogue of the left side of \eqref{eq:light_EB_hp} under the prior $G_n$, where the counts $Y^n$ are independent with average law $f_{G_n}$ and can have different distributions. The probabilistic tools behind the three ingredients in the proof sketch of Theorem~\ref{thm:eb_light}, namely Lemmas~\ref{lem:constraint_light} and~\ref{lemma:cauchy-schwarz} and Theorem~\ref{thm:talagrand}, hold for such $Y^n$. The same argument therefore bounds both $\E_{G_n}[\delta_{\widehat f}^2]$ and $\E_n[\delta_{\widehat f}^2]$ by the right side of \eqref{eq:comp-light-regret} with high probability (Lemma~\ref{lem:compound-1.1}).

For the second term, grouping the observations by their count $y$ gives, for every bounded $f$,
\begin{align*}
(\E_n-\E_{G_n})\phi_f = \sum_{y\geq0}\Big(\frac{N_{Y^n}(y)}{n}-f_{G_n}(y)\Big)\delta_f(y)^2 - 2\sum_{y\geq0}\delta_f(y)\cdot\frac1n\sum_{i=1}^n\big(q(y)-\theta_i\big)\bm{1}\{Y_i=y\}.
\end{align*}
For every fixed $f$, both sums have mean zero. To handle the dependence of $\widehat f$ on $Y^n$, we restrict the second sum to $y\leq y_{\max}$ and take the supremum over $f$ with $\pnorm{f}{\infty}\leq f_{\max}$ and $\E_{G_n}[\delta_f^2\bm{1}_{Y\leq y_{\max}}]\leq r^2$. Cauchy--Schwarz and a variance bound show that the expected supremum is at most $Cr\theta_{\max}\sqrt{y_{\max}/n}$. We then apply Talagrand's inequality and choose $r$ so that the resulting bound is at most $r^2$. Scaling $\delta_f$ for functions outside this ball and combining the two sums gives, with high probability,
\begin{align*}
(\E_n-\E_{G_n})\phi_{\widehat f} \leq \E_n\big[\delta_{\widehat f}^2\big] + C\frac{y_{\max}\theta_{\max}^2+\theta_{\max}f_{\max}\log(1/\delta)}{n}
\end{align*}
(Lemmas~\ref{lem:compound-cs} and~\ref{lem:comp-light-transfer}). Combining the two bounds gives \eqref{eq:comp-light-regret} since $\theta_{\max}\leq y_{\max}$.

\subsubsection{Heavy-tailed case}

We now turn to the compound counterpart of Theorem~\ref{thm:eb_finite_moment}. For $p\geq1$ and $M_p \geq 0$, consider the mean vectors whose empirical distribution $G_n$ belongs to the moment class $\cG_p(M_p)$ in \eqref{eq:finite_moment_class}, that is,
\begin{align}
\Theta_p^n(M_p) := \Big\{\theta^{n} \in \R_+^n : \frac{1}{n}\sum_{i=1}^n \theta_i^p \leq M_p \Big\}.
\end{align}
Let $\widehat f^{\Bayes,\rho}$ be the regularized Bayes-form SURE estimator defined through \eqref{eq:sure_heavy_tail}, now computed from the counts \eqref{eq:compound_model}, and let
\begin{align}\label{eq:compound_def_ht}
\widehat\theta^{\Bayes,\rho,n}:=\big(\widehat f^{\Bayes,\rho}(Y_1),\ldots,\widehat f^{\Bayes,\rho}(Y_n)\big)
\end{align}
be the corresponding compound estimator. The following theorem bounds its regret \eqref{eq:compound_regret} uniformly over $\Theta_p^n(M_p)$. Its proof is given in Section~\ref{section:comp_heavy_proof}.

\begin{thm}\label{thm:comp_finite_moment}
There exist universal constants $B,C>0$ such that the following holds. Fix $p\geq1$, $M_p\geq0$, and $n\geq3$. Let $\rho=n^{-B}$. Then, for the compound estimator $\widehat\theta^{\Bayes,\rho,n}$ defined above,
\begin{align}\label{eq:comp_finite_moment_rate}
\sup_{\theta^n\in\Theta_p^n(M_p)} \TotReg(\widehat\theta^{\Bayes,\rho,n};\theta^n) \leq C\Big(n^{-\frac{2(p-1)}{2p+1}}M_p^{\frac{3}{2p+1}} + \frac{1}{n}\Big)\log^7 n.
\end{align}
\end{thm}

The bound \eqref{eq:comp_finite_moment_rate} coincides with \eqref{eq:finite_moment_EB_rate}, with the moment condition now imposed on the empirical distribution $G_n$ of the means. As in the EB setting, neither the fitting class nor the choice $\rho=n^{-B}$ depends on $p$ or $M_p$, so the estimator adapts to both. For fixed $p>1$ and $M_p>0$, the rate in $n$ is minimax optimal up to logarithmic factors \cite[discussion following Theorem 5]{liang_2026_sharp_meanfield_analysis}.

We conclude this subsection with a proof sketch of Theorem~\ref{thm:comp_finite_moment}, which combines the proof sketches of Theorems~\ref{thm:eb_finite_moment} and~\ref{thm:comp_light}. Write $\widehat f=\widehat f^{\Bayes,\rho}$. As in the proof sketch of Theorem~\ref{thm:eb_finite_moment}, let $M\geq\log(1/\rho)$ be a parameter to be chosen at the end, and let $A=\ceil{C_A M}$ be the cutoff on the counts. We use the decomposition \eqref{eq:comp-proof-sketch} into the EB regret $(I)$ and the fluctuation $(\II)$ of the compound loss \eqref{eq:comp-loss-sketch}, now with the comparator $q=\theta_{G_n}(\cdot;\rho)\in\cF^{\Bayes,\rho}$.

As in the light-tailed case, the argument for the EB regret carries over to counts that are independent but not identically distributed and bounds $(I)$ by $M^{3/2}/n+M_pM^{1-p}$, up to logarithmic factors (Lemmas~\ref{lem:heavy_approximation} and~\ref{lem:comp_heavy_lemma1}). For $(\II)$, the elementary argument of the light-tailed case is no longer available, since the means are not bounded. Instead, we control $(\E_n-\E_{G_n})\phi_f$ uniformly over $f\in\cF^{\Bayes,\rho}$ by the same empirical process techniques as in the proof sketch of Theorem~\ref{thm:eb_finite_moment}, which bounds $(\II)$ by the same quantity (Lemmas~\ref{lem:comp-heavy-uniform-process} and~\ref{lem:comp-heavy-transfer-2}). In the main regime $M_p<n^{2p}$, choosing $M=\max\{C_0\log n,(nM_p)^{2/(2p+1)}\}$ with $C_0\geq B$ as in the EB case then bounds both $(I)$ and $(\II)$ by $CM^{3/2}\log^{11/2} n/n$, yielding \eqref{eq:comp_finite_moment_rate}.

\section{Numerical experiments}\label{sec:experiments}

This section compares the SURE-based estimators of Section~\ref{sec:Main-Results} with the NPMLE \cite{kiefer1956consistency,laird1978nonparametric,jiang2009general}, which fits the prior by likelihood instead of SURE. Section~\ref{sec:exp_algorithm} describes the estimators and their computation. Sections~\ref{sec:exp_classes} and~\ref{sec:exp_misspecified} report simulations in which the fitting class does and does not contain the Bayes rule, respectively, and Section~\ref{sec:exp_nba} compares the two classes of methods on NBA scoring data.

\subsection{Estimators and computation}\label{sec:exp_algorithm}

We compare four estimators. Let $A_n:=\max_{i\in[n]}Y_i$ denote the largest observed count. The unstructured SURE estimator $\widehat f^{\Rob,K}$ with $K=A_n$ is given in closed form by \eqref{eq:robbins_clipped}, and the monotone SURE estimator $\widehat f^{\mono}$ is a weighted isotonic regression \cite[Lemma~1]{jana2023empirical}, computed exactly by the pool-adjacent-violators algorithm \cite{ayer1955empirical,barlow1972statistical}. The Bayes-form SURE estimator and the NPMLE are both of the form $\theta_{\widehat G}(\cdot;\rho)$ in \eqref{eq:reg_bayes_rule} with $\rho=n^{-2}$, where $\widehat G$ minimizes over $G\in\cP([0,A_n])$, respectively,
\begin{align}\label{eq:exp_objectives}
\cL(G):=\SURE\big(\theta_G(\cdot;\rho)\big)
\end{align}
and the negative log-likelihood $-\frac1n\sum_{i=1}^n\log f_G(Y_i)$. The former is the estimator $\widehat f^{\Bayes,\rho}$ of Theorem~\ref{thm:eb_finite_moment}, except that the support of $G$ is restricted to $[0,A_n]$ and that the theorem takes $\rho=n^{-B}$ for a sufficiently large universal constant $B$. The choice of $\rho$ matters only for the two heavy-tailed priors of Section~\ref{sec:exp_classes}, where the regret at $n=6400$ is $1.3$ to $2.1$ times larger with $\rho=n^{-3}$ (not shown).

We minimize both objectives by the same algorithm, adapted from the Wasserstein--Fisher--Rao gradient-flow algorithm of \cite{yan2024learning} for the NPMLE in Gaussian mixtures: $G$ is represented by weighted atoms, and each iteration takes a gradient step on the atoms and updates their weights multiplicatively. Algorithm~\ref{alg:wfr} in Appendix~\ref{app:exp_algorithm} gives the details, and Appendix~\ref{app:exp_checks} compares it with the Frank--Wolfe solver of \cite{han2025besting} for the NPMLE and with SURE-PM \cite{ghosh2025stein} for $\cL$.

\subsection{Correctly specified classes}\label{sec:exp_classes}

\begin{figure}[!h]
\centering
\includegraphics[width=\linewidth]{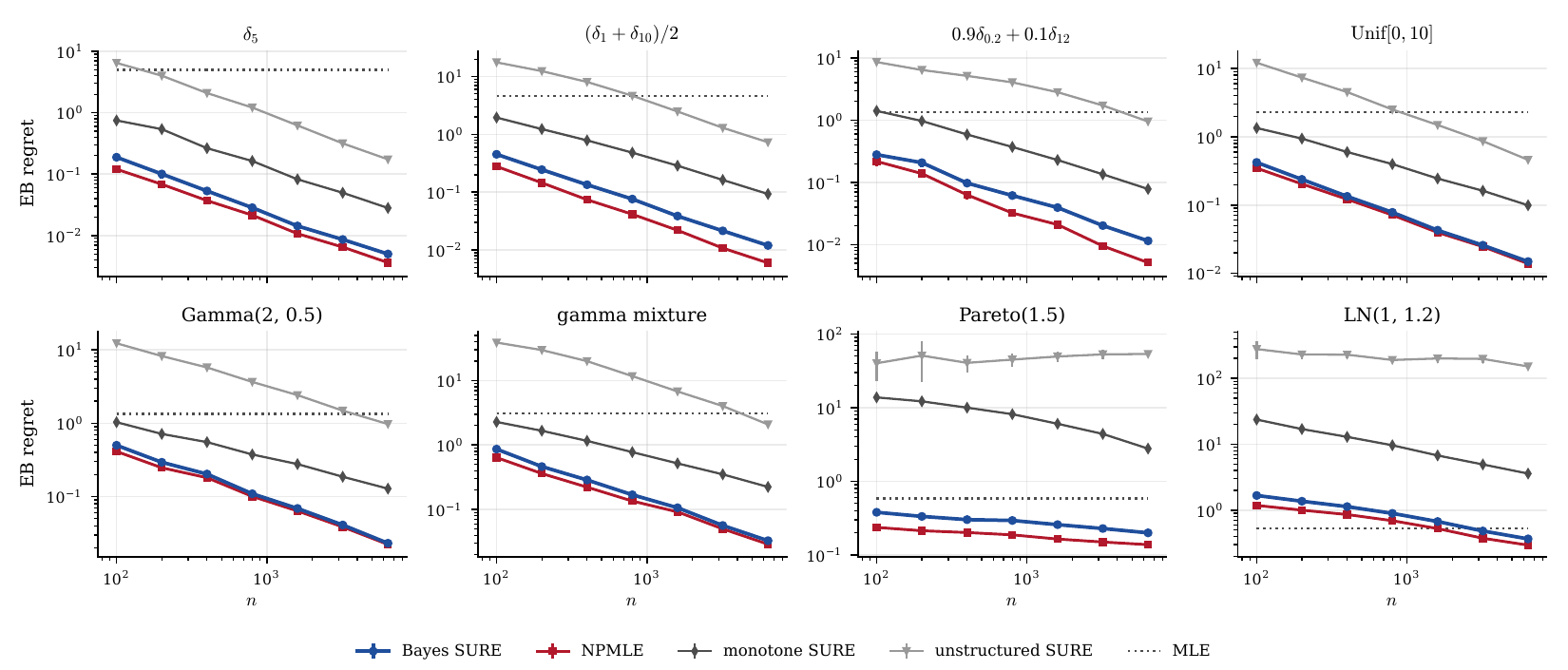}
\caption{Mean EB regret against $n$ on log scales, over $200$ samples, with $\pm2$ standard errors. Dotted: the MLE $f(y)=y$. Gamma laws are parametrized by shape and rate, the gamma mixture is $0.6\,\mathrm{Gamma}(4,4)+0.4\,\mathrm{Gamma}(20,1.5)$, Pareto$(1.5)$ has density proportional to $\theta^{-5/2}$ on $[0.5,500]$, and $\mathrm{LN}(1,1.2)$ is the law of $\theta$ with $\log\theta\sim\mathcal N(1,1.2^2)$.}
\label{fig:exp_regret}
\end{figure}

We use the eight priors in Figure~\ref{fig:exp_regret}: six light-tailed priors (four with bounded support and two with subexponential tails), covered by Corollary~\ref{cor:light-EB-examples}, and two heavy-tailed priors, the setting of Theorem~\ref{thm:eb_finite_moment}. For each prior and each $n\in\{100,200,400,\dots,6400\}$, we draw $200$ independent samples $Y^n=(Y_1,\dots,Y_n)$ and compute the EB regret \eqref{eq:EB_regret} of each estimator exactly. Figure~\ref{fig:exp_regret} shows the mean regret as a function of $n$, together with the regret of the MLE $f(y)=y$, and Table~\ref{tab:exp_classes} gives the values at $n=6400$.

For the light-tailed priors, the regrets of the Bayes-form SURE estimator and of the NPMLE decrease at the same rate in $n$, with a smaller constant for the NPMLE: at $n=6400$, their ratio is $1.04$ to $1.13$ for the uniform and gamma priors, and $1.4$ to $2.2$ for the three discrete priors. Both are at least $5$ and $30$ times more accurate than the monotone and unstructured SURE estimators, respectively; see Table~\ref{tab:exp_uniform} for the gap to the monotone SURE estimator as the support of the prior grows. For the heavy-tailed priors, the monotone and unstructured SURE estimators are worse than the MLE, whereas the Bayes-form SURE estimator and the NPMLE improve on it by factors of $1.4$ to $4.2$ at $n=6400$.

\begin{table}[!htbp]
\centering\small
\caption{EB regret of the NPMLE at $n=6400$ (mean over $200$ samples), and the regret of the other estimators divided by it. These are the rightmost points of Figure~\ref{fig:exp_regret}.}
\label{tab:exp_classes}
\begin{tabular}{l c cccc}
\toprule
& & \multicolumn{4}{c}{regret relative to the NPMLE}\\
\cmidrule(lr){3-6}
prior & NPMLE ($\times10^{-3}$) & Bayes SURE & monotone SURE & unstructured SURE & MLE\\
\midrule
\multicolumn{6}{l}{\emph{bounded support}} \\
$\delta_5$ & 3.63 & 1.38 & 7.8 & 48 & 1400 \\
$\frac12(\delta_1+\delta_{10})$ & 6.00 & 2.01 & 16 & 120 & 770 \\
$0.9\delta_{0.2}+0.1\delta_{12}$ & 5.14 & 2.24 & 15 & 190 & 260 \\
$\Unif[0,10]$ & 13.8 & 1.07 & 7.2 & 33 & 170 \\
\multicolumn{6}{l}{\emph{subexponential tails}} \\
$\mathrm{Gamma}(2,0.5)$ & 22.3 & 1.04 & 5.8 & 44 & 60 \\
gamma mixture & 29.1 & 1.13 & 7.7 & 72 & 110 \\
\multicolumn{6}{l}{\emph{heavy tails}} \\
Pareto$(1.5)$ & 138 & 1.45 & 20 & 390 & 4.2 \\
$\mathrm{LN}(1,1.2)$ & 295 & 1.24 & 12 & 510 & 1.8 \\
\bottomrule
\end{tabular}
\end{table}

The gap between the Bayes-form SURE estimator and the NPMLE comes with two caveats. For the heavy-tailed priors, Algorithm~\ref{alg:wfr} has not converged to a minimizer of $\cL$ after $2000$ iterations, although running it longer does not reduce the regret (Appendix~\ref{app:exp_algorithm}). For the uniform and gamma priors, the gap depends on the solver used for the NPMLE: the Frank--Wolfe fit of \cite{han2025besting} has $22$ to $24\%$ less regret than that of Algorithm~\ref{alg:wfr}, despite a lower likelihood (Appendix~\ref{app:exp_checks}).

\subsection{Misspecified classes}\label{sec:exp_misspecified}

We now fit classes of priors that are misspecified and do not contain $G_\star$. For each class, the SURE fit minimizes SURE and the likelihood fit maximizes the likelihood over the class. Their targets differ: the SURE fit targets the rule in the class with the smallest risk, since $\E_{G_\star}[\SURE(f)]$ is the risk of $f$ up to a constant, whereas the likelihood fit targets the prior $G$ in the class whose marginal $f_G$ is closest to $f_{G_\star}$ in Kullback--Leibler divergence \cite{white1982maximum}.

We consider gamma priors and priors with $J\in\{3,5\}$ atoms. For $G=\mathrm{Gamma}(a,b)$, the Bayes rule is linear, $\theta_G(y)=(y+a)/(1+b)$; the likelihood fit is the negative binomial MLE, and the SURE fit is $f(y)=\widehat\alpha y+(1-\widehat\alpha)\bar Y$ with $\widehat\alpha=(1-\bar Y/\widehat\sigma^2)_+$, where $\bar Y$ and $\widehat\sigma^2$ are the empirical mean and variance of $Y^n$. For priors with $J$ atoms, the likelihood fit is computed by EM and the SURE fit by minimizing $\SURE(\theta_G)$ with Adam, started from the likelihood fit and four other points; both fitted priors $\widehat G$ are used through $\theta_{\widehat G}(\cdot;\rho)$ with $\rho=n^{-2}$. Table~\ref{tab:exp_misspecified} reports the ratio of the regrets of the two fits on the samples of Section~\ref{sec:exp_classes} with $n=6400$.

\begin{table}[!htbp]
\centering\small
\caption{Regret of the SURE fit divided by the regret of the likelihood fit of the same class, at $n=6400$ (means over $200$ samples). Bold: the SURE fit is better by more than two standard errors of the paired difference. In parentheses: the class contains the Bayes rule (for $\delta_5$ in the gamma class, as a limit).}
\label{tab:exp_misspecified}
\begin{tabular}{l ccc}
\toprule
prior & gamma & $3$ atoms & $5$ atoms\\
\midrule
$\delta_5$ & (1.01) & (1.53) & (1.73) \\
$\frac12(\delta_1+\delta_{10})$ & \textbf{0.96} & (2.18) & (2.01) \\
$0.9\delta_{0.2}+0.1\delta_{12}$ & \textbf{0.99} & (4.08) & (4.10) \\
$\Unif[0,10]$ & \textbf{0.90} & \textbf{0.94} & 1.07 \\
$\mathrm{Gamma}(2,0.5)$ & (1.20) & \textbf{0.90} & 0.99 \\
gamma mixture & \textbf{0.97} & \textbf{0.71} & 0.95 \\
Pareto$(1.5)$ & \textbf{0.25} & \textbf{0.85} & 1.09 \\
$\mathrm{LN}(1,1.2)$ & \textbf{0.43} & 0.98 & \textbf{0.90} \\
\bottomrule
\end{tabular}
\end{table}

The entries of Table~\ref{tab:exp_misspecified} fall into two groups. In the $8$ entries in parentheses, the class contains the Bayes rule $\theta_{G_\star}$, and the likelihood fit has smaller regret, by a factor of up to $4.1$. In the other $16$ entries, the class does not contain it, and the SURE fit has smaller regret in $14$ of them, by more than two standard errors in $11$; the two exceptions are the five-atom class under the uniform and Pareto priors. The gain is largest for the gamma class under the two heavy-tailed priors, where the ratio is $0.25$ and $0.43$. These findings are consistent with those of \cite{xie2012sure,ghosh2025stein} in the Gaussian model.

\subsection{NBA scoring}\label{sec:exp_nba}

We now compare the two criteria on NBA box scores from the regular seasons 2010--11 to 2023--24 \cite{nbadata2024}. As in \cite{brown2008season,teh2025solving}, we observe each season only up to a split point at $10\%$, $25\%$ or $50\%$ of the schedule, and hold out the rest for evaluation. Let $X_i$ be the number of shots made by player $i$ before the split and $m_i$ the minutes played by then. We model $X_i\mid\theta_i\sim\Poi(\theta_i)$ and estimate the rates $\theta_i$ separately in each of the $14$ seasons, for three-pointers, field goals and points (see Appendix~\ref{app:exp_other} for details).

We consider four models for the prior, each fitted by SURE and by likelihood as in Section~\ref{sec:exp_misspecified}: a nonparametric prior and a gamma prior, each with and without the minutes $m_i$. With minutes, the nonparametric model takes $\theta_i=m_i\lambda_i$ with $\lambda_i\sim G$, and the gamma model lets the prior mean depend on $m_i$; we call the latter the gamma regression. SURE still applies, since the identity behind \eqref{eq:SURE_def} holds conditionally on $m_i$. The nonparametric model without minutes is the setting of Section~\ref{sec:exp_classes}, whereas the other three restrict the prior, and none of them is exactly right.

For the evaluation, let $Y_i$ be the count of player $i$ after the split and $r_i$ the ratio of the minutes played after and before it. If the per-minute rate of each player does not change during the season, then $Y_i/r_i$ is an unbiased proxy for $\theta_i$, and for any two estimators $\widehat\theta^{(1)}$ and $\widehat\theta^{(2)}$,
\begin{align}\label{eq:nba_loss}
\E\Big[\frac1n\sum_{i}\Big(\big(Y_i/r_i-\widehat\theta^{(1)}_i\big)^2-\big(Y_i/r_i-\widehat\theta^{(2)}_i\big)^2\Big)\Big]
=\frac1n\sum_{i}\E\big[(\widehat\theta^{(1)}_i-\theta_i)^2-(\widehat\theta^{(2)}_i-\theta_i)^2\big].
\end{align}
We report the \emph{gain} of each estimator, defined as the percentage of the error of the MLE $\widehat\theta_i=X_i$ that it removes.

\begin{figure}[!htbp]
\centering
\includegraphics[width=\linewidth]{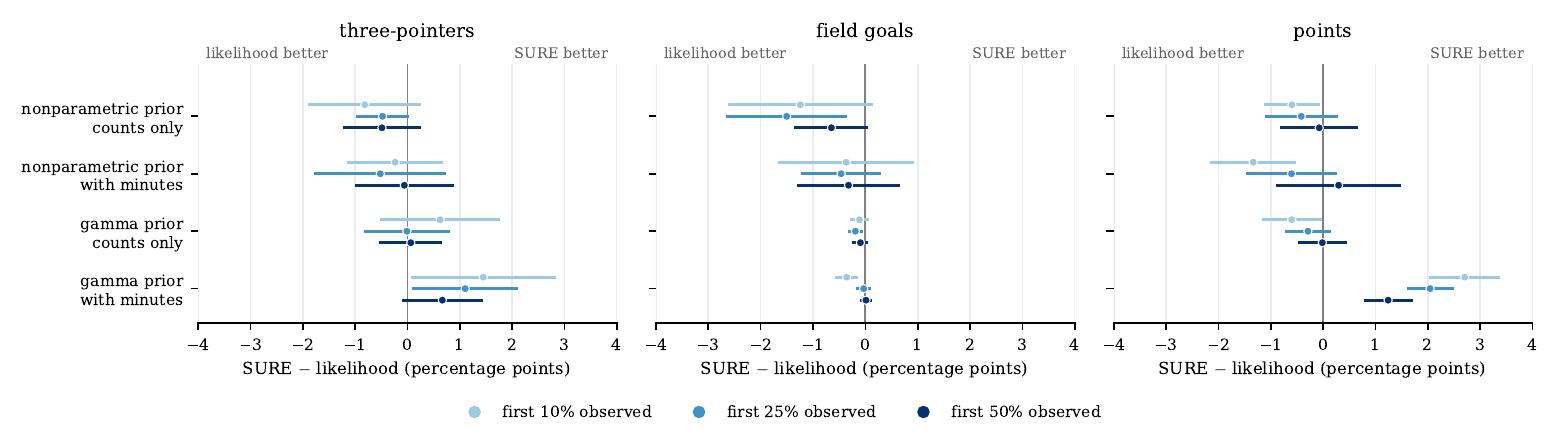}
\caption{Gain of the SURE fit minus gain of the likelihood fit of the same prior model, in percentage points of the MLE's error, mean over $14$ seasons with $\pm2$ standard errors. Positive values favor SURE.}
\label{fig:exp_nba_pairs}
\end{figure}

Figure~\ref{fig:exp_nba_pairs} shows the difference between the gains of the SURE fit and of the likelihood fit, and Table~\ref{tab:exp_nba} in Appendix~\ref{app:exp_other} gives the gains. For the two nonparametric models, the likelihood fit is better in all but one of the $18$ cases, by at most $1.5$ percentage points, in line with Section~\ref{sec:exp_classes}. For the gamma regression, the SURE fit is better on points in every season and at every split, by $1.2$ to $2.7$ percentage points on average, and on three-pointers in $9$ to $11$ of the $14$ seasons, whereas the two fits are within $0.4$ percentage points on field goals. For the gamma model without minutes, the two fits are within $0.6$ percentage points. The advantage of SURE under misspecification in Section~\ref{sec:exp_misspecified} is therefore visible only for the gamma regression, where it is modest.

Finally, SURE is used here as a fitting criterion and not as an estimate of the error: for $99\%$ of the fits, the SURE-based estimate of the error is smaller than the held-out estimate, by a median factor of $2.2$. Both estimates rely on the Poisson variance, whereas the differences in \eqref{eq:nba_loss} do not, which is why all comparisons above are based on \eqref{eq:nba_loss}.

\section{Proof of Theorem \ref{thm:eb_light} (EB light-tailed)}\label{section:eb_light_proof}

\subsection{Preliminary bounds}

Throughout the proof, we assume without loss of generality that $y_{\max}\geq f_{\max}$ and $y_{\max}$ is an integer. Replacing $y_{\max}$ by $\floor{y_{\max}\vee f_{\max}}+1$ changes the right side of \eqref{eq:light_EB_hp} by at most a universal factor. Since $\{Y\geq\floor{y_{\max}\vee f_{\max}}+1\}\subseteq\{Y>y_{\max}\}$, \eqref{eq:number_condition} holds with $Y\geq y_{\max}$ at the new cutoff. We first show that the regrets under $G_\star$ and $\bar G_\star$ are close, so that we can focus on bounding the conditional regret under $\bar G_\star$ from here on. The proof is inspired by \cite[Lemma 7]{jana2023empirical}.

\begin{lemma}\label{lem:light-truncation}
Let $G_\star$ be a distribution supported on $\R_+$ with $\mmse(G_\star) < \infty$. Let $\theta_{\max} \geq 1$ be any deterministic real number such that $\P_{G_\star}(\theta \leq \theta_{\max})>0$. Define the truncated prior $\bar{G}_\star$ via $\bar{G}_\star(\cdot) = G_\star(\cdot\mid\theta \leq \theta_{\max})$. Then for any fixed decision rule $\widehat f:\bN\to[0,f_{\max}]$, we have
\begin{align*}
\Reg(\widehat f; G_\star) \leq \Reg(\widehat f; \bar G_\star) + f_{\max}^2\P_{G_\star}(\theta>\theta_{\max}) + \E_{G_\star}\big[\theta^2\bm{1}_{\theta>\theta_{\max}}\big],
\end{align*}
where the expectations in (\ref{eq:EB_regret}) are taken over the test pair $(\theta,Y)$ only.
\end{lemma}
\begin{proof}
In $\Reg(\widehat f; G_\star) = \E_{G_\star} \big(\widehat f(Y) - \theta_{G_\star}(Y)\big)^2$, write the generation of $Y$ as $Y\mid\theta \sim \Poi(\theta)$ where $\theta \sim G_\star$. Define the event $E = \{\theta \leq \theta_{\max}\}$. Applying the identity in (\ref{eq:EB_regret}), we have
\begin{align}\label{eq:trunc-regret-decomp}
\notag\Reg(\widehat f;G_\star) &= \E_{G_\star}\big[\big(\widehat{f}(Y) - \theta_{G_\star}(Y)\big)^2
\big]\\
\notag&= \E_{G_\star}\big[\big(\widehat f(Y) - \theta\big)^2\big] - \mmse(G_\star)\\
\notag &= \E_{G_\star}\big[\big(\widehat{f}(Y) - \theta\big)^2\bm{1}_E\big] + \E_{G_\star}\big[\big(\widehat{f}(Y) - \theta\big)^2\bm{1}_{E^c}\big] - \mmse(G_\star)\\
&= \E_{\bar G_\star}\big[\big(\widehat{f}(Y) - \theta\big)^2\big]\cdot \P_{G_\star}(E) + \E_{G_\star}\big[\big(\widehat{f}(Y) - \theta\big)^2\bm{1}_{E^c}\big] - \mmse(G_\star)
\end{align}
where the last step follows from the fact that
\begin{align*}
\E_{G_\star}\big[\big(\widehat{f}(Y) - \theta\big)^2\bm{1}_E\big] = \E_{G_\star}\big[\big(\widehat{f}(Y) - \theta\big)^2\bm{1}_E\mid E\big]\P_{G_\star}(E) = \E_{\bar G_\star}\big[\big(\widehat{f}(Y) - \theta\big)^2\big]\cdot \P_{G_\star}(E).
\end{align*}
On the other hand, we have
\begin{align*}
\mmse(G_\star) &= \E_{G_\star}\big[\big(\theta_{G_\star}(Y) - \theta\big)^2\big]\geq \E_{G_\star}\big[\big( \theta_{G_\star}(Y) - \theta\big)^2 \bm{1}_E\big] = \E_{\bar{G}_\star}\big[\big(\theta_{G_\star}(Y) - \theta\big)^2\big]\P_{G_\star}(E)\\
&\geq \E_{\bar{G}_\star}\big[\big(\theta_{\bar G_\star}(Y) - \theta\big)^2\big]\P_{G_\star}(E) = \mmse(\bar G_\star)\P_{G_\star}(E).
\end{align*}
Combining the above two displays yields that
\begin{align*}
\Reg(\widehat f;G_\star) &\leq \P_{G_\star}(E)\big(\E_{\bar G_\star}\big[\big(\widehat{f}(Y) - \theta\big)^2\big] - \mmse(\bar G_\star)\big) + \E_{G_\star}\big[\big(\widehat{f}(Y) - \theta\big)^2\bm{1}_{E^c}\big]\\
&\leq \Reg(\widehat f;\bar G_\star) + \E_{G_\star}\big[\big(\widehat{f}(Y) - \theta\big)^2\bm{1}_{E^c}\big],
\end{align*}
where the last step further applies the fact that $\Reg(\widehat f;\bar G_\star) = \E_{\bar G_\star}\big[\big(\widehat{f}(Y) - \theta\big)^2\big]  - \mmse(\bar G_\star)$. It remains to note that, since $0\leq\widehat f\leq f_{\max}$,
\begin{align*}
\E_{G_\star}\big[\big(\widehat{f}(Y) - \theta\big)^2\bm{1}_{E^c}\big] \leq f_{\max}^2\P_{G_\star}(\theta>\theta_{\max}) + \E_{G_\star}\big[\theta^2\bm{1}_{\theta>\theta_{\max}}\big],
\end{align*}
as desired.
\end{proof}

From now on, we focus on bounding the conditional regret under $\bar G_\star$. The assumptions of Theorem \ref{thm:eb_light} are in force, and $Y_1,\ldots,Y_n$ are i.i.d.\ draws from $f_{\bar G_\star}$, so that every probability statement without a subscript is under $\bar G_\star$. The only exceptions are Lemmas \ref{lem:constraint_light} and \ref{lemma:cauchy-schwarz}, which are stated for general independent observations as they are reused in Section \ref{section:comp_light_proof}. We start with a few lemmas that reduce the analysis to bounding certain empirical processes.

\begin{lemma}\label{lem:basic_light}
Recall $\eta_n$ in (\ref{eq:erm_obj}). The following deterministic bound holds:
\begin{align*}
\frac{1}{n}\sum_{i=1}^n \big(\widehat f(Y_i) - \theta_{\bar{G}_\star }(Y_i)\big)^2 &\leq \frac{2}{n}\sum_{i=1}^n \Big[\theta_{\bar{G}_\star}(Y_i)\big(\theta_{\bar{G}_\star }(Y_i) - \widehat f(Y_i)\big) + Y_i\big(\widehat f(Y_i-1) - \theta_{\bar{G}_\star }(Y_i-1)\big)\Big] + \eta_n.
\end{align*}
\end{lemma}
\begin{proof}
Since $\theta_{\bar{G}_\star}(\cdot) \in \cF$ and $\SURE(\widehat f) = \SURE(\widetilde f)$ with the latter satisfying (\ref{eq:erm_obj}), we have
\begin{align*}
\frac{1}{n}\sum_{i=1}^n \Big[\widehat{f}^2(Y_i) - 2Y_i \widehat{f}(Y_i-1)\Big] \leq \frac{1}{n}\sum_{i=1}^n \Big[\theta_{\bar{G}_\star}^2(Y_i) - 2Y_i \theta_{\bar{G}_\star}(Y_i-1)\Big] + \eta_n,
\end{align*}
which further implies that
\begin{align*}
&\frac{1}{n}\sum_{i=1}^n \big(\widehat f(Y_i) - \theta_{\bar{G}_\star}(Y_i)\big)^2\\
&\leq \frac{1}{n}\sum_{i=1}^n \big(\widehat f(Y_i) - \theta_{\bar{G}_\star}(Y_i)\big)^2 + \bigg(\frac{1}{n}\sum_{i=1}^n \Big[\theta_{\bar{G}_\star}^2(Y_i) - 2Y_i \theta_{\bar{G}_\star}(Y_i-1)\Big] - \frac{1}{n}\sum_{i=1}^n \Big[\widehat{f}^2(Y_i) - 2Y_i \widehat{f}(Y_i-1)\Big]\bigg) + \eta_n\\
&= \frac{2}{n}\sum_{i=1}^n \Big[\theta_{\bar{G}_\star}(Y_i)\big(\theta_{\bar{G}_\star}(Y_i) - \widehat{f}(Y_i)\big) + Y_i\big(\widehat f(Y_i-1) - \theta_{\bar{G}_\star}(Y_i-1)\big)\Big] + \eta_n,
\end{align*}
as desired.
\end{proof}

\begin{lemma}\label{lem:Wbound-implies-error-bound}
Define the event
\begin{align}\label{eq:event_E1}
\cE_1 := \Big\{\max_{i\in[n]} Y_i \leq y_{\max}, \pnorm{\widehat f}{\infty} \leq f_{\max}\Big\}. 
\end{align}
For any $f: \bN \rightarrow \R_+$, define the map $H_f:\bN \rightarrow \R$ by
\begin{align}\label{eq:def_hf}
H_f(y) := \theta_{\bar{G}_\star}(y)\big(\theta_{\bar{G}_\star}(y) - f(y)\big) + y\big(f(y-1) - \theta_{\bar{G}_\star}(y-1)\big),
\end{align}
where the second term is understood as $0$ when $y = 0$. For any $r \geq 0$, let
\begin{align}\label{eq:def_W_hat}
W(r) &:= \sup\Big\{(\E_n - \E_{\bar G_\star})H_f: \E_n (f - \theta_{\bar{G}_\star})^2 \leq r^2, \pnorm{f}{\infty} \leq f_{\max}\Big\}, 
\end{align}
where the supremum is taken over all $f: \bN \rightarrow \R_+$. Then $W(r)\geq 0$ for every $r \geq 0$, and the map $r\mapsto W(r)/r$ is non-increasing on $(0,\infty)$. Moreover, on the event $\cE_1$, every $r_0 > 0$ (possibly random) with $W(r_0) \leq r_0^2/2$ satisfies
\begin{align}\label{eq:basic_claim}
\frac{1}{n} \sum_{i=1}^n \big(\widehat f(Y_i) - \theta_{\bar{G}_\star}(Y_i)\big)^2 \leq r_0^2 + 2\eta_n.
\end{align}
\end{lemma}
\begin{remark}
We emphasize that in the current light-tailed setup, the empirical process supremum $W(r)$ of (\ref{eq:def_W_hat}) discards the structural constraint $f \in \cF$. In contrast, this constraint plays an essential role in the heavy-tailed case (see \eqref{eq:W_decomp_heavy} below) to achieve the optimal rate of regret.
\end{remark}
\begin{proof}
For every $f$ with $\pnorm{f}{\infty} \leq f_{\max}$, the integration by parts formula $\E[\theta g(Y)] = \E[Yg(Y-1)]$ gives $\E_{\bar G_\star} H_f = 0$, so that $W(r)$ is the supremum of $\E_n H_f$ over the set in (\ref{eq:def_W_hat}). Since $\theta_{\max} \leq f_{\max}$, the choice $f = \theta_{\bar G_\star}$ is admissible for every $r \geq 0$, and $H_{\theta_{\bar G_\star}} \equiv 0$; hence $W(r) \geq 0$.

Next we show that $r\mapsto W(r)/r$ is non-increasing. Fix $0<t\leq s$. For any $f$ admissible for $W(s)$, let
\begin{align*}
f_{t,s} := \theta_{\bar G_\star} + \frac{t}{s}\big(f-\theta_{\bar G_\star}\big).
\end{align*}
Since $0\leq \theta_{\bar G_\star}\leq \theta_{\max}\leq f_{\max}$ and $0\leq f\leq f_{\max}$, we have $0\leq f_{t,s}\leq f_{\max}$, and $\E_n(f_{t,s}-\theta_{\bar G_\star})^2 = (t/s)^2\,\E_n(f-\theta_{\bar G_\star})^2 \leq t^2$. Thus $f_{t,s}$ is admissible for $W(t)$. Since $f \mapsto H_f$ is affine with $H_{\theta_{\bar G_\star}} \equiv 0$, we also have $H_{f_{t,s}} = (t/s) H_f$. Therefore $W(t) \geq \E_n H_{f_{t,s}} = (t/s)\,\E_n H_f$, and taking the supremum over $f$ gives $W(t) \geq (t/s) W(s)$.

Finally we prove (\ref{eq:basic_claim}). Let $r_1^2 := \frac{1}{n}\sum_{i=1}^n \big(\widehat f(Y_i) - \theta_{\bar{G}_\star}(Y_i)\big)^2$. If $r_1 \leq r_0$ there is nothing to prove, so assume $r_1 > r_0$. On $\cE_1$ we have $\pnorm{\widehat f}{\infty} \leq f_{\max}$, so $\widehat f$ is admissible for $W(r_1)$ and $\E_n H_{\widehat f} \leq W(r_1)$. Combining this with Lemma \ref{lem:basic_light}, the monotonicity of $r \mapsto W(r)/r$, and $W(r_0) \leq r_0^2/2$,
\begin{align*}
r_1^2 \leq 2\E_n H_{\widehat f} + \eta_n \leq 2W(r_1) + \eta_n \leq \frac{2r_1}{r_0} W(r_0) + \eta_n \leq r_1 r_0 + \eta_n \leq \frac{r_1^2}{2} + \frac{r_0^2}{2} + \eta_n,
\end{align*}
which rearranges to $r_1^2 \leq r_0^2 + 2\eta_n$.
\end{proof}

\subsection{Bounds on empirical processes}\label{subsec:ep_bound_light}

Note that $\frac{1}{n} \sum_{i=1}^n \big(\widehat f(Y_i) - \theta_{\bar{G}_\star}(Y_i)\big)^2$ can be viewed as an empirical proxy of the EB regret $\Reg(\widehat f;\bar G_\star)$, and Lemma \ref{lem:Wbound-implies-error-bound} reduces the bound of this quantity to that of the empirical process $W(r)$ of (\ref{eq:def_W_hat}). 
We start by decomposing it as $W(r) \leq W_1(r) + W_2(r)$, where
\begin{align}\label{eq:W_decomp_light}
W_i(r) := \sup\Big\{(\E_n - \E_{\bar G_\star})H_{f,i}: \E_n (f - \theta_{\bar{G}_\star})^2 \leq r^2, \pnorm{f}{\infty} \leq f_{\max}\Big\}, \quad i = 1,2,
\end{align}
with
\begin{align}\label{eq:ep_decomposition_light}
H_{f,1}(y) = y\big(f(y-1) - \theta_{\bar{G}_\star}(y-1)\big), \quad H_{f,2}(y) = \theta_{\bar{G}_\star}(y)\big(\theta_{\bar{G}_\star}(y) - f(y)\big).
\end{align}
The following result allows us to switch the empirical $L^2$ constraint $\E_n (f - \theta_{\bar{G}_\star})^2 \leq r^2$ in $W_i$ to its population analogue with high probability. 

\begin{lemma}\label{lem:constraint_light}
Let $Y_1,\ldots,Y_n$ be independent $\bN$-valued observations satisfying $\frac{1}{n}\sum_{i=1}^n\P(Y_i=y)=f_G(y)$ for $y\in\bN$, where $G\in\cP([0,\theta_{\max}])$ and $1\leq\theta_{\max}\leq f_{\max}$. Define the indicator $I(y) = \bm{1}\{y \leq y_{\max}\}$. Then for any $\delta \in (0,1)$, it holds uniformly over the class $\{f:\bN\rightarrow\R_+ :\pnorm{f}{\infty} \leq f_{\max}\}$ that
\begin{align*}
\E_{G}\Big[\big(f(Y) - \theta_{G}(Y)\big)^2I(Y)\Big] \leq  2\E_n\Big[\big(f(Y) - \theta_{G}(Y)\big)^2I(Y)\Big] + C\frac{f_{\max}^2}{n}\Big(\theta_{\max} + \log(1/\delta)\Big)
\end{align*}
with probability at least $1-\delta$ for some universal $C > 0$.
\end{lemma}
\begin{proof}
Recall $N_{Y^n}(y)=\sum_{i=1}^n\bm{1}\{Y_i=y\}$. We start with
\begin{align*}
\E_G\big[(f-\theta_G)^2I\big] &= \sum_{y=0}^{y_{\max}} \big(f(y) - \theta_G(y)\big)^2 f_G(y), \\
\E_n\big[(f-\theta_G)^2I\big] &= \frac{1}{n}\sum_{i=1}^n \big(f(Y_i) - \theta_G(Y_i)\big)^2\bm{1}_{Y_i \leq y_{\max}} = \frac{1}{n}\sum_{y=0}^{y_{\max}}  \big(f(y) - \theta_G(y)\big)^2 N_{Y^n}(y).
\end{align*}
Since $0\leq\theta_G\leq\theta_{\max}\leq f_{\max}$ and $0\leq f\leq f_{\max}$, we have $(f(y)-\theta_G(y))^2\leq f_{\max}^2$ for every $y\in\bN$. For every $y$ with $N_{Y^n}(y)\geq nf_G(y)/2$, we also have $f_G(y)(f(y)-\theta_G(y))^2\leq 2n^{-1}N_{Y^n}(y)(f(y)-\theta_G(y))^2$. Consequently, simultaneously for all $f$ in the stated class,
\begin{align}\label{eq:constraint_light_reduction}
\E_{G}\big[(f - \theta_{G})^2I\big] \leq 2\E_n\big[(f - \theta_{G})^2I\big] + f_{\max}^2\sum_{y\geq0}f_G(y)\bm{1}\Big\{N_{Y^n}(y)<\frac{nf_G(y)}{2}\Big\}.
\end{align}
It therefore suffices to show that, with probability at least $1-\delta$,
\begin{align}\label{eq:constraint_light_goal}
\underbrace{\sum_{y<2\theta_{\max}}f_G(y)\bm{1}\Big\{N_{Y^n}(y)<\frac{nf_G(y)}{2}\Big\}}_{(I)} + \underbrace{\sum_{y\geq2\theta_{\max}}f_G(y)\bm{1}\Big\{N_{Y^n}(y)<\frac{nf_G(y)}{2}\Big\}}_{(\II)} \leq C\frac{\theta_{\max}+\log(1/\delta)}{n}.
\end{align}
We will use the following consequence of the multiplicative Chernoff bound. For any deterministic $A\subseteq\bN$, the indicators $\bm{1}\{Y_i\in A\}$, $i\in[n]$, are independent, and $\sum_{i=1}^n\P(Y_i\in A)=n\sum_{y\in A}f_G(y)$, hence
\begin{align}\label{eq:constraint_light_chernoff}
\P\Big(\sum_{y\in A}N_{Y^n}(y)<\frac{n}{2}\sum_{y\in A}f_G(y)\Big) \leq \exp\Big(-\frac{n}{8}\sum_{y\in A}f_G(y)\Big).
\end{align}

To bound $(I)$, fix $t>0$. On the event $\{(I)>t\}$, the random set $A=\{y<2\theta_{\max}:N_{Y^n}(y)<nf_G(y)/2\}$ satisfies $\sum_{y\in A}f_G(y)=(I)>t$ and $\sum_{y\in A}N_{Y^n}(y)<\frac n2\sum_{y\in A}f_G(y)$. The set $\{y\in\bN:y<2\theta_{\max}\}$ has at most $2\theta_{\max}+1\leq3\theta_{\max}$ elements, hence at most $2^{3\theta_{\max}}$ subsets. Applying \eqref{eq:constraint_light_chernoff} to every deterministic subset $A$ with $\sum_{y\in A}f_G(y)>t$ and taking a union bound, we obtain
\begin{align*}
\P\big((I)>t\big) \leq 2^{3\theta_{\max}}\exp\Big(-\frac{nt}{8}\Big) \leq \frac{\delta}{2}, \qquad t=C\frac{\theta_{\max}+\log(2/\delta)}{n},
\end{align*}
for a sufficiently large universal $C$.

To bound $(\II)$, note that since $G$ is supported on $[0,\theta_{\max}]$, for every $y\geq2\theta_{\max}$,
\begin{align}\label{eq:constraint_light_decay}
f_G(y+1) = \frac{1}{y+1}\int\theta e^{-\theta}\frac{\theta^y}{y!}G(\d\theta) \leq \frac{\theta_{\max}}{y+1}f_G(y) \leq \frac{f_G(y)}{2}.
\end{align}
Fix $u>0$. By \eqref{eq:constraint_light_decay}, the values $f_G(y)$ with $y\geq2\theta_{\max}$ and $f_G(y)<u$ are dominated by a geometric sequence with ratio $1/2$ and first term at most $u$, so that
\begin{align}\label{eq:constraint_light_small}
\sum_{y\geq2\theta_{\max}:\,f_G(y)<u}f_G(y) \leq 2u.
\end{align}
For the counts $y\geq2\theta_{\max}$ with $f_G(y)\geq u$, applying \eqref{eq:constraint_light_chernoff} with $A=\{y\}$ and a union bound gives
\begin{align*}
\P\Big(N_{Y^n}(y)<\frac{nf_G(y)}{2}\ \text{for some } y\geq2\theta_{\max} \text{ with } f_G(y)\geq u\Big) &\leq \sum_{y\geq2\theta_{\max}:\,f_G(y)\geq u}\exp\Big(-\frac{nf_G(y)}{8}\Big)\\
&\leq \sum_{j\geq0}\exp\Big(-\frac{n2^ju}{8}\Big),
\end{align*}
where the last inequality holds because, by \eqref{eq:constraint_light_decay}, the set $\{y\geq2\theta_{\max}:f_G(y)\geq u\}$ is finite and its $(j+1)$th largest element $y$ satisfies $f_G(y)\geq2^ju$, for $j\geq0$. Taking $u=C\log(2/\delta)/n$ for a sufficiently large universal $C$, the right side is at most $\delta/2$, and on the complement of this event we have $(\II)\leq2u$ by (\ref{eq:constraint_light_small}).

Combining the two bounds and using $\theta_{\max}\geq1$, we conclude that with probability at least $1-\delta$,
\begin{align*}
(I)+(\II) \leq C\frac{\theta_{\max}+\log(2/\delta)}{n} + 2C\frac{\log(2/\delta)}{n} \leq C'\frac{\theta_{\max}+\log(1/\delta)}{n},
\end{align*}
which proves \eqref{eq:constraint_light_goal}. Plugging this into \eqref{eq:constraint_light_reduction} completes the proof.
\end{proof}

\begin{lemma}\label{lemma:cauchy-schwarz}
Let $Y_1,\ldots,Y_n$ be independent discrete observations with average law $\bar P$, $\cF$ be a class of real functions on $\bN$ and $\delta > 0$. Suppose every function in $\cF$ vanishes outside a common set $D$ of at most $K$ points. Then with $\bar R_n$ defined in (\ref{eq:pop_rad_complexity}),
\begin{align*}
\bar R_n(\delta,\mathcal{F}) = \E \Big[ \sup_{ f \in \mathcal{F}, \|f\|_{2,\bar P} \leq \delta} \Big| \frac{1}{n} \sum_{i=1}^n \eps_i f(Y_i) \Big| \Big] \leq \frac{\delta \sqrt{K}}{\sqrt{n}}.
\end{align*}
\end{lemma}

\begin{proof}
Let $\bar p(y) = \frac{1}{n} \sum_{i=1}^n\P(Y_i = y)$ for each $y\in D$ be the probability mass function of $\bar P$. For each $y\in D$ such that $\bar p(y) > 0$, let $b(y) = \sum_{i\in[n]: Y_i = y} \eps_i$. Re-grouping the summands and applying Cauchy--Schwarz, we have
\begin{align*}
\E\Big[\sup_{f \in \cF: \pnorm{f}{2,\bar P} \leq \delta}\Big|\frac{1}{n}\sum_{i=1}^{n} \eps_i f(Y_i)\Big| \Big] &= \E\Big[\sup_{f\in \cF: \pnorm{f}{2,\bar P} \leq \delta}\Big|\frac{1}{n}\sum_{y \in D: \bar p(y) > 0} f(y)b(y)\Big| \Big] \\
&\leq \E\Big[\sup_{f \in \cF: \pnorm{f}{2, \bar P} \leq \delta} \frac{1}{n} \sqrt{\sum_{y \in D: \bar p(y) > 0} f^2(y) \bar p(y) } \sqrt{\sum_{y \in D:\bar p(y) > 0}\frac{b^2(y)}{\bar p(y)}} \Big]\\
&\leq \frac{\delta}{n} \sqrt{\E\Big[\sum_{y \in D:\bar p(y) > 0}\frac{b^2(y)}{\bar p(y)}\Big]}.
\end{align*}
Using the definition of $b(y)$, we have:
\begin{align*}
\E[b^2(y)] = \E\Big[ \Big(\sum_{i=1}^n \bm{1}\{Y_i=y\} \eps_i\Big)^2 \Big] = \E\Big[ \sum_{i=1}^n \bm{1}\{Y_i=y\} \Big] = n \bar p(y), 
\end{align*}
hence
\begin{align*}
\E\Big[\sup_{f \in \cF: \pnorm{f}{2,\bar P} \leq \delta}\Big|\frac{1}{n}\sum_{i=1}^{n} \eps_i f(Y_i)\Big| \Big] \leq \frac{\delta}{n} \sqrt{\E\Big[\sum_{y \in D: \bar p(y) > 0}\frac{b^2(y)}{\bar p(y)} \Big]} \leq \frac{\delta}{\sqrt n}\sqrt{K},
\end{align*}
as desired.
\end{proof}

The following two results bound the empirical processes $W_1$ and $W_2$ defined in (\ref{eq:W_decomp_light}). Here $\delta$ is as in Theorem \ref{thm:eb_light} and $t$ is a free parameter. By (\ref{eq:number_condition}),
\begin{align*}
\P_{\bar G_\star}(Y\geq y_{\max})\leq 2\P_{G_\star}(Y\geq y_{\max})\leq\frac{\delta}{3n}.
\end{align*}

\begin{proposition}\label{prop:W1_light}
Fix any $r > 0$. For any $t \in (0,1)$, it holds with probability at least $1-2t$ that
\begin{align*}
\bm{1}_{\cE_1}W_1(r) &\leq C\sqrt{\frac{y_{\max}\theta_{\max}}{n}}\Big(\sqrt{y_{\max}} + \sqrt{\log(1/t)}\Big)\Big(r+\frac{f_{\max}}{\sqrt n}\sqrt{\theta_{\max} + \log(1/t)}\Big) + C\frac{y_{\max}f_{\max}}{n}\log(1/t) + R
\end{align*}
for some universal $C > 0$, where
\begin{align}\label{eq:def_R1}
R = \frac{\delta f_{\max}\theta_{\max}}{3n}.
\end{align}
\end{proposition}
\begin{proof}
Fix $t\in(0,1)$. Recall the event $\cE_1 = \big\{\max_{i\in[n]} Y_i \leq y_{\max}, \pnorm{\widehat f}{\infty} \leq f_{\max}\big\}$ defined in (\ref{eq:event_E1}), and let $\cE_2$ denote the event of Lemma \ref{lem:constraint_light} applied with $G=\bar G_\star$, i.e., the event that, uniformly over $\{f:\bN\rightarrow\R_+ :\pnorm{f}{\infty} \leq f_{\max}\}$,
\begin{align*}
\E_{\bar G_\star}\Big[\big(f(Y) - \theta_{\bar{G}_\star}(Y)\big)^2I(Y)\Big] \leq  2\E_n\Big[\big(f(Y) - \theta_{\bar{G}_\star}(Y)\big)^2I(Y)\Big] + C\frac{f_{\max}^2}{n}\Big(\theta_{\max} + \log(1/t)\Big).
\end{align*}
By Lemma \ref{lem:constraint_light}, we have $\P_{\bar G_\star}(\cE_2) \geq 1-t$.

Recall the indicator $I(y) = \bm{1}\{y \leq y_{\max}\}$ and let $I^c(y)$ denote its complement. Define the two classes
\begin{align*}
\mathcal B_n(r) &:= \Big\{f:\bN\to\R_+ : \pnorm{f}{\infty}\leq f_{\max},\ \E_n\big(f-\theta_{\bar G_\star}\big)^2\leq r^2\Big\},\\
\mathcal B(r,t) &:= \Big\{f:\bN\to\R_+ : \pnorm{f}{\infty}\leq f_{\max},\ \E_{\bar G_\star}\big[\big(f-\theta_{\bar G_\star}\big)^2I\big]\leq 2r^2+C\frac{f_{\max}^2}{n}\big(\theta_{\max}+\log(1/t)\big)\Big\},
\end{align*}
so that $W_i(r)$ in (\ref{eq:W_decomp_light}) is the supremum over $f\in\mathcal B_n(r)$. On $\cE_1\cap\cE_2$, we have $\E_n[H_{f,1}] = \E_n[H_{f,1}(Y)I(Y)]$ and $\E_n\big(f-\theta_{\bar G_\star}\big)^2 = \E_n\big[\big(f-\theta_{\bar G_\star}\big)^2I\big]$ for every $f$, and hence $\mathcal B_n(r)\subseteq\mathcal B(r,t)$. Therefore,
\begin{align}\label{eq:W2_decompse_light}
\notag W_1(r) &= \sup_{f\in\mathcal B_n(r)} \Big\{(\E_n - \E_{\bar G_\star})H_{f,1}(Y)I(Y) - \E_{\bar G_\star}\big[ H_{f,1}(Y)I^c(Y)\big]\Big\}\\
&\leq \underbrace{\sup_{f\in\mathcal B(r,t)} (\E_n - \E_{\bar G_\star})H_{f,1}(Y)I(Y)}_{Z_1} + \underbrace{\sup_{f: \pnorm{f}{\infty} \leq f_{\max}}\E_{\bar G_\star}\big[|H_{f,1}(Y)|I^c(Y)\big]}_{Z_2}.
\end{align}
For the deterministic $Z_2$, since $0\leq f\leq f_{\max}$ and $0\leq\theta_{\bar{G}_\star}\leq\theta_{\max}\leq f_{\max}$, we have
\begin{align}\label{eq:light_(II)_bound}
Z_2\leq f_{\max}\E_{\bar G_\star}\big[Y\bm{1}_{Y>y_{\max}}\big]
=f_{\max}\E_{\bar G_\star}\big[\theta\bm{1}_{Y\geq y_{\max}}\big]
\leq \frac{\delta f_{\max}\theta_{\max}}{3n}=R,
\end{align}
where the first equality follows from Poisson integration by parts.
To bound $Z_1$, note that for any $f\in\mathcal B(r,t)$, we have the $L^\infty$ bound
\begin{align*}
\pnorm{H_{f,1}(Y)I(Y)}{\infty} \leq Cy_{\max} f_{\max},
\end{align*}
and the $L^2(\bar G_\star)$ bound
\begin{align}\label{eq:h2_second_moment}
\notag\E_{\bar G_\star}\big[H_{f,1}^2(Y)I(Y)\big] &\leq \E_{\bar G_\star}\Big[Y^2\big(f(Y-1) - \theta_{\bar{G}_\star}(Y-1)\big)^2\bm{1}\{Y \leq y_{\max}\}\Big]\\
\notag&\leq y_{\max}\E_{\bar G_\star}\Big[Y\big(f(Y-1) - \theta_{\bar{G}_\star}(Y-1)\big)^2\bm{1}\{Y \leq y_{\max}\}\Big]\\
\notag&\overset{(i)}{=} y_{\max}\E_{\bar G_\star}\Big[\theta\big(f(Y) - \theta_{\bar{G}_\star}(Y)\big)^2\bm{1}\{(Y+1)  \leq y_{\max}\}\Big]\\
\notag&\leq y_{\max}\E_{\bar G_\star}\Big[\theta\big(f(Y) - \theta_{\bar{G}_\star}(Y)\big)^2\underbrace{\bm{1}\{ Y \leq y_{\max}\}}_{I(Y)}\Big]\\
\notag&\leq y_{\max}\theta_{\max}\E_{\bar G_\star}\Big[\big(f(Y) - \theta_{\bar{G}_\star}(Y)\big)^2I(Y)\Big]\\
&\leq y_{\max}\theta_{\max}\Big(2r^2+C\frac{f_{\max}^2}{n}\Big(\theta_{\max} + \log(1/t)\Big)\Big),
\end{align}
where $(i)$ follows from the integration by parts formula $\E[\theta g(Y)] = \E[Yg(Y-1)]$. Hence by Theorem \ref{thm:talagrand}, it holds with probability at least $1-t$ that
\begin{align*}
Z_1 \leq 2\E_{\bar G_\star}[Z_1] + C\bigg(\Big[\sqrt{\frac{y_{\max}\theta_{\max}}{n}}\Big(r+\frac{f_{\max}}{\sqrt n}\sqrt{\theta_{\max} + \log(1/t)}\Big)\Big]\sqrt{\log(1/t)} + \frac{y_{\max}f_{\max}}{n}\log(1/t)\bigg).
\end{align*}
Lastly, to bound $\E[Z_1]$, we have by standard symmetrization and Lemma \ref{lemma:cauchy-schwarz} that
\begin{align}\label{eq:Z2_symmetrization}
\notag\E_{\bar G_\star}[Z_1] &\leq 2 \E_{\bar G_\star} \sup_{f\in\mathcal B(r,t)} \Big|\frac{1}{n}\sum_{i=1}^n \eps_iH_{f,1}(Y_i)I(Y_i)\Big|\\
&= \sqrt{\frac{y_{\max}}{n}} O\Big(\sqrt{y_{\max}\theta_{\max}}\Big(r+\frac{f_{\max}}{\sqrt n}\sqrt{\theta_{\max} + \log(1/t)}\Big)\Big),
\end{align}
applying the second moment bound in (\ref{eq:h2_second_moment}). This entails that with probability at least $1-t$,
\begin{align*}
Z_1 &\leq C\sqrt{\frac{y_{\max}\theta_{\max}}{n}}\Big(\sqrt{y_{\max}} + \sqrt{\log(1/t)}\Big)\Big(r+\frac{f_{\max}}{\sqrt n}\sqrt{\theta_{\max} + \log(1/t)}\Big) + C\frac{y_{\max}f_{\max}}{n}\log(1/t).
\end{align*}
Plugging this and the bound of $Z_2$ in (\ref{eq:light_(II)_bound}) into (\ref{eq:W2_decompse_light}) concludes the proof.
\end{proof}

\begin{proposition}\label{prop:W2_light}
Fix any $r > 0$. For any $t \in (0,1)$, it holds with probability at least $1-2t$ that
\begin{align*}
\bm{1}_{\cE_1}W_2(r) \leq C\frac{\theta_{\max}}{\sqrt n}\Big(\sqrt{y_{\max}} + \sqrt{\log(1/t)}\Big)\Big(r+\frac{f_{\max}}{\sqrt n}\sqrt{\theta_{\max} + \log(1/t)}\Big) + C\frac{\theta_{\max}f_{\max}}{n}\log(1/t) + R
\end{align*}
for some universal $C > 0$, where $R$ is given by (\ref{eq:def_R1}).
\end{proposition}
\begin{proof}
The proof is similar to that of Proposition \ref{prop:W1_light}, so we only sketch the steps. Similar to (\ref{eq:W2_decompse_light}), on the event $\cE_1\cap \cE_2$, we have
\begin{align*}
W_2(r) &= \sup_{f\in\mathcal B_n(r)} \Big\{(\E_n - \E_{\bar G_\star})\big[H_{f,2}(Y)I(Y)\big] - \E_{\bar G_\star} \big[H_{f,2}(Y)I^c(Y)\big]\Big\}\\
&\leq \underbrace{\sup_{f\in\mathcal B(r,t)} (\E_n - \E_{\bar G_\star})H_{f,2}(Y)I(Y)}_{Z_1} + \underbrace{\sup_{f: \pnorm{f}{\infty} \leq f_{\max}}\E_{\bar G_\star}\big[|H_{f,2}(Y)|I^c(Y)\big]}_{Z_2}.
\end{align*}

For $Z_2$, we again have $\P_{\bar G_\star}(Y > y_{\max}) \leq \delta/(3n)$, and $|H_{f,2}|\leq\theta_{\max}f_{\max}$, hence
\begin{align*}
Z_2 \leq \frac{\delta f_{\max}\theta_{\max}}{3n} = R.
\end{align*}
To bound $Z_1$, we again have the $L^\infty$ bound $\pnorm{H_{f,2}(Y)I(Y)}{\infty} \leq \theta_{\max}(\theta_{\max} + f_{\max}) \leq  C\theta_{\max} f_{\max}$, and the $L^2(\bar G_\star)$ bound
\begin{align}\label{eq:second_moment_h2}
\E_{\bar G_\star}\big[H^2_{f,2}(Y)I(Y)\big] \leq C \theta_{\max}^2 \Big(r^2+\frac{f_{\max}^2}{n}\big(\theta_{\max} + \log(1/t)\big)\Big).
\end{align}
Hence by Theorem \ref{thm:talagrand}, it holds with probability at least $1-t$ that
\begin{align*}
Z_1 \leq 2\E_{\bar G_\star}[Z_1] + C\bigg(\frac{\theta_{\max}}{\sqrt{n}}\Big(r+\frac{f_{\max}}{\sqrt{n}}\big(\sqrt{\theta_{\max} + \log(1/t)}\big)\Big)\sqrt{\log(1/t)} + \frac{\theta_{\max}f_{\max}}{n}\log(1/t)\bigg).
\end{align*}
To bound $\E_{\bar G_\star}[Z_1]$, we apply symmetrization, Lemma \ref{lemma:cauchy-schwarz}, and the second moment bound (\ref{eq:second_moment_h2}) to obtain
\begin{align*}
\E_{\bar G_\star}[Z_1] = O\Big(\sqrt{\frac{y_{\max}}{n}}\theta_{\max}r + \frac{\theta_{\max} \sqrt{y_{\max}f_{\max}^2}}{n} \sqrt{\theta_{\max} + \log(1/t)} \Big).
\end{align*}
Combining the bounds of $Z_1$ and $Z_2$ concludes the proof.
\end{proof}

\subsection{Completing the proof}\label{subsec:main_proof_light}

\begin{proof}[Proof of Theorem~\ref{thm:eb_light}]
Set $t=\delta/10$. Combining Propositions \ref{prop:W1_light} and \ref{prop:W2_light} with failure probability $2t$ each, and applying Young's inequality and $\theta_{\max}\leq f_{\max}\leq y_{\max}$, we obtain, for each $r>0$, with probability at least $1-4t$,
\begin{align}\label{eq:Wr_bound}
\bm{1}_{\cE_1}W(r)\leq \frac{r^2}{4} + C\bigg(\frac{y_{\max}^2\theta_{\max}}{n} + \frac{y_{\max}f_{\max}\log(1/t)}{n}\bigg).
\end{align}
Here the remainder $R$ in (\ref{eq:def_R1}) is absorbed into $y_{\max}^2\theta_{\max}/n$. Using the constant $C$ in (\ref{eq:Wr_bound}), define the deterministic radius
\begin{align}\label{eq:r_definition}
r_t^2 := 4C\bigg(\frac{y_{\max}^2\theta_{\max}}{n} + \frac{y_{\max}f_{\max}\log(1/t)}{n}\bigg).
\end{align}
Applying (\ref{eq:Wr_bound}) at $r=r_t$, we have $\bm{1}_{\cE_1}W(r_t) \leq r_t^2/4 + r_t^2/4 = r_t^2/2$ with probability at least $1-4t$. On this event intersected with $\cE_1$, applying Lemma \ref{lem:Wbound-implies-error-bound} with $r_0 = r_t$, we have
\begin{align*}
\frac{1}{n}\sum_{i=1}^n \big(\widehat f(Y_i) - \theta_{\bar{G}_\star}(Y_i)\big)^2 \leq r_t^2 + 2\eta_n.
\end{align*}

Next, we apply Lemma \ref{lem:constraint_light} with $G=\bar G_\star$ and failure probability $t$. Intersecting its event with that of (\ref{eq:Wr_bound}) at $r=r_t$ gives an event of probability at least $1-5t$ under $\bar G_\star$. On this event intersected with $\cE_1$, we have
\begin{align*}
&\E_{\bar G_\star}\Big[\big(\widehat f(Y)-\theta_{\bar G_\star}(Y)\big)^2\mid Y^n\Big]\\
&\quad\leq 2(r_t^2+2\eta_n)+C\frac{f_{\max}^2}{n}\big(\theta_{\max}+\log(1/t)\big)+\frac{\delta f_{\max}^2}{3n}\\
&\quad\leq C'\frac{y_{\max}^2\theta_{\max}+y_{\max}f_{\max}\log(1/\delta)}{n},
\end{align*}
where the expectation is over a fresh $Y \sim f_{\bar G_\star}$. Here we used $\P_{\bar G_\star}(Y>y_{\max})\leq 2\P_{G_\star}(Y>y_{\max})\leq\delta/(3n)$, $\eta_n=n^{-3}$ and $t=\delta/10$.

Holding $\widehat f$ fixed, we now apply Lemma~\ref{lem:light-truncation} to the test observation. Since $\pnorm{\widehat f}{\infty}\leq f_{\max}$ on $\cE_1$ and $f_{\max}^2\P_{G_\star}(\theta>\theta_{\max})\leq f_{\max}^2\delta/(6n)$, this gives \eqref{eq:light_EB_hp}. Finally, conditional on $\mathcal D=\{\max_{i\in[n]}\theta_i\leq\theta_{\max}\}$, the counts $Y_1,\ldots,Y_n$ are i.i.d.\ draws from $f_{\bar G_\star}$. Thus under the original prior $G_\star$, the total failure probability is at most
\begin{align*}
5t+\P_{G_\star}(\mathcal D^c\cup\cE_1^c)\leq 5t+(2n+1)\frac{\delta}{6n}\leq\delta
\end{align*}
by \eqref{eq:number_condition} and a union bound.
\end{proof}

\section{Proof of Theorem \ref{thm:eb_finite_moment} (EB heavy-tailed)}\label{section:eb_heavy_proof}

Throughout this section, let $n\geq2$ and $0<\rho\leq e^{-2}$. Let $\Poi(y;\theta):=e^{-\theta}\theta^y/y!$ denote the pmf of $\Poi(\theta)$. For a prior $G$ on $\R_+$, write $m_1(G):=\int\theta\,G(\d\theta)$ for its mean and $P_G$ for the distribution on $\bN$ with pmf $f_G$. We fix a prior $G_\star$ with $m_1(G_\star)<\infty$, and assume that the observations $Y_1,\ldots,Y_n$ are independent with $Y_i\sim P_i$, where $n^{-1}\sum_{i=1}^nP_i=P_{G_\star}$. This covers the i.i.d. setting $P_i=P_{G_\star}$ of Theorem \ref{thm:eb_finite_moment}, as well as the compound setting of Section \ref{section:comp_heavy_proof}, where $P_i=\Poi(\theta_i)$ and $G_\star=G_n$. Finally, $\widehat f=\widehat f^{\Bayes,\rho}$ denotes an approximate SURE minimizer over $\cF^{\Bayes,\rho}$ satisfying (\ref{eq:sure_heavy_tail}).

\subsection{Preliminary bounds}

Fix a deterministic $q \in \cF^{\Bayes,\rho}$. Define $\cF$ as the star hull of $\cF^{\Bayes, \rho}$ around $q$, i.e., 
\begin{align}\label{eq:heavy_indexing_class}
\cF=\{q+t(f-q):f\in\cF^{\Bayes,\rho},\ 0\leq t\leq1\}.
\end{align}
In this section only, $\cF$ denotes this star hull and not the fitting class $\cF^{\Bayes,\rho}$. To ease notation, let $\delta_f := q-f$, and define as in (\ref{eq:def_hf}) that 
\begin{align}\label{eq:heavy_H_decomposition}
H_f(y) &=q(y)\delta_f(y)-y\delta_f(y-1)
\end{align}
where the second term is understood as $0$ at $y=0$, and $q$ plays the role of $\theta_{\bar G_\star}$ in (\ref{eq:def_hf}). By Lemma \ref{lem:diff_ineq}, for every $f\in\cF$ and $y\in\bN$,
\begin{align}\label{eq:heavy_linear_envelope}
|\delta_f(y)|+|q(y)-y| \leq C\sqrt{y+1}\log(1/\rho), \qquad |\delta_f(y+1)-\delta_f(y)|\leq C\log(1/\rho).
\end{align}
Indeed, Lemma \ref{lem:diff_ineq} gives these bounds for $f\in\cF^{\Bayes,\rho}$, and they extend to the star hull $\cF$ because $\delta_{q+t(f-q)} = t\,\delta_f$ for $t\in[0,1]$.

We start with a basic inequality, which is the analogue of Lemma \ref{lem:basic_light}.
\begin{lemma}\label{lem:basic_heavy}
The following deterministic bound holds:
\begin{align}\label{eq:heavy_empirical_delta_f_hat}
\E_n [\delta_{\widehat f}^2] \leq2(\E_n-\E_{G_\star})H_{\widehat f} + 2\E_{G_\star}[(q - \theta_{G_\star})\delta_{\widehat f}] + \eta_n.
\end{align}
\end{lemma}
\begin{proof}
Since $q\in\cF^{\Bayes,\rho}$ and $\widehat f$ satisfies (\ref{eq:sure_heavy_tail}), we have
\begin{align*}
\E_n\big[\widehat f(Y)^2-2Y\widehat f(Y-1)\big] \leq \E_n\big[q(Y)^2-2Yq(Y-1)\big] + \eta_n.
\end{align*}
Consequently,
\begin{align*}
\E_n\delta_{\widehat f}^2 &\leq \E_n\delta_{\widehat f}^2 + \E_n\big[q(Y)^2 - 2Yq(Y-1)\big] - \E_n\big[\widehat f(Y)^2-2Y\widehat f(Y-1)\big] + \eta_n\\
&= 2\E_n\Big[q(Y)(q(Y)-\widehat f(Y)) + Y(\widehat f(Y-1)-q(Y-1))\Big] + \eta_n\\
&=2\E_n H_{\widehat f} + \eta_n.
\end{align*}

Next, we compute the population expectation of $H_f$.
For any fixed $f\in\cF$ and $Y\sim\Poi(\theta)$,
Poisson integration by parts gives
\begin{align*}
\E_\theta[Y\delta_f(Y-1)]  = \sum_{y\geq1}y\Poi(y;\theta)\delta_f(y-1) = \theta\sum_{y\geq0}\Poi(y;\theta)\delta_f(y) = \theta\E_\theta[\delta_f(Y)],
\end{align*}
and hence
\begin{align*}
\E_\theta H_f =\E_\theta\big[q(Y)\delta_f(Y)-Y\delta_f(Y-1)\big] = \E_\theta\big[(q(Y)-\theta)\delta_f(Y)\big].
\end{align*}
Further integrating over $G_\star$ (this is justified since both $q(Y) - \theta$ and $\delta_f(Y)$ are square integrable, thanks to the bounds (\ref{eq:heavy_linear_envelope}) and the condition $m_1(G_\star) < \infty$), we have 
\begin{align*}
\E_{G_\star} H_f =\int \E_\theta\big[(q(Y)-\theta)\delta_f(Y)\big]G_\star(\d\theta) =\E_{G_\star}\big[(q(Y) - \theta_{G_\star}(Y))\delta_f(Y)\big],
\end{align*}
where the last equality uses $\E_{G_\star}[\theta\mid Y] = \theta_{G_\star}(Y)$. Since this identity holds for every fixed $f$, we apply it conditionally on $Y^n$ for $\widehat f$ to obtain that
\begin{align*}
\E_n\delta_{\widehat f}^2 &\leq 2\E_n H_{\widehat f} + \eta_n = 2(\E_n - \E_{G_\star}) H_{\widehat f} + 2\E_{G_\star} H_{\widehat f} + \eta_n\\
&= 2(\E_n-\E_{G_\star})H_{\widehat f} +2\E_{G_\star}[(q-\theta_{G_\star})\delta_{\widehat f}] + \eta_n,
\end{align*}
which proves the claim.
\end{proof}

\subsection{Bounds on empirical processes}

With $H_f$ defined in (\ref{eq:heavy_H_decomposition}), we have the decomposition $H_f = H_{f,1} + H_{f,2}$, where
\begin{align}
H_{f,1}(y) &= (q(y)-y)\delta_f(y),\qquad H_{f,2}(y) = y\big(\delta_f(y)-\delta_f(y-1)\big).
\end{align}
Fix an integer $A\geq C_A\log(1/\rho)$, for a sufficiently large universal $C_A$, and let $I(y) := \bm{1}_{y\leq A}$ and $I^c := 1 - I$. As in \eqref{eq:W_decomp_light}, define
\begin{align}\label{eq:W_decomp_heavy}
W(r) =\sup_{f\in\cF:\,\E_n\delta_f^2\leq r^2} (\E_n-\E_{G_\star})(H_fI),
\end{align}          
so that $W(r) \leq W_1(r) + W_2(r)$, where
\begin{align}
W_i(r) = \sup_{f\in\cF:\,\E_n\delta_f^2\leq r^2} (\E_n-\E_{G_\star})(H_{f,i}I),\qquad i=1,2.
\end{align}
We use the following notation for the empirical-process bounds: 
\begin{align}\label{eq:heavy_remainders}
R =\frac{A^{3/2}L^{11/2}}{n} + L^2\E_{G_\star}[(Y+1)I^c(Y)] + \rho^2(A+L^3)^3, \quad \text{ where } L = \log(nA/\rho).
\end{align}

As in Section \ref{subsec:ep_bound_light}, we first replace the empirical $L^2$ constraint of $W(\cdot)$ by a population constraint, and then bound the two processes. Recall the star-shaped class $\cF$ defined in (\ref{eq:heavy_indexing_class}).
\begin{lemma}\label{lem:constraint_heavy}
With probability at least $1-n^{-10}$, uniformly over $f\in\cF$,
\begin{align}\label{eq:heavy_deltaf_control}
\E_{G_\star}[\delta_f^2] \leq 2\E_n[\delta_f^2] + CR.
\end{align}
\end{lemma}
\begin{proof}
Let $L=\log(nA/\rho)$ and $\eps=e^{-10L}$. We first construct a proper $\eps$-net of $\cF$ on $\{0,\ldots,A\}$ with cardinality at most $e^{C\sqrt AL^{5/2}}$. By Lemma \ref{lem:reg_rho_entropy}, there exists a proper $\eps/2$-net $\{f_1,\ldots,f_N\}$ of $\cF^{\Bayes,\rho}$ under $\|\cdot\|_{\infty,A}$, with
\begin{align*}
\log N \leq C\sqrt A \Big(\log\frac{CA}{\rho\eps}\Big)^{5/2} \leq C\sqrt A L^{5/2}.
\end{align*}
Recall that $\cF$ is the star hull of $\cF^{\Bayes,\rho}$ around $q$. By \eqref{eq:heavy_linear_envelope}, we have $\pnorm{f-q}{\infty,A}\leq C\sqrt A L$ for any $f\in\cF^{\Bayes,\rho}$. Let $\{t_1,\ldots,t_K\}$ be a grid of $[0,1]$ with mesh size at most $\eps/(2C\sqrt A L)$, so that $K\leq 1+C\sqrt A L/\eps$. For any $f = q+t(f_0-q)\in\cF$, choose $f_j$ such that $\pnorm{f_0-f_j}{\infty,A}\leq\eps/2$ and $t_k$ such that
$|t-t_k|\leq\eps/(2C\sqrt A L)$. It follows that
\begin{align*}
\bigpnorm{q+t(f_0-q)-[q+t_k(f_j-q)]}{\infty,A} \leq t\pnorm{f_0-f_j}{\infty,A} + |t-t_k|\pnorm{f_j-q}{\infty,A} \leq\eps.
\end{align*}
Therefore, the class $\{q+t_k(f_j-q):j\in[N],k\in[K]\}$ is a proper $\eps$-net of $\cF$, with cardinality $J\leq NK$. Since $\eps=e^{-10L}$, we obtain
\begin{align}\label{eq:heavy_net_size}
\log J
&\leq \log N+\log K
\leq C\sqrt A L^{5/2}.
\end{align}

Next, define the truncated version $g_f(y) = \delta_f(y)^2I(y)$ and $v_f = \E_{G_\star}[g_f(Y)] = \E_{G_\star}[\delta_f^2(Y)I(Y)]$ for any $f\in\cF$. By \eqref{eq:heavy_linear_envelope}, uniformly
over $f\in\cF$,
\begin{align}\label{eq:heavy_gf_bounds}
0\leq g_f(y)\leq CAL^2, \qquad \E_{G_\star}[g_f(Y)^2]\leq CAL^2v_f.
\end{align}
We will first establish the bound for the truncated quantity $v_f$ at the net points. Let $g_j$ denote $g_f$ evaluated at the $j$th net point, and set $v_j = \E_{G_\star}[g_j(Y)]$. Since the observations are independent and $n^{-1}\sum_{i=1}^nP_i = P_{G_\star}$, we have
\begin{align*}
\frac{1}{n}\sum_{i=1}^n\E_{P_i}[g_j(Y_i)] = v_j, \qquad \frac{1}{n}\sum_{i=1}^n \Var_{P_i}(g_j(Y_i)) \leq\frac{1}{n}\sum_{i=1}^n \E_{P_i}[g_j(Y_i)^2] =\E_{G_\star}[g_j(Y)^2] \leq CAL^2v_j.
\end{align*}
Moreover, $0\leq g_j\leq CAL^2$. Thus Bernstein's inequality implies that, for every $x>0$, with probability at least $1-e^{-x}$,
\begin{align*}
v_j-\E_n g_j \leq C\sqrt{\frac{AL^2v_jx}{n}}  + \frac{CAL^2x}{n}.
\end{align*}
Taking $x=\log(2Jn^{10})$ and applying a union bound over the $J$ net points, we conclude that, with probability at least $1-n^{-10}$, simultaneously for every net point,
\begin{align*}
v_j-\E_n g_j \leq C\sqrt{\frac{AL^2v_jx}{n}} + \frac{CAL^2x}{n} \leq \frac{v_j}{2} + \frac{C'AL^2x}{n}.
\end{align*}
By \eqref{eq:heavy_net_size}, we have $x = \log(2Jn^{10})\leq C\sqrt A L^{5/2}$, so on the same event, for all $j\in [J]$,
\begin{align}\label{eq:heavy_net_comparison}
v_j \leq 2\E_n g_j + C\frac{AL^2x}{n} \leq 2\E_n g_j + C\frac{A^{3/2}L^{9/2}}{n}.
\end{align}

Next we extend this bound of the truncated quantity $v_f = \E_{G_\star}[\delta_f^2(Y)I(Y)]$ from the net to the entire class. For any $f\in\cF$, choose a net point $f_j$ such that $\pnorm{f-f_j}{\infty,A}\leq\eps$. Since $\delta_f=q-f$, we have $\pnorm{\delta_f - \delta_{f_j}}{\infty,A} \leq \eps$. Therefore, by \eqref{eq:heavy_linear_envelope},
\begin{align*}
|g_f(y)-g_j(y)| =|\delta_f(y)^2-\delta_{f_j}(y)^2|I(y) \leq|\delta_f(y)-\delta_{f_j}(y)| \big(|\delta_f(y)| + |\delta_{f_j}(y)|\big)I(y) \leq C\sqrt A L\eps.
\end{align*}
In particular, this implies
\begin{align*}
|v_f-v_j|&\leq C\sqrt A L\eps, \qquad |\E_n g_f-\E_n g_j| \leq C\sqrt A L\eps.
\end{align*}
Combining these bounds with \eqref{eq:heavy_net_comparison}, we obtain that with probability at least $1-n^{-10}$, it holds uniformly over $f\in\cF$ that
\begin{align*}
v_f \leq v_j + C\sqrt A L\eps \leq 2\E_n g_j + C\frac{A^{3/2}L^{9/2}}{n} + C\sqrt A L\eps \leq 2\E_n g_f + C\frac{A^{3/2}L^{9/2}}{n} + C\sqrt A L\eps.
\end{align*}
Since $\eps = e^{-10L}$ and $L=\log(nA/\rho)$, the last term satisfies $\sqrt A L\eps \leq CA^{3/2}L^{9/2}/n$, which shows that, with probability at least $1-n^{-10}$,
\begin{align*}
\E_{G_\star}[\delta_f^2I] = v_f \leq 2\E_n[\delta_f^2I]+CR
\end{align*}
uniformly over $f\in\cF$.

Lastly, we handle the indicators on both sides. For the right side, we simply bound $\E_n[\delta_f^2I] \leq \E_n[\delta_f^2]$. For the left side, we have by \eqref{eq:heavy_linear_envelope} that $\E_{G_\star}[\delta_f^2I^c] \leq CL^2\E_{G_\star}[(Y+1)I^c(Y)]$, which further implies that
\begin{align*}
\E_{G_\star}[\delta_f^2] = \E_{G_\star}[\delta_f^2I]
+ \E_{G_\star}[\delta_f^2I^c] \leq 2\E_n[\delta_f^2I] + CR + CL^2\E_{G_\star}[(Y+1)I^c(Y)] \leq 2\E_n[\delta_f^2] + C'R.
\end{align*}
This completes the proof.
\end{proof}

\begin{proposition}\label{prop:W_heavy}
For every $f\in\cF$ with $\cF$ defined in (\ref{eq:heavy_indexing_class}), 
\begin{align}\label{eq:heavy_process_second_moments}
\E_{G_\star}[H_{f,1}^2I] \leq CA\log^2\Big(\frac{nA}{\rho}\Big)\E_{G_\star}[\delta_f^2I], \qquad \E_{G_\star}[H_{f,2}^2I] \leq CA\log^3\Big(\frac{nA}{\rho}\Big)\big(\E_{G_\star}[\delta_f^2I] + R\big).
\end{align}
Moreover, for each fixed $r>0$, with probability at least $1-3n^{-10}$,
\begin{align}\label{eq:Wr_bound_heavy}
W_i(r)\leq C\big(\sqrt R\,r+R\big),\qquad i=1,2.
\end{align}
\end{proposition}
\begin{proof}
Recall that $L=\log(nA/\rho)$. For the first inequality of (\ref{eq:heavy_process_second_moments}), we have by \eqref{eq:heavy_linear_envelope} that
\begin{align*}
\E_{G_\star}[H_{f,1}^2I] =\E_{G_\star}\big[(q(Y)-Y)^2\delta_f(Y)^2I(Y)\big] \leq CAL^2\E_{G_\star}[\delta_f^2I].
\end{align*}
For the second inequality, we first consider $f\in\cF^{\Bayes,\rho}$, so that $\delta_f=q-f$ is the difference of two regularized Bayes rules. By the reverse Poincar\'e inequality (Proposition~\ref{prop:reverse-poincare}, proved in Section~\ref{sec:reverse-poincare}), we have for every $\theta\leq8A$,
\begin{align}\label{eq:heavy_combined_poincare}
\E_\theta\Big[Y(\delta_f(Y)-\delta_f(Y-1))^2\Big] \leq CL^3\E_\theta[\delta_f^2] + C\rho^2 A^3.
\end{align}
Integrating this bound over $\theta\leq8A$ and using $Y^2I(Y)\leq AY$, we obtain
\begin{align*}
\int_{\{\theta\leq8A\}} \E_\theta\Big[Y^2(\delta_f(Y)-\delta_f(Y-1))^2I(Y) \Big]G_\star(\d\theta) 
&\leq A\int_{\{\theta\leq8A\}} \E_\theta\Big[ Y(\delta_f(Y)-\delta_f(Y-1))^2\Big]G_\star(\d\theta)\\
&\leq CAL^3\E_{G_\star}[\delta_f^2] + C\rho^2 A^4.
\end{align*}

It remains to control the contribution from $\theta>8A$. By Lemma \ref{lem:diff_ineq}, we have $|\delta_f(y)-\delta_f(y-1)| \leq C\log(1/\rho)$ for all $y\geq 1$. Moreover, for $\theta>8A$, the Poisson lower-tail bound gives $\P_\theta(Y\leq A)\leq e^{-c\theta}$. Consequently,
\begin{align*}
\E_\theta\Big[Y^2(\delta_f(Y)-\delta_f(Y-1))^2I(Y)\Big] \leq CA^2\log^2(1/\rho)\P_\theta(Y\leq A) \leq CA^2\log^2(1/\rho)e^{-c\theta}.
\end{align*}
Integrating over $\theta>8A$ yields
\begin{align*}
\int_{\{\theta>8A\}}\E_\theta\Big[Y^2(\delta_f(Y)-\delta_f(Y-1))^2I(Y)\Big]G_\star(\d\theta) \leq CA^2\log^2(1/\rho)e^{-cA} \leq C\rho^2 A^4,
\end{align*}
where the last inequality holds by taking
$C_A$ sufficiently large in the assumption
$A\geq C_A\log(1/\rho)$.

Combining the two ranges of $\theta$, we have for all $f \in \cF^{\Bayes,\rho}$ that
\begin{align*}
\E_{G_\star}[H_{f,2}^2I] &= \E_{G_\star}\Big[Y^2(\delta_f(Y)-\delta_f(Y-1))^2I(Y)\Big] \\
&\leq CAL^3\E_{G_\star}[\delta_f^2] + C\rho^2 A^4\\
&\leq CAL^3\Big(\E_{G_\star}[\delta_f^2I]+R\Big),
\end{align*}
where the last step uses $\E_{G_\star}[\delta_f^2I^c] \leq CL^2\E_{G_\star}[(Y+1)I^c(Y)]$ via \eqref{eq:heavy_linear_envelope}. To extend this to all $f \in \cF$, note that by \eqref{eq:heavy_indexing_class},
we can write $f = q+t(f_0-q)$ for some $f_0 \in \cF^{\Bayes,\rho}$ and $t\in[0,1]$. Then $\delta_f = t\delta_{f_0}$ and $H_{f,2} = tH_{f_0,2}$. Applying the
preceding bound to $f_0$ gives
\begin{align*}
\E_{G_\star}[H_{f,2}^2I] =t^2\E_{G_\star}[H_{f_0,2}^2I] \leq CAL^3\Big(t^2\E_{G_\star}[\delta_{f_0}^2I] +t^2R\Big) \leq CAL^3\Big(\E_{G_\star}[\delta_f^2I] + R\Big).
\end{align*}
This establishes the second inequality of \eqref{eq:heavy_process_second_moments}.

Next we prove \eqref{eq:Wr_bound_heavy}. Fix a deterministic $r>0$, and let $\cE_0$ denote the event of Lemma \ref{lem:constraint_heavy}, which has probability at least $1-n^{-10}$. On this event, every $f\in\cF$ satisfying $\E_n[\delta_f^2]\leq r^2$ also satisfies $\E_{G_\star}[\delta_f^2I] \leq\E_{G_\star}[\delta_f^2] \leq 2\E_n[\delta_f^2] + CR \leq2r^2+CR$. Thus, defining the deterministic class
\begin{align*}
\cF_r = \Big\{f\in\cF:\E_{G_\star}[\delta_f^2I]\leq2r^2+CR \Big\},
\end{align*}
we have on $\cE_0$ that $W_i(r)\leq Z_i(r)$, where
\begin{align*}
Z_i(r) = \sup_{f\in\cF_r} (\E_n-\E_{G_\star})(H_{f,i}I), \qquad i=1,2.
\end{align*}

We next bound $Z_i(r)$ by a finite-net argument. For every $f\in\cF_r$, \eqref{eq:heavy_linear_envelope} and \eqref{eq:heavy_process_second_moments} yield that for $i=1,2$,
\begin{align}\label{eq:heavy_EP_variance}
\|H_{f,i}I\|_\infty\leq CAL^2, \quad \E_{G_\star}[(H_{f,i}I)^2] \leq CAL^3\Big(\E_{G_\star}[\delta_f^2I]+R\Big)\leq CAL^3(r^2+R).
\end{align}
Since the observations are independent with average law $P_{G_\star}$, it follows that
\begin{align*}
\frac{1}{n}\sum_{k=1}^n \Var_{P_k}(H_{f,i}(Y_k)I(Y_k)) \leq \frac{1}{n}\sum_{k=1}^n \E_{P_k}[H_{f,i}(Y_k)^2I(Y_k)] = \E_{G_\star}[(H_{f,i}I)^2] \leq CAL^3(r^2+R).
\end{align*}
Take $\eps = e^{-10L}$. By the covering argument in the proof of Lemma \ref{lem:constraint_heavy}, the class $\cF$ has an $\eps/2$-net on $\{0,\ldots,A\}$ whose logarithmic cardinality is at most $C\sqrt A L^{5/2}$. Retaining only balls intersecting $\cF_r$ and choosing a member of $\cF_r$ from each retained ball then gives a proper $\eps$-net $\{f_1,\ldots,f_J\}\subseteq\cF_r$ with $\log J\leq C\sqrt A L^{5/2}$. For any $f\in\cF_r$, choose $f_j$ with $\pnorm{f-f_j}{\infty,A} \leq \eps$. Since $\delta_f=q-f$, we have for $0\leq y\leq A$ that
\begin{align*}
|H_{f,1}(y)-H_{f_j,1}(y)| \leq |q(y)-y||\delta_f(y)-\delta_{f_j}(y)| \leq C\sqrt A L\eps.
\end{align*}
Similarly, for $0\leq y\leq A$ (when $y=0$, both $H_{f,2}(y)$ and $H_{f_j,2}(y)$ are 0),
\begin{align*}
|H_{f,2}(y)-H_{f_j,2}(y)| \leq y\Big(|\delta_f(y)-\delta_{f_j}(y)| + |\delta_f(y-1)-\delta_{f_j}(y-1)|\Big) \leq 2A\eps.
\end{align*}
Thus for $i=1,2$, $\pnorm{(H_{f,i}-H_{f_j,i})I}{\infty}
\leq CAL\eps$, and consequently,
\begin{align}\label{eq:heavy_EP_net_reduction}
Z_i(r) \leq \max_{j\in[J]}(\E_n-\E_{G_\star})(H_{f_j,i}I)
+ CAL\eps.
\end{align}
For each net point $f_j$, applying Bernstein's inequality with the bounds in \eqref{eq:heavy_EP_variance}, we have for every $x>0$ that
\begin{align*}
\P\Big((\E_n-\E_{G_\star})(H_{f_j,i}I) > C\sqrt{\frac{AL^3(r^2+R)x}{n}} + C\frac{AL^2x}{n}\Big) \leq e^{-x}.
\end{align*}
Taking $x=\log(2Jn^{10})$ and applying a union bound over the $J$ net points and both $i=1,2$, we conclude that with probability at least $1-n^{-10}$, simultaneously for every $j\in[J]$ and $i=1,2$,
\begin{align*}
(\E_n-\E_{G_\star})(H_{f_j,i}I)
&\leq
C\sqrt{\frac{AL^3(r^2+R)x}{n}}
+C\frac{AL^2x}{n}.
\end{align*}
Since $x = \log(2Jn^{10})\leq C\sqrt A L^{5/2}$, combining this bound with \eqref{eq:heavy_EP_net_reduction} gives
\begin{align*}
Z_i(r) \leq C\sqrt{\frac{A^{3/2}L^{11/2}}{n}}(r+\sqrt R) + C\frac{A^{3/2}L^{9/2}}{n} + CAL\eps \leq  C(\sqrt Rr+R),
\end{align*}
where we use $A^{3/2}L^{11/2}/n\leq R$, and since $\eps = e^{-10L}$, $AL\eps\leq CA^{3/2}L^{11/2}/n\leq CR$. Intersecting this event with $\cE_0$ and recalling $W_i(r)\leq Z_i(r)$ on $\cE_0$, we obtain
\begin{align*}
W_i(r)\leq C(\sqrt Rr+R), \qquad i=1,2,
\end{align*}
with probability at least $1-3n^{-10}$. This completes the proof of \eqref{eq:Wr_bound_heavy}.
\end{proof}

\subsection{Completing the proof}\label{subsec:eb_finite_moment_proof}

We record a general comparison result that is only based on the averaged law of $Y^n$, which will be applied both in the current EB setting and in the upcoming compound proof in Section \ref{section:comp_heavy_proof}.
\begin{lemma}\label{lem:comparison}
Let $n\geq2$, $0<\rho\leq e^{-2}$, and let $G_\star$ be a distribution on $\R_+$ satisfying $m_1(G_\star)<\infty$. Suppose that $Y^n=(Y_1,\ldots,Y_n)$ are independent
$\bN$-valued observations satisfying $\frac{1}{n}\sum_{i=1}^n\P(Y_i=y)=f_{G_\star}(y)$ for $y\in\bN$. Let $\widehat f$ be an approximate SURE minimizer over $\cF^{\Bayes,\rho}$ satisfying (\ref{eq:sure_heavy_tail}), and fix any deterministic $q\in\cF^{\Bayes,\rho}$. For any integer $A\geq C_A\log(1/\rho)$, let $R$ be defined in \eqref{eq:heavy_remainders}.
Then
\begin{align}\label{eq:heavy_comparison_expected}
\E\Big[\E_{G_\star}\big[(\widehat f-\theta_{G_\star})^2 + (\widehat f-q)^2\big]\Big] \leq C\E_{G_\star}[(q-\theta_{G_\star})^2] + CR.
\end{align}
Here the inner expectation is over a fresh $Y\sim f_{G_\star}$ independent of $Y^n$, with $\widehat f$ held fixed, and the outer expectation is over $Y^n$.
\end{lemma}

\begin{proof}
As in the proof of Lemma \ref{lem:Wbound-implies-error-bound}, and using that $\cF$ is star-shaped around $q$, the map $r\mapsto W(r)/r$ is non-increasing on $(0,\infty)$. Choose the deterministic radius $r_\star = K\sqrt R$, where $K>0$ is a sufficiently large universal constant. By Proposition \ref{prop:W_heavy} applied at $r_\star$, we have
\begin{align*}
W(r_\star) \leq W_1(r_\star) + W_2(r_\star) \leq C(\sqrt Rr_\star+R) = C(K+1)R \leq \frac{r_\star^2}{16}
\end{align*}
with probability at least $1-3n^{-10}$,
where the last inequality holds for
sufficiently large $K$. We now extend this estimate to every radius. If $0\leq s\leq r_\star$, the monotonicity of $W$ gives $W(s)\leq W(r_\star) \leq \frac{r_\star^2}{16} \leq CR$. If $s > r_\star$, the monotonicity of $r\mapsto W(r)/r$ gives $W(s) \leq \frac{s}{r_\star}W(r_\star) \leq \frac{sr_\star}{16} \leq \frac{s^2}{16}$. Combining the two cases, we conclude that with the same probability, simultaneously for all $s\geq 0$,
\begin{align}\label{eq:heavy_single_radius}
W(s)\leq \frac{s^2}{16}+CR.
\end{align}

Let $\cE$ denote the intersection of this event and the event of Lemma \ref{lem:constraint_heavy}, which is measurable with respect to $Y^n$ and satisfies $\P(\cE^c)\leq Cn^{-10}$. We work on $\cE$ in what follows. By the basic inequality of Lemma \ref{lem:basic_heavy}, we have
\begin{align*}
\E_n [\delta_{\widehat f}^2] \leq \underbrace{2(\E_n-\E_{G_\star})H_{\widehat f}}_{(I)} + \underbrace{2\E_{G_\star}[(q - \theta_{G_\star})\delta_{\widehat f}]}_{(\II)} + \eta_n.
\end{align*}
To bound $(I)$, since $\widehat f$ is admissible for $W(s)$ with $s^2 = \E_n[\delta_{\widehat f}^2]$, we have
\begin{align*}
(\E_n-\E_{G_\star})(H_{\widehat f}I) \leq W\Big(\sqrt{\E_n[\delta_{\widehat f}^2]}\Big) \leq \frac{1}{16}\E_n[\delta_{\widehat f}^2] + CR,
\end{align*}
where the last step uses \eqref{eq:heavy_single_radius}. On the other hand, \eqref{eq:heavy_linear_envelope} and $L\geq\log(1/\rho)$ give
\begin{align*}
|(\E_n-\E_{G_\star})(H_{\widehat f}I^c)| \leq CL^2(\E_n+\E_{G_\star})[(Y+1)I^c(Y)] \leq C\Big(L^2\,\E_n[(Y+1)I^c(Y)] + R\Big),
\end{align*}
where the last step uses $L^2\,\E_{G_\star}[(Y+1)I^c(Y)]\leq R$ by the definition (\ref{eq:heavy_remainders}) of $R$. Combining these two estimates, we obtain
\begin{align}\label{eq:heavy_H_control_final}
(I) = 2(\E_n-\E_{G_\star})H_{\widehat f} \leq \frac{1}{8}\E_n[\delta_{\widehat f}^2] +C\Big(L^2\,\E_n[(Y+1)I^c(Y)] + R\Big).
\end{align}
For $(\II)$, we have by Cauchy--Schwarz that $\E_{G_\star}[(q-\theta_{G_\star})\delta_{\widehat f}] \leq \sqrt{\E_{G_\star}(q-\theta_{G_\star})^2}\sqrt{\E_{G_\star}[\delta_{\widehat f}^2]}$, where Lemma \ref{lem:constraint_heavy} implies $\E_{G_\star}[\delta_{\widehat f}^2] \leq 2\E_n[\delta_{\widehat f}^2] + CR$. Therefore,
\begin{align*}
(\II) = 2\E_{G_\star} [(q-\theta_{G_\star})\delta_{\widehat f}] \leq 2\sqrt{\E_{G_\star}(q-\theta_{G_\star})^2}\sqrt{2\E_n[\delta_{\widehat f}^2]+CR}.
\end{align*}
Combining the bounds of $(I)$ and $(\II)$ yields
\begin{align*}
\E_n[\delta_{\widehat f}^2] &\leq 2(\E_n-\E_{G_\star})H_{\widehat f} +2\E_{G_\star} [(q-\theta_{G_\star})\delta_{\widehat f}] + \eta_n\\
&\leq \frac{1}{8}\E_n[\delta_{\widehat f}^2] + C\Big(L^2\,\E_n[(Y+1)I^c(Y)] + R\Big) + 2\sqrt{\E_{G_\star}[(q-\theta_{G_\star})^2]}\sqrt{2\E_n[\delta_{\widehat f}^2] + CR} + \eta_n\\
&\leq \frac{3}{8}\E_n[\delta_{\widehat f}^2] + C'\Big(\E_{G_\star}[(q-\theta_{G_\star})^2] + L^2\,\E_n[(Y+1)I^c(Y)] + R\Big),
\end{align*}
absorbing $\eta_n$ into $R$, which further entails that
\begin{align}\label{eq:heavy_empirical_error_bound}
\E_n[\delta_{\widehat f}^2] \leq C\Big(\E_{G_\star}[(q-\theta_{G_\star})^2] + L^2\,\E_n[(Y+1)I^c(Y)] + R\Big).
\end{align}
Applying Lemma \ref{lem:constraint_heavy} once more, we obtain
\begin{align*}
\E_{G_\star}[(\widehat f-q)^2] =\E_{G_\star}[\delta_{\widehat f}^2] \leq 2\E_n[\delta_{\widehat f}^2] + CR \leq C'\Big(\E_{G_\star}[(q-\theta_{G_\star})^2] + L^2\,\E_n[(Y+1)I^c(Y)] + R\Big).
\end{align*}
Since $\E_{G_\star}[(\widehat f-\theta_{G_\star})^2] \leq 2\E_{G_\star}[(\widehat f-q)^2] + 2\E_{G_\star}[(q-\theta_{G_\star})^2]$, we conclude that on $\cE$,
\begin{align}\label{eq:heavy_comparison_common_event}
\E_{G_\star}\Big[(\widehat f-\theta_{G_\star})^2 + (\widehat f-q)^2\Big]\leq C\Big(\E_{G_\star}[(q-\theta_{G_\star})^2] + L^2\,\E_n[(Y+1)I^c(Y)] + R\Big).
\end{align}

It remains to take expectations over $Y^n$ and control the contribution from $\cE^c$. First, using $\E[\E_n[(Y+1)I^c(Y)]] = \E_{G_\star}[(Y+1)I^c(Y)]$, we have
\begin{align*}
\E\Bigg[\bm{1}_{\cE}\E_{G_\star}\Big[(\widehat f-\theta_{G_\star})^2 + (\widehat f-q)^2\Big]\Bigg] &\leq C\Big(\E_{G_\star}[(q-\theta_{G_\star})^2] + L^2\,\E_{G_\star}[(Y+1)I^c(Y)] + R\Big)\\
&\leq C\big(\E_{G_\star}[(q-\theta_{G_\star})^2]+R\big).
\end{align*}
For the complementary event $\cE^c$, we first derive a pointwise upper bound of $\E_{G_\star}\big[
(\widehat f-\theta_{G_\star})^2
+(\widehat f-q)^2\big]$. By Lemma \ref{lem:diff_ineq},
for every realized $\widehat f$,
\begin{align*}
\E_{G_\star}[(\widehat f(Y)-Y)^2] + \E_{G_\star}[(q(Y)-Y)^2]
\leq CL^2\big(m_1(G_\star)+1\big).
\end{align*}
Furthermore, since $\E_{G_\star}[(\theta_{G_\star}(Y)-Y)^2] \leq \E_{G_\star}[(\theta-Y)^2] = m_1(G_\star)$, we have for every realization of $Y^n$
\begin{align}\label{eq:heavy_deterministic_risk_envelope}
\E_{G_\star}\Big[(\widehat f-\theta_{G_\star})^2 + (\widehat f-q)^2\Big] \leq CL^2\big(m_1(G_\star)+1\big).
\end{align}
Then the contribution from $\cE^c$ is at most
\begin{align*}
\E\Bigg[\bm{1}_{\cE^c}\E_{G_\star}\Big[(\widehat f-\theta_{G_\star})^2 + (\widehat f-q)^2\Big]\Bigg] \leq Cn^{-10}L^2(m_1(G_\star)+1) \leq CR.
\end{align*}
For the last step, note that $m_1(G_\star)+1 =\E_{G_\star}[Y+1]\leq A + 1+\E_{G_\star}[(Y+1)I^c(Y)]$, so that
\begin{align*}
n^{-10}L^2\big(m_1(G_\star)+1\big) \leq \frac{(A+1)L^2}{n^{10}} + L^2\,\E_{G_\star}\big[(Y+1)I^c(Y)\big] \leq \frac{2A^{3/2}L^{11/2}}{n} + L^2\,\E_{G_\star}\big[(Y+1)I^c(Y)\big] \leq 2R,
\end{align*}
using $A, L, n\geq 1$ and the definition (\ref{eq:heavy_remainders}) of $R$. Combining the contributions from $\cE$ and $\cE^c$ proves \eqref{eq:heavy_comparison_expected}.
\end{proof}

\begin{proof}[Proof of Theorem \ref{thm:eb_finite_moment}]
Fix $G_\star\in\cG_p(M_p)$ and let $\rho=n^{-B}$, where $B>0$ is a sufficiently large universal constant.

We first consider the case $M_p\geq n^{2p}$. By Lemma \ref{lem:diff_ineq}, we have
\begin{align*}
\Reg(\widehat f;G_\star) &\leq C\log^2(1/\rho)\big(m_1(G_\star)+1\big)\\
&\leq C\big(M_p^{1/p}+1\big)\log^2 n \leq Cn^{-2(p-1)/(2p+1)}M_p^{3/(2p+1)}\log^2 n,
\end{align*}
where the last inequality follows from $M_p\geq n^{2p}$ and
\begin{align*}
\frac{n^{-2(p-1)/(2p+1)}M_p^{3/(2p+1)}}{M_p^{1/p}} = \Big(\frac{M_p}{n^{2p}}\Big)^{(p-1)/(p(2p+1))} \geq 1.
\end{align*}

It therefore suffices to assume $M_p<n^{2p}$. Choose
\begin{align}\label{eq:M_choice}
M = \max\Big\{C_0\log n, (nM_p)^{2/(2p+1)}\Big\},
\end{align}
where $C_0\geq B$ so that $M\geq B\log n=\log(1/\rho)$, and set
\begin{align*}
A=\ceil{C_A M}, \qquad q=\theta_{G_\star}(\cdot;\rho)\in\cF^{\Bayes,\rho}.
\end{align*}
We now bound the two terms on the right side of \eqref{eq:heavy_comparison_expected}. By Lemma~\ref{lem:heavy_approximation},
\begin{align*}
\E_{G_\star}[(q-\theta_{G_\star})^2] \leq 4\rho A^2 + 3\E_{G_\star}[(Y+1)\bm{1}_{Y>A}].
\end{align*}
Since $A\geq4M$ and $A\geq C_A\log(1/\rho)$, \eqref{eq:heavy_count_tail} gives, for $C_A$ sufficiently large,
\begin{align*}
\E_{G_\star}[(Y+1)\bm{1}_{Y>A}] \leq C\E_{G_\star}[\theta\bm{1}_{\theta > M}] + C(A+1)\rho^2.
\end{align*}
This also bounds the tail term in the definition \eqref{eq:heavy_remainders} of $R$, yielding
\begin{align*}
R\leq C\Big(\frac{A^{3/2}L^{11/2}}{n} + L^2\E_{G_\star}[\theta\bm{1}_{\theta > M}] + \rho^2(A+L^3)^3\Big).
\end{align*}
Plugging these bounds into Lemma~\ref{lem:comparison} and using $\rho\leq1$, $A\geq1$ and $L\geq1$, we obtain
\begin{align}\label{eq:heavy_shared_oracle}
\Reg(\widehat f;G_\star) \leq C\Big(\frac{A^{3/2}L^{11/2}}{n} + L^2\E_{G_\star}[\theta\bm{1}_{\theta > M}] + \rho A^2 + \rho^2(A+L^3)^3\Big).
\end{align}
Since $M_p<n^{2p}$, we have $(nM_p)^{2/(2p+1)}<n^2$, so \eqref{eq:M_choice} yields
\begin{align*}
M\leq Cn^2,\qquad A\leq CM,\qquad L\leq C\log n.
\end{align*}
In particular, $A+L^3\leq Cn^2$, so for sufficiently large $B$,
\begin{align*}
\rho A^2+\rho^2(A+L^3)^3 \leq C\big(n^{4-B}+n^{6-2B}\big)\leq C/n.
\end{align*}
Moreover, Lemma~\ref{lem:heavy_approximation} gives $\E_{G_\star}[\theta\bm{1}_{\theta > M}] \leq M_pM^{1-p} \leq M^{3/2}/n$, where the last inequality uses $M^{p+1/2}\geq nM_p$. Substituting these estimates into
\eqref{eq:heavy_shared_oracle}, we conclude that
\begin{align*}
\Reg(\widehat f;G_\star) &\leq C\frac{M^{3/2}}{n}\log^{11/2} n\\
&\leq C\Big(n^{-2(p-1)/(2p+1)}M_p^{3/(2p+1)} + \frac{\log^{3/2} n}{n}\Big)\log^{11/2} n\\
&\leq C\Big(n^{-2(p-1)/(2p+1)}M_p^{3/(2p+1)} + \frac{1}{n}\Big)\log^7 n,
\end{align*}
where the second inequality follows from \eqref{eq:M_choice} and the last uses $\log n\geq1$.

It remains to prove \eqref{eq:bounded_EB_rate}. Fix $M\geq1$ and $G_\star\in\cP([0,M])$. Since $\int\theta^pG_\star(\d\theta)\leq M^p$ for every $p>1$, we may apply \eqref{eq:finite_moment_EB_rate} with $p=\log n>1$ and $M_p=M^p$. For this choice,
\begin{align*}
n^{-\frac{2(p-1)}{2p+1}}M_p^{\frac{3}{2p+1}} = \frac{M^{3/2}}{n}\cdot n^{\frac{3}{2p+1}}M^{-\frac{3}{2(2p+1)}} \leq e^{3/2}\frac{M^{3/2}}{n},
\end{align*}
where the inequality uses $M\geq1$ and $n^{3/(2p+1)}\leq e^{3/2}$. Since $1/n\leq M^{3/2}/n$, substituting into \eqref{eq:finite_moment_EB_rate} gives \eqref{eq:bounded_EB_rate}.
\end{proof}

\subsection{Proofs of auxiliary results}\label{subsec:heavy_analytic_proofs}


\begin{lemma}\label{lem:diff_ineq}
Suppose that $\rho\leq e^{-2}$. There exists some universal $C>0$ such that for any $G$ on $\R_+$ and $y\in\bN$,
\begin{align}\label{eq:bound_theta_G_reg}
|\theta_G(y;\rho)-(y+1)| \leq C\sqrt{y+1}\log\frac{1}{\rho},
\end{align}
and
\begin{align*}
0\leq\theta_G(y+1;\rho)-\theta_G(y;\rho)\leq C\log\frac{1}{\rho}.
\end{align*}
\end{lemma}
\begin{proof}
For any $y\in\bN$, define the probability measure
\begin{align*}
\Pi_y(\d\theta):=\frac{\Poi(y;\theta)\big(G(\d\theta)+\rho\d\theta\big)}{f_G(y)+\rho}.
\end{align*}
Since $\int_0^\infty\Poi(y;\theta)\d\theta=1$, this is well-defined. Moreover,
\begin{align*}
\theta_G(y;\rho)&=(y+1)\frac{f_G(y+1)+\rho}{f_G(y)+\rho}=\int_0^\infty\theta\Pi_y(\d\theta)=:m_1(\Pi_y).
\end{align*}
Using $\Poi(y+1;\theta)=\theta\Poi(y;\theta)/(y+1)$ gives
\begin{align*}
\Pi_{y+1}(\d\theta)=\frac{\theta}{m_1(\Pi_y)}\Pi_y(\d\theta),
\end{align*}
and hence
\begin{align}\label{eq:diff_identity}
\theta_G(y+1;\rho)-\theta_G(y;\rho) = \frac{\int \theta^2 \Pi_y(\d\theta) }{m_1(\Pi_y)} - m_1(\Pi_y) =   \frac{\Var(\Pi_y)}{m_1(\Pi_y)}\geq0.
\end{align}

We claim that
\begin{align}\label{eq:Pi_variance}
\Var(\Pi_y)\leq\E_{\Pi_y}(\theta-y)^2\leq C\Big((y+1)\log\frac{1}{\rho}+\log^2\frac{1}{\rho}\Big).
\end{align}
Indeed, for any measurable $B\subset\R_+$,
\begin{align*}
\Pi_y(B)\leq\frac{1}{\rho}\sup_{\theta\in B}\Poi(y;\theta) + \int_B\Poi(y;\theta)\d\theta.
\end{align*}
Taking $B=\{\theta\geq0:|\theta-y|\geq t\}$, for the first term the Poisson Chernoff bounds give
\begin{align*}
\sup_{\theta\in B}\Poi(y;\theta) \leq C\exp\Big[-c\Big(\frac{t^2}{y+1}\wedge t\Big)\Big].
\end{align*}
For the second term, let $Z \sim \Gamma(y+1,1)$. Since its density is $f_Z(\theta) = \theta^y e^{-\theta}/y! = \Poi(y;\theta)$, we have
\begin{align*}
\int_B\Poi(y;\theta)\d\theta &= \P(Z \geq y + t) + \bm{1}_{t\leq y}\P(Z \leq y - t)\\
&\overset{(i)}{=} \P(\Poi(y+t) \leq y) + \bm{1}_{t\leq y}\P(\Poi(y-t) \geq y+1)\\
&\overset{(ii)}{\leq} C\exp\Big[-c\Big(
\frac{t^2}{y+1}\wedge t\Big)\Big],
\end{align*}
where $(i)$ follows from the Gamma--Poisson tail identities
\begin{align*}
\P\big(\Gamma(y+1,1)\geq x\big) =\P(\Poi(x)\leq y), \quad  \P\big(\Gamma(y+1,1)\leq x\big) = \P(\Poi(x)\geq y+1),
\end{align*}
and $(ii)$ follows again by the Poisson Chernoff bound. Consequently, we have
\begin{align*}
\P_{\Pi_y}(|\theta-y|\geq t)\leq\min\bigg\{1,\frac C\rho \exp\Big[-c\Big(\frac{t^2}{y+1}\wedge t\Big)\Big]\bigg\}.
\end{align*}
By splitting at $t_0=C_0\Big(\sqrt{(y+1)\log(1/\rho)}+\log(1/\rho)\Big)$ for some sufficiently large $C_0$ and integrating the tail, we obtain
\begin{align*}
\E_{\Pi_y}(\theta-y)^2 = \int_0^\infty 2t\P_{\Pi_y}(|\theta-y|\geq t)\d t \leq C\Big((y+1)\log\frac{1}{\rho}+\log^2\frac{1}{\rho}\Big),
\end{align*}
proving (\ref{eq:Pi_variance}).

By Jensen's inequality and (\ref{eq:Pi_variance}),
\begin{align}\label{eq:bayes_diff}
|\theta_G(y;\rho)-y| = |\E_{\Pi_y}[\theta - y]| \leq C\Big(\sqrt{(y+1)\log(1/\rho)}+\log(1/\rho)\Big).
\end{align}
Since $\log(1/\rho)\geq1$, the right side is at most $2C\sqrt{y+1}\log(1/\rho)$, and $|\theta_G(y;\rho)-(y+1)|\leq|\theta_G(y;\rho)-y|+1$; this proves (\ref{eq:bound_theta_G_reg}). We now consider two cases in (\ref{eq:diff_identity}). If $y\leq C_1\log(1/\rho)$ for a sufficiently large universal $C_1$, then monotonicity of $y\mapsto \theta_G(y;\rho)$ and (\ref{eq:bayes_diff}) gives
\begin{align*}
0\leq\theta_G(y+1;\rho)-\theta_G(y;\rho) \leq\theta_G(y+1;\rho) \leq y+1+C\Big(\sqrt{(y+2)\log(1/\rho)}+\log(1/\rho)\Big)\leq C'\log(1/\rho).
\end{align*}
If $y>C_1\log(1/\rho)$, then (\ref{eq:bayes_diff}) gives
\begin{align*}
m_1(\Pi_y)=\theta_G(y;\rho)\geq y-C\Big(\sqrt{(y+1)\log(1/\rho)}+\log(1/\rho)\Big)\geq y/2,
\end{align*}
for sufficiently large $C_1$. Combining this with (\ref{eq:diff_identity}) and (\ref{eq:Pi_variance}) yields
\begin{align*}
\theta_G(y+1;\rho)-\theta_G(y;\rho)\leq\frac{C\big((y+1)\log(1/\rho)+\log^2(1/\rho)\big)}{y/2}\leq C'\log\frac{1}{\rho},
\end{align*}
concluding the proof.
\end{proof}

\begin{lemma}\label{lem:heavy_approximation}
Let $G$ be a prior on $\R_+$ with $m_1(G)<\infty$. For every integer $A\geq1$,
\begin{align}\label{eq:heavy-lem_regdiff}
\E_G\big[\big(\theta_G(Y;\rho)-\theta_G(Y)\big)^2\big] \leq 4\rho A^2 + 3\E_G\big[(Y+1)\bm{1}_{Y>A}\big].
\end{align}
Moreover, for $M\geq1$ and $A\geq4M$,
\begin{align}\label{eq:heavy_count_tail}
\E_G\big[(Y+1)\bm{1}_{Y>A}\big] \leq C\E_G[\theta \bm{1}_{\theta > M}] + C(A+1)e^{-cA}.
\end{align}
Lastly, if $G\in\cG_p(M_p)$, then $\E_G[\theta\bm{1}_{\theta > M}] \leq M_p M^{1-p}$.
\end{lemma}
\begin{proof}
\textbf{Proof of \eqref{eq:heavy-lem_regdiff}.} Let $w_y:=f_G(y)/(f_G(y)+\rho)$. By \eqref{eq:bayes_estimator} and \eqref{eq:reg_bayes_rule},
\begin{align*}
\theta_G(y;\rho)-\theta_G(y) &=(1-w_y)\big(y+1-\theta_G(y)\big),\\
w_{y+1}\theta_G(y;\rho) &=w_y\theta_G(y).
\end{align*}
Since $f_G(y)(1-w_y)=\rho w_y$, these identities give
\begin{align}\label{eq:heavy_bayes_rules_difference}
f_G(y)\big(\theta_G(y;\rho)-\theta_G(y)\big)^2
=\rho(w_y-w_{y+1})\theta_G(y;\rho)\big(y+1-\theta_G(y)\big).
\end{align}

Fix an integer $k\geq A$. To bound the contribution of $y\leq k$, let
\begin{align*}
a_y:=(y+1)\theta_G(y;\rho),\qquad b_y:=\theta_G(y;\rho)\theta_G(y).
\end{align*}
Both sequences are nondecreasing since $\theta_G(\cdot)$ and $\theta_G(\cdot;\rho)$ are nonnegative and nondecreasing (see Lemma~\ref{lem:diff_ineq} for the latter). Setting $a_{-1}=b_{-1}=0$ and applying summation by parts to \eqref{eq:heavy_bayes_rules_difference}, we obtain
\begin{align}\label{eq:regularization-low}
\sum_{y=0}^k f_G(y)\big(\theta_G(y;\rho)-\theta_G(y)\big)^2
\notag&=\rho\sum_{y=0}^k(w_y-w_{y+1})(a_y-b_y)\\
\notag&=\rho\sum_{y=0}^k w_y\big[(a_y-a_{y-1})-(b_y-b_{y-1})\big]-\rho w_{k+1}(a_k-b_k)\\
\notag&\leq \rho\big[(1-w_{k+1})a_k+w_{k+1}b_k\big]\\
\notag&=\frac{\rho}{f_G(k)+\rho}\big[\rho(k+1)^2+f_G(k)\theta_G(k)^2\big]\\
&\leq \rho(k+1)^2+(k+1)(k+2)f_G(k+2),
\end{align}
where the last step follows from Jensen's inequality and the Poisson identity
\begin{align*}
f_G(k)\theta_G(k)^2\leq\E_G[\theta^2\bm{1}_{Y=k}]=(k+1)(k+2)f_G(k+2).
\end{align*}

For $y>k$, we use $|\theta_G(y;\rho)-\theta_G(y)|\leq|y+1-\theta_G(y)|$ and Jensen's inequality conditional on $Y$. For each fixed $\theta$, Poisson integration by parts gives
\begin{align*}
\E_\theta\big[\big((Y+1-\theta)^2-(Y+1)\big)\bm{1}_{Y>k}\big]
&=\theta(k+2-\theta)\Poi(k;\theta)\\
&=(k+1)(k+2)\big(\Poi(k+1;\theta)-\Poi(k+2;\theta)\big).
\end{align*}
Since $\E_\theta[(Y+1-\theta)^2]=\theta+1$ and $m_1(G)<\infty$, we may average over $G$ to obtain
\begin{align}\label{eq:regularization-tail}
\sum_{y>k}f_G(y)\big(\theta_G(y;\rho)-\theta_G(y)\big)^2
\notag&\leq \E_G\big[(Y+1-\theta)^2\bm{1}_{Y>k}\big]\\
&=\E_G\big[(Y+1)\bm{1}_{Y>k}\big]+(k+1)(k+2)\big(f_G(k+1)-f_G(k+2)\big).
\end{align}
Adding \eqref{eq:regularization-low} and \eqref{eq:regularization-tail} cancels the terms involving $f_G(k+2)$, yielding
\begin{align}\label{eq:heavy-regdiff}
\E_G\big[\big(\theta_G(Y;\rho)-\theta_G(Y)\big)^2\big]
\leq \rho(k+1)^2+\E_G\big[(Y+1)\bm{1}_{Y>k}\big]+(k+1)(k+2)f_G(k+1).
\end{align}
Finally, average \eqref{eq:heavy-regdiff} over $k=A,\ldots,2A-1$. Since $k+1\leq2A$ and
\begin{align*}
\frac1A\sum_{k=A}^{2A-1}(k+1)(k+2)f_G(k+1)
\leq 2\sum_{y=A+1}^{2A}(y+1)f_G(y) \leq 2\E_G\big[(Y+1)\bm{1}_{Y>A}\big],
\end{align*}
we obtain \eqref{eq:heavy-lem_regdiff}.

\noindent \textbf{Proof of \eqref{eq:heavy_count_tail}.} When $\theta\leq M$ and $A \geq 4M$, Poisson integration by parts and Chernoff's bound yield
\begin{align*}
\E_\theta[(Y+1)\bm{1}_{Y>A}] =\theta\P_\theta(Y\geq A)+\P_\theta(Y>A) \leq(M+1)(eM/A)^A \leq (A+1)e^{-cA}, 
\end{align*}
so further averaging over $G$ yields $\E_G[(Y+1)\bm{1}_{Y>A, \theta \leq M}] \leq (A+1)e^{-cA}$. For $\theta > M$, we have 
\begin{align*}
\E_G[(Y+1)\bm{1}_{Y>A, \theta > M}] \leq \E_G[(Y+1)\bm{1}_{\theta > M}] = \E_G[(\theta+1)\bm{1}_{\theta > M}] \leq 2\E_G[\theta\bm{1}_{\theta > M}].
\end{align*}
Combining the two estimates yields \eqref{eq:heavy_count_tail}. 

Finally, we have
\begin{align*}
\E_G[\theta\bm{1}_{\theta > M}] \leq M^{1-p}\int\theta^p G(\d\theta) \leq M_pM^{1-p},
\end{align*}
completing the proof.
\end{proof}

\subsubsection{The reverse Poincar\'e inequality}\label{sec:reverse-poincare}

Let
\begin{align*}
\delta_{G,G'}(y;\rho) = \theta_{G'}(y;\rho)-\theta_G(y;\rho).
\end{align*}
The following reverse Poincar\'e inequality for differences of regularized Bayes rules is the key to bounding $\E_{G_\star}[H_{f,2}^2I]$ in \eqref{eq:heavy_process_second_moments}.

\begin{proposition}\label{prop:reverse-poincare}
Let $0<\rho\leq e^{-2}$ and $h=\delta_{G,G'}(\cdot;\rho)$ for any two priors $G,G'$ on $\R_+$. There exists a universal constant $C>0$ such that for every $\theta\geq0$ and $Y\sim\Poi(\theta)$,
\begin{align*}
\E_\theta\big[Y(h(Y)-h(Y-1))^2\big]
\leq C\log^3(1/\rho)\,\E_\theta[h(Y)^2]+C\rho^2(1+\theta)^3.
\end{align*}
Here and below, the integrand on the left is defined to be zero when $Y=0$.
\end{proposition}

Recall that if $Y \sim \Poi(\theta)$ for some $\theta \in \R_+$, the usual Poisson Poincar\'e inequality states that for a test function $h: \bN \rightarrow \R$,
\begin{align}\label{eq:poisson_poincare}
\Var_{\theta}\big(h(Y)\big) \leq \E_{\theta}\big[Y\big(h(Y) - h(Y-1)\big)^2\big]. 
\end{align}
Proposition~\ref{prop:reverse-poincare} reverses this direction for the specific function $h$ using polynomial approximation. 

We prove Proposition~\ref{prop:reverse-poincare} using the following two lemmas. We start with the case where the Poisson mean $\theta$ is small.
\begin{lemma}\label{lemma:small-theta}
Let $0\leq\theta\leq\theta_0$, $Y\sim\Poi(\theta)$, and let
$h:\bN\to\R$ satisfy $|h(y)|\leq2(y+1)/\rho$ for every $y\geq0$.
With $T=e^2\theta_0+100\log(1/\rho)$,
\begin{align*}
\E_\theta\big[Y(h(Y)-h(Y-1))^2\big]
\leq 2(\theta+T)\E_\theta[h(Y)^2]
+\rho^2(\theta_0+1)^3.
\end{align*}
\end{lemma}
\begin{proof}[Proof of Lemma \ref{lemma:small-theta}]
Using $(a-b)^2\leq2a^2+2b^2$ and Poisson integration by parts,
\begin{align*}
\E_\theta\big[Y(h(Y)-h(Y-1))^2\big] \leq 2\E_\theta[Yh(Y)^2] + 2\E_\theta[Yh(Y-1)^2] = 2\E_\theta[Yh(Y)^2]+2\theta\E_\theta[h(Y)^2].
\end{align*}
To further bound the first term, splitting at $Y = T$ yields
\begin{align*}
\E_\theta[Yh(Y)^2] \leq T\E_\theta[h(Y)^2] + \E_\theta[Yh(Y)^2\bm{1}_{Y>T}].
\end{align*}
By the growth assumption on $h$, Cauchy--Schwarz, and the Poisson
moment bound $\E_\theta[Y^2(Y+1)^4]\leq C(\theta+1)^6$,
\begin{align*}
\E_\theta\big[Yh(Y)^2\bm{1}_{Y>T}\big] \leq\frac4{\rho^2} \E_\theta\big[Y^2(Y+1)^4\big]^{1/2}\P_\theta(Y>T)^{1/2} \leq C\rho^{-2}(\theta+1)^3\P_\theta(Y>T)^{1/2}.
\end{align*}
Since $T\geq e^2\theta$, the Poisson Chernoff bound gives $\P_\theta(Y>T)\leq(e\theta/T)^T\leq e^{-T}$ (with the claim immediate at $\theta=0$). Moreover, $T\geq100\log(1/\rho)$ and $\theta\leq\theta_0$, so the right side is bounded by
\begin{align*}
C\rho^{-2}(\theta+1)^3e^{-T/2} \leq C\rho^{48}(\theta_0+1)^3 \leq\frac12\rho^2(\theta_0+1)^3,
\end{align*}
where the final inequality uses $\rho\leq e^{-2}$. The proof is complete.
\end{proof}

Next we turn to the more difficult case of large-$\theta$.

\begin{lemma}\label{thm:single-Poisson}
There exist universal constants $C,C_0>0$ such that, for
$Y\sim\Poi(\theta)$ with $\theta\geq C_0\log^3(1/\rho)$ and any
priors $G,G'$ on $\R_+$,
\begin{align*}
\E_\theta\Big[Y\big(\delta_{G,G'}(Y;\rho)
 -\delta_{G,G'}(Y-1;\rho)\big)^2\Big]
\leq C\Big(\log(1/\rho)\log^2(\theta/\rho)
\E_\theta[\delta_{G,G'}(Y;\rho)^2]+\rho^2\theta^3\Big).
\end{align*}
\end{lemma}

\begin{proof}[Proof of Proposition~\ref{prop:reverse-poincare}]
Let $C_0\geq1$ be as in Lemma~\ref{thm:single-Poisson}. If $\theta\leq C_0\log^3(1/\rho)$, apply Lemma~\ref{lemma:small-theta} with $\theta_0=\theta$. Indeed, $|h(y)|\leq2(y+1)/\rho$ by \eqref{eq:reg_bayes_rule}, and $\theta+T\leq C\log^3(1/\rho)$. If $C_0\log^3(1/\rho)<\theta\leq\rho^{-2}$, the claim follows from Lemma~\ref{thm:single-Poisson} and $\log(\theta/\rho)\leq3\log(1/\rho)$. Finally, if $\theta>\rho^{-2}$, the increment bound in Lemma~\ref{lem:diff_ineq} gives
\begin{align*}
\E_\theta\big[Y(h(Y)-h(Y-1))^2\big]
\leq C\theta\log^2(1/\rho)\leq C\rho^2\theta^3.
\end{align*}
\end{proof}

It remains to prove Lemma~\ref{thm:single-Poisson}. The following lemma shows that the regularized Bayes rule $\theta_G(\cdot;\rho)$ is well approximated by a low-degree polynomial within a certain range. For polynomials, a reverse Poincar\'e inequality follows from an orthogonal expansion in the Poisson--Charlier basis (see Appendix~\ref{sec:poisson_charlier}).

\begin{lemma}\label{lemma:poly-approx}
Let $\theta\geq C_0\log^3(1/\rho)$, where $C_0$ is sufficiently large.
For a sufficiently large universal $C_1$, put
\begin{align*}
I_\theta=\left[\theta-w,\theta+w\right],\qquad
w=\sqrt{C_1\theta\log(1/\rho)}\,\log(\theta/\rho).
\end{align*}
For a prior $G$ and real $x\geq 0$, extend the mixture pmf and the regularized Bayes rule (\ref{eq:reg_bayes_rule}) to non-integer arguments by
\begin{align*}
f_G(x) :=\frac{1}{\Gamma(x+1)}\int_0^\infty e^{-\lambda}\lambda^x\,G(\d\lambda), \qquad \theta_G(x;\rho) :=(x+1)\frac{f_G(x+1)+\rho}{f_G(x)+\rho},
\end{align*}
which agree with the original definitions when $x\in\bN$. Then for every prior $G$ there exists a real polynomial $P$ of degree $D\leq C\log(1/\rho)\log^2(\theta/\rho)$ such that
\begin{align*}
\sup_{x\in I_\theta}|\theta_G(x;\rho)-P(x)|\leq\rho, \qquad \sup_{x\in I_\theta}|P(x)|\leq\frac{4\theta}{\rho}.
\end{align*}
\end{lemma}

The additional factor $\log(\theta/\rho)$ in the definition of $I_\theta$ allows the Poisson concentration bound to dominate the growth of $P$ outside $I_\theta$, which we make precise in the following lemma.

\begin{lemma}\label{lemma:tail}
Let $Y\sim\Poi(\theta)$ and let $P,I_\theta$ be as in
Lemma \ref{lemma:poly-approx}. For sufficiently large universal
constants $C_1,C_0$,
\begin{align*}
\E_\theta[(P(Y)-\theta)^2\bm{1}_{\{Y\notin I_\theta\}}]
\leq\rho^2\theta^2.
\end{align*}
\end{lemma}

In the following, we first prove the analytic approximation Lemma \ref{lemma:poly-approx}, then the tail estimate in Lemma \ref{lemma:tail}, and finally Lemma \ref{thm:single-Poisson}. We need the following two auxiliary results for the proof of Lemma \ref{lemma:poly-approx}.

\begin{lemma}\label{lemma:Gamma-function}
For $x\geq10$ and $|v|\leq c\sqrt x$, where $c>0$ is a fixed small universal constant,
\begin{align*}
|\Gamma(x+iv)| \asymp\Gamma(x),\qquad \arg\Gamma(x+iv) = v\log x+O\Big(\frac{|v|^3}{x^2}+\frac{|v|}{x}+\frac1x\Big).
\end{align*}
The argument is chosen from the analytic branch of $\log\Gamma$ in the right half-plane.
\end{lemma}
\begin{proof}
Uniformly in the stated region, Stirling's expansion gives 
\begin{align*}
\log\Gamma(z) = (z-\tfrac12)\log z-z + \frac{1}{2}\log(2\pi) + O(|z|^{-1}).
\end{align*}
Write $z=x+iv$, $r=\sqrt{x^2+v^2}$, and $\phi=\arctan(v/x)$. Taking real and imaginary parts yields
\begin{align*}
\Re\log\Gamma(x+iv)-\log\Gamma(x) = (x-\tfrac12)\log(r/x)-v\phi+O(x^{-1}) = O((v^2+1)/x),
\end{align*}
and
\begin{align*}
\Im\log\Gamma(x+iv) =v\log r+(x-\tfrac12)\phi-v+O(x^{-1}) =v\log x+O(|v|^3/x^2+|v|/x+x^{-1}).
\end{align*}
Since $\Re \log \Gamma(z) = \log |\Gamma(z)|$ and $|v| \leq c\sqrt{x}$, the first bound yields that $\log\big(|\Gamma(x+iv)|/\Gamma(x)\big) = O(1)$, proving the first claim. The second claim is directly implied by the second bound, since $\Im \log \Gamma(z) = \arg \Gamma(z)$ for the chosen branch of the logarithm.
\end{proof}

We use the standard Bernstein-ellipse estimate for polynomial
approximation \cite[Theorem 8.2]{trefethen2020approximation}.

\begin{lemma}\label{lemma:bernstein}
Suppose $F$ is analytic in a neighborhood of the closed Bernstein
ellipse with parameter $\sigma>1$ and satisfies $|F|\leq B$ there.
Its degree-$D$ Chebyshev truncation on $[-1,1]$ obeys
\begin{align*}
\|F-P_D\|_{\infty,[-1,1]}
\leq\frac{2B}{\sigma-1}\sigma^{-D}.
\end{align*}
In particular, for $\sigma=1+h$, $0<h<1$, error at most $\eta$ is
achieved with $D=O(h^{-1}\log(B/(h\eta)))$.
\end{lemma}

\begin{proof}[Proof of Lemma \ref{lemma:poly-approx}]
In this proof write $L_0=\log(1/\rho)$ and $K=\log(\theta/\rho)$, so $K\geq L_0\geq2$. The functions $f_G$ and $\theta_G(\cdot;\rho)$ in the statement extend analytically to $\Re z>0$ by the same formulas:
\begin{align*}
f_G(z) =\frac{\int_0^\infty e^{-\lambda}\lambda^zG(\d\lambda)}{\Gamma(z+1)}, \qquad \theta_G(z;\rho) =(z+1)\frac{f_G(z+1)+\rho}{f_G(z)+\rho}.
\end{align*}
We will bound $\theta_G(z;\rho)$ uniformly on the strip
\begin{align*}
\mathcal S=\{z=x+iv:x\in[\theta/2,2\theta],\ |v|\leq t\},
\qquad t=c\sqrt{\theta/L_0},
\end{align*}
where $c>0$ is sufficiently small. In particular, Lemma \ref{lemma:Gamma-function} applies uniformly throughout this strip.

Fix $x\in[\theta/2,2\theta]$ and introduce the window
\begin{align*}
I'(x)=[x-u,x+u],\qquad u=\sqrt{C_2\theta L_0},
\end{align*}
with $C_2$ sufficiently large. By increasing $C_0$, we may assume $u\leq x/2$ uniformly over this range of $x$. For $\lambda\in I'(x)$, Lemma \ref{lemma:Gamma-function} (applied with $x+1$ in place of $x$) gives
\begin{align*}
\arg\frac{e^{-\lambda}\lambda^{x+iv}}{\Gamma(x+iv+1)} = v\log(\lambda/x) + O\Big(\frac{|v|^3}{\theta^2} + \frac{|v|+1}{\theta}\Big).
\end{align*}
Indeed the phase of $\lambda^{x+iv}$ is $v\log\lambda$, while $\arg\Gamma(x+iv+1)=v\log x$ up to the displayed error. Since $|\log(\lambda/x)|\leq Cu/\theta$ in the window and $|v|\leq t=c\sqrt{\theta/L_0}\leq\sqrt\theta$,
\begin{align*}
\left|\arg\frac{e^{-\lambda}\lambda^{x+iv}}{\Gamma(x+iv+1)}\right| \leq C|v|\sqrt{\frac{C_2L_0}{\theta}}+\frac{C}{\sqrt\theta} \leq Cc\sqrt{C_2}+\frac{C}{\sqrt\theta}.
\end{align*}
Choose $c$ small enough (depending only on $C_2$) and then $C_0$ large enough, recalling $\theta\geq C_0L_0^3\geq C_0$, so that the last quantity is at most $\pi/3$. Thus the integral over $I'(x)$ has nonnegative real part:
\begin{align*}
\Re\int_{I'(x)}
\frac{e^{-\lambda}\lambda^{x+iv}}{\Gamma(x+iv+1)}
G(\d\lambda)\geq0.
\end{align*}

For the complementary integral, we use the following elementary bound, valid for all real $x>0$ and $u>0$:
\begin{align*}
\sup_{\lambda>0:\,|\lambda-x|>u}\frac{e^{-\lambda}\lambda^x}{\Gamma(x+1)} \leq C\exp\Big[-c_1\Big(\frac{u^2}{x+1}\wedge u\Big)\Big].
\end{align*}
Indeed, with $s=\lambda/x-1$ we have $e^{-\lambda}\lambda^x=e^{-x}x^x\exp[-x(s-\log(1+s))]$, where $s-\log(1+s)\geq c(s^2\wedge|s|)$ for all $s>-1$, and $e^{-x}x^x/\Gamma(x+1)\leq C$ by Stirling's formula. Combined with the first claim of Lemma \ref{lemma:Gamma-function}, this gives
\begin{align*}
\Big|\int_{I'(x)^c} \frac{e^{-\lambda}\lambda^{x+iv}}{\Gamma(x+iv+1)} G(\d\lambda)\Big| \leq C\sup_{|\lambda-x|>u} \frac{e^{-\lambda}\lambda^x}{\Gamma(x+1)} \leq C\exp\Big[-c_1\Big(\frac{u^2}{x+1}\wedge u\Big)\Big] \leq\rho/2,
\end{align*}
where the last step follows from $x\asymp\theta$ and a sufficiently large choice of $C_2$. Since the term $\rho$ is real and positive, these two estimates imply
$\Re(f_G(z)+\rho)\geq\rho/2$ for $z\in\mathcal S$. In particular, the denominator $f_G(z)+\rho$ has no zero on $\mathcal S$. Furthermore,
\begin{align*}
|f_G(z+1)| \leq\frac{\sup_{\lambda\geq0} e^{-\lambda}\lambda^{x+1}}{|\Gamma(z+2)|} \leq C\frac{e^{-(x+1)}(x+1)^{x+1}}{\Gamma(x+2)}\leq C,
\end{align*}
using again the first claim of Lemma \ref{lemma:Gamma-function}. Since $|z+1|\leq C\theta$ on the strip, we conclude that
\begin{align}\label{eq:heavy_complex_strip_bound}
\sup_{z\in\mathcal S}|\theta_G(z;\rho)| \leq C\theta/\rho.
\end{align}


We now approximate $\theta_G(\cdot;\rho)$ on $I_\theta=[\theta-w,\theta+w]$, where $w=\sqrt{C_1\theta L_0}\,K$. Choose $C_0$ sufficiently large, after $C_1$, so that $w\leq\theta/4$. Define
\begin{align}\label{eq:F_rescale}
F(\xi) = \theta_G(\theta+w\xi;\rho),
\end{align}
so that $\xi\in[-1,1]$ parametrizes the approximation interval $I_\theta$ through $\xi\mapsto\theta+w\xi$. Consider the Bernstein ellipse $E_\sigma$ around $[-1,1]$, with $\sigma=1+h$. Under this rescaling, the ellipse corresponds to $\theta+wE_\sigma$ in the original complex plane, whose horizontal and vertical semiaxes are respectively
\begin{align*}
\frac{w}{2}(\sigma+\sigma^{-1}) \asymp w, \qquad \frac{w}{2}(\sigma-\sigma^{-1}) \asymp wh.
\end{align*}
Consequently, choosing
\begin{align*}
h\asymp\frac{t}{w}
\asymp\frac{1}{\sqrt{C_1}L_0K}
\end{align*}
with a sufficiently small implicit constant
ensures that $\theta+wE_\sigma$ is contained
strictly in $\mathcal S$.

By (\ref{eq:heavy_complex_strip_bound}), the analytic function $F$ is bounded by $B=C\theta/\rho$ on this ellipse. Applying Lemma \ref{lemma:bernstein} to $F$ of (\ref{eq:F_rescale}) gives a polynomial approximation on $[-1,1]$ with uniform error at most $\rho$ and degree
\begin{align*}
D\leq Ch^{-1}\log\frac{B}{h\rho} \leq C\sqrt{C_1}L_0K^2,
\end{align*}
where the last inequality uses $K \geq L_0 \geq 2$ and our choice of $C_0$ sufficiently large after $C_1$. Rescaling the polynomial back to $I_\theta$ proves the claimed approximation.

Finally, for $x\in I_\theta$, the real-argument bound $0\leq\theta_G(x;\rho)\leq 2(x+1)/\rho$, together with $x\leq5\theta/4$ and $|P(x)-\theta_G(x;\rho)|\leq\rho$, gives $|P(x)|\leq4\theta/\rho$ for sufficiently large $C_0$. This completes the proof.
\end{proof}

\begin{proof}[Proof of Lemma \ref{lemma:tail}]
Write $L_0=\log(1/\rho)$ and $K=\log(\theta/\rho)$, and put
$w=\sqrt{C_1\theta L_0}\,K$. Lemma \ref{lemma:poly-approx} gives a degree $D\leq c_D L_0K^2$, where $c_D\leq C\sqrt{C_1}$. By the Chebyshev extremal inequality \cite[Section 2.7]{rivlin1990chebyshev}, any degree-$D$ polynomial bounded by $B$ on $[\theta-w,\theta+w]$ satisfies
\begin{align}\label{eq:heavy_chebyshev_growth}
|P(\theta+uw)|\leq B|T_D(u)| \leq B(2|u|)^D, \qquad |u|\geq1.
\end{align}
Here $B=4\theta/\rho$ and $T_D$ is the Chebyshev polynomial of the first kind. In particular, the growth outside $I_\theta$ is at most polynomial in the distance from that interval.

Decompose $\{Y\notin I_\theta\}$ into dyadic shells
\begin{align*}
\mathcal A_j = \Big\{2^jw < |Y-\theta| \leq 2^{j+1}w \Big\}, \qquad j\geq0.
\end{align*}
On $\mathcal A_j$, inequality \eqref{eq:heavy_chebyshev_growth} and $\rho\leq1$ imply
\begin{align*}
|P(Y)-\theta|^2 \leq \frac{C\theta^2}{\rho^2}(2^{j+2})^{2D}.
\end{align*}
On the other hand, the Poisson Chernoff bound gives
\begin{align*}
\P_\theta(\mathcal A_j)
&\leq2\exp\left[-c_1\left(\frac{4^jw^2}{\theta}
\wedge2^jw\right)\right].
\end{align*}
Therefore,
\begin{align}\label{eq:heavy_shell_bound}
\E_\theta[(P(Y)-\theta)^2\bm{1}_{\mathcal A_j}] \leq\frac{C\theta^2}{\rho^2}(2^{j+2})^{2D}e^{-E_j}, \qquad \text{ with } E_j = c_1\min\Big\{C_1 4^jL_0K^2, 2^j\sqrt{C_1\theta L_0}K\Big\}.
\end{align}
We check that $E_j$ dominates the polynomial-growth exponent $2D(j+2)\log2$ in both regimes. First, $4^j\geq(j+2)/2$ and $D\leq c_D L_0K^2$, hence
\begin{align*}
c_1C_1 4^jL_0K^2 \geq \frac{c_1C_1}{2}(j+2)L_0K^2 \geq 4D(j+2)\log 2
\end{align*}
provided $C_1$ is sufficiently large (this is possible because
$c_D=O(\sqrt{C_1})$). Second, $2^j\geq(j+2)/2$ gives
\begin{align*}
c_1 2^j\sqrt{C_1\theta L_0}K \geq \frac{c_1}{2}\sqrt{\frac{C_1\theta}{L_0K^2}} (j+2)L_0K^2.
\end{align*}
For $K=L_0+\log\theta\geq2$, the function $\theta/K^2$ is nondecreasing in $\theta$. Consequently, $\theta\geq C_0L_0^3$ implies that $\theta/(L_0K^2)$ can be made larger than any prescribed universal constant by choosing $C_0$ sufficiently large. In particular, we may ensure
\begin{align*}
\frac{c_1}{2}\sqrt{\frac{C_1\theta}{L_0K^2}} \geq 4c_D\log2,
\end{align*}
and hence the second regime defining $E_j$ also dominates $4D(j+2)\log2$. Consequently, the right side of (\ref{eq:heavy_shell_bound}) satisfies $(2^{j+2})^{2D}e^{-E_j}\leq e^{-E_j/2}$. Lastly, note that the expression of $E_j$ satisfies 
\begin{align*}
E_j\geq c_1\min\Big\{C_1, \sqrt{\frac{C_1\theta}{L_0K^2}}\Big\} 2^jL_0K^2,
\end{align*}
hence taking $C_1$ and then $C_0$ sufficiently large and summing \eqref{eq:heavy_shell_bound} over $j\geq0$, we obtain
\begin{align*}
\E_\theta[(P(Y)-\theta)^2\bm{1}_{Y\notin I_\theta}] \leq \frac{C\theta^2}{\rho^2} \sum_{j \geq 0}e^{-c_2 2^jL_0K^2}\leq\frac{C\theta^2}{\rho^2}e^{-c_3L_0K^2} \leq \rho^2\theta^2,
\end{align*}
where the last step uses $K\geq L_0\geq2$ and our choice of $C_0$ sufficiently large after $C_1$.
\end{proof}

We are now ready to prove Lemma \ref{thm:single-Poisson}.
\begin{proof}[Proof of Lemma \ref{thm:single-Poisson}]
Write $\delta=\delta_{G,G'}$ as a shorthand, and let $P,P'$ denote the polynomials from Lemma \ref{lemma:poly-approx} for $G,G'$ respectively. Set $Q=P'-P$. Then $\deg Q\leq D$ and $|Q(x)-\delta(x)|\leq2\rho$ for $x\in I_\theta$. Since $w=\sqrt{C_1\theta\log(1/\rho)}\log(\theta/\rho)$, the Poisson Chernoff bound, after increasing $C_1$, gives
\begin{align*}
\P_\theta(\{Y-1,Y\}\not\subseteq I_\theta)
\leq\rho^{10}.
\end{align*}
Let $\mathcal A=\{\{Y-1,Y\}\subseteq I_\theta\}$. On $\mathcal A$, we have $|\delta(Y)-\delta(Y-1)-(Q(Y)-Q(Y-1))|\leq 4\rho$. On $\mathcal A^c$, the universal bound $|\delta(y)| \leq 2(y+1)/\rho$ implies, for $Y\geq1$,
\begin{align*}
Y(\delta(Y)-\delta(Y-1))^2\leq C\rho^{-2}Y^3,
\end{align*}
while the left side is understood as zero for $Y=0$. Thus
\begin{align}\label{eq:combine_1}
\notag\E_\theta[Y(\delta(Y)-\delta(Y-1))^2] &\leq C\E_\theta[Y(Q(Y)-Q(Y-1))^2] + C\rho^2\E_\theta Y + C\rho^{-2}\E_\theta[Y^3\bm{1}_{\mathcal A^c}]\\
\notag &\leq C\E_\theta[Y(Q(Y)-Q(Y-1))^2] + C\rho^2\theta+C\rho^{-2} \E_\theta[Y^6]^{1/2}\P_\theta(\mathcal A^c)^{1/2}\\
&\leq C\E_\theta[Y(Q(Y)-Q(Y-1))^2] + C\rho^2\theta^3,
\end{align}
using $\theta \geq 1$, $\E_\theta[Y^6]^{1/2} \leq C\theta^3$, and $\P_\theta(\mathcal A^c) \leq \rho^{10}$.

Since $Q$ is a polynomial of degree at most $D$, the  reverse Poincar\'e inequality of Lemma \ref{lemma:reverse-Poincare} gives
\begin{align}\label{eq:combine_2}
\E_\theta[Y(Q(Y)-Q(Y-1))^2] \leq D\Var_\theta(Q(Y))\leq D\E_\theta[Q(Y)^2].
\end{align}
To transfer the right side bound on $Q$ back to $\delta$, note that on $I_\theta$, $Q^2\leq2\delta^2+8\rho^2$. On its complement, writing $Q=(P'-\theta)-(P-\theta)$ and applying Lemma \ref{lemma:tail}
to both polynomials gives
\begin{align}\label{eq:combine_3}
\notag\E_\theta[Q(Y)^2] &\leq 2\E_\theta[\delta(Y)^2] + 8\rho^2 +2\E_\theta[(P(Y)-\theta)^2\bm{1}_{\{Y\notin I_\theta\}}] + 2\E_\theta[(P'(Y)-\theta)^2\bm{1}_{\{Y\notin I_\theta\}}]\\
&\leq 2\E_\theta[\delta(Y)^2]+8\rho^2+4\rho^2\theta^2.
\end{align}
Finally, the construction gives $D\leq C\log(1/\rho)\log^2(\theta/\rho)$.
By taking $C_0$ sufficiently large, we also have $D\leq\theta$, so that $D(8\rho^2 + 4\rho^2\theta^2) \leq C\rho^2\theta^3$. Combining (\ref{eq:combine_1})-(\ref{eq:combine_3}) and using $\theta \geq 1$ yields
\begin{align*}
\E_\theta[Y(\delta(Y)-\delta(Y-1))^2] \leq C D\E_\theta[\delta(Y)^2] + C\rho^2\theta^3 \leq C\log(1/\rho)\log^2(\theta/\rho) \E_\theta[\delta(Y)^2] + C\rho^2\theta^3,
\end{align*}
which proves Lemma \ref{thm:single-Poisson}.
\end{proof}

\section{Proof of Theorem \ref{thm:monotone-class-lower-bound}}\label{section:mono_lb_proof}

Throughout this section, take $M\geq1$, let $\widehat f=\widehat f^{\mono}$, and write
\begin{align*}
U_M:=\Unif[0,M],\qquad p_y:=f_{U_M}(y),\qquad \theta_y:=\theta_{U_M}(y).
\end{align*}
Define the set 
\begin{align}\label{eq:def_JM}
\mathcal J_M := \big\{\ceil{M/8},\ldots,\floor{M/4}\big\}.
\end{align}
In the following, we assume $7M/8$ is an integer for simplicity of presentation. We start with some basic properties of the mixture pmf $p_y$ and Bayes rule $\theta_y$.
\begin{lemma}\label{lem:monoLB-interior-flatness}
The sequence $(p_y)_{y\geq0}$ is non-increasing, and $0<p_y\leq1/M$ for every $y\in\bN$. For all sufficiently large $M$,
\begin{align}\label{eq:monoLB-interior-mass}
\frac{1-e^{-M/128}}{M} \leq p_y\leq\frac1M, \qquad 0\leq y\leq 7M/8,
\end{align}
and
\begin{align}\label{eq:monoLB-interior-mean}
y+1-\frac{1}{8}\leq\theta_y\leq y+1, \qquad 0\leq y\leq 7M/8-1.
\end{align}
Moreover, $0\leq j-1<j<j+1<7M/8$ for every $j\in\mathcal J_M$.
\end{lemma}

\begin{proof}
Let $Z\sim\Poi(M)$. By repeated integration by parts,
\begin{align*}
p_y =\frac1M\int_0^M e^{-\lambda} \frac{\lambda^y}{y!}\d\lambda =\frac{1}{M}\Big(1-e^{-M} \sum_{k=0}^y\frac{M^k}{k!}\Big) = \frac1M\P(Z\geq y+1),
\end{align*}
hence $p_y$ is non-increasing and $0<p_y\leq1/M$. Next, the Poisson lower-tail Chernoff bound gives $\P(Z\leq7M/8)\leq e^{-M/128}$. For $y\leq7M/8$, it follows that
\begin{align*}
p_y=\frac{1-\P(Z\leq y)}{M}
\geq\frac{1-e^{-M/128}}{M},
\end{align*}
which proves (\ref{eq:monoLB-interior-mass}). For $y\leq7M/8-1$, the identity $\theta_y=(y+1)p_{y+1}/p_y$ gives
\begin{align*}
0 \leq(y+1)-\theta_y =(y+1)\frac{\P(Z=y+1)}{\P(Z\geq y+1)} \leq\frac{Me^{-M/128}}{1-e^{-M/128}} \leq \frac{1}{8}
\end{align*}
for all sufficiently large $M$, which proves (\ref{eq:monoLB-interior-mean}). The final claim follows from the definition of $\mathcal J_M$.
\end{proof}

The remainder of the proof has two steps. First, for each fixed $j\in\mathcal J_M$, we show in Section \ref{subsec:single_block} that $\widehat f(j)$ agrees with Robbins' estimator on an event whose probability can be made arbitrarily close to one by taking $n/M^3$ sufficiently large. Second, we bound in Section \ref{subsec:singleton_fluctuation} the expected squared fluctuation of Robbins' estimator on this event. Section \ref{subsec:monotone_conclusion} concludes the proof by combining the two parts.

\subsection{Identification of a singleton block}\label{subsec:single_block}

For integers $0\leq a\leq b$, define 
\begin{align}\label{eq:pop_block_ratio}
m_{a:b} :=\frac{\sum_{y=a}^b(y+1)p_{y+1}}{\sum_{y=a}^b p_y} = \frac{\sum_{y=a}^b p_y\theta_y}{\sum_{y=a}^b p_y}.
\end{align}
We first establish a strict separation between $m_{j:j} = \theta_j$ and that of nontrivial intervals ending or starting at $j$.

\begin{lemma}\label{lem:monoLB-margin-control-at-j}
For all sufficiently large $M$, uniformly over $j\in\mathcal J_M$,
\begin{align*}
m_{a:j} \leq m_{j:j} - \frac{3}{8} \quad (0\leq a<j), \qquad m_{j:b} \geq m_{j:j} + \frac{3}{8} \quad (j<b < 7M/8).
\end{align*}
\end{lemma}

\begin{proof}
Recall that $m_{j:j} = \theta_j$. By Lemma \ref{lem:monoLB-interior-flatness}, for $0\leq y<j$,
\begin{align*}
\theta_j-\theta_y \geq \Big(j+1-\frac{1}{8}\Big)-(y+1) \geq\frac{7}{8}.
\end{align*}
Similarly, for $j<y < 7M/8$,
\begin{align*}
\theta_y - \theta_j \geq \Big(y+1-\frac{1}{8}\Big)-(j+1) \geq \frac{7}{8}.
\end{align*}
For a left interval $[a,j]$ with $a<j$, (\ref{eq:monoLB-interior-mass}) gives
\begin{align*}
\sum_{y=a}^{j-1} p_y \geq p_{j-1} \geq \frac{1 - e^{-M/128}}{M}\geq\frac34p_j,
\end{align*}
where we used $e^{-M/128}\leq1/4$ and $p_j\leq1/M$.
It follows that
\begin{align*}
m_{j:j}-m_{a:j} = \frac{\sum_{y=a}^{j-1}p_y(\theta_j-\theta_y)}{p_j+\sum_{y=a}^{j-1} p_y} \geq\frac78\frac{\sum_{y=a}^{j-1} p_y}{p_j+\sum_{y=a}^{j-1} p_y} \geq\frac78 \cdot \frac37 = \frac38.
\end{align*}
For a right interval $[j,b]$ with $j< b < 7M/8$, a similar argument as above yields that $\sum_{y=j+1}^b p_y \geq (3/4)p_j$, and hence
\begin{align*}
m_{j:b} - m_{j:j} = \frac{\sum_{y=j+1}^b p_y(\theta_y-\theta_j)}{p_j+\sum_{y=j+1}^b p_y} \geq\frac78\frac{\sum_{y=j+1}^b p_y}{p_j+\sum_{y=j+1}^b p_y} \geq\frac38.
\end{align*}
\end{proof}

Next, write $N_y := N_{Y^n}(y) = \sum_{i=1}^n\bm{1}\{Y_i=y\}$ for the counts of Section \ref{subsec:preliminary_sure}. Whenever $\sum_{y=a}^b N_y>0$, define the empirical counterpart of (\ref{eq:pop_block_ratio}) as
\begin{align}\label{eq:emp_block_ratio}
\widehat m_{a:b} := \frac{\sum_{y=a}^b(y+1)N_{y+1}}{\sum_{y=a}^bN_y}.
\end{align}
By the isotonic-regression characterization of \cite[Lemma 1]{jana2023empirical}, the monotone SURE estimator $y \mapsto \widehat f(y)$ is piecewise constant. A maximal constant block is an interval $[a,b]$ on which $\widehat f$ is constant and which cannot be extended while preserving this property. On each such block, the fitted value equals the empirical block ratio $\widehat m_{a:b}$. In particular, if $\{j\}$ is a maximal constant block, then $\widehat f(j) = \widehat m_{j:j}$. The following lemma gives a sufficient condition for this to occur.

\begin{lemma}\label{lem:monoLB-singleton-criterion}
Let $A_n := \max_{1\leq i\leq n}Y_i$. Suppose $N_j>0$ and
\begin{align}\label{eq:monoLB-singleton-sufficient-condition}
\widehat m_{a:j} < \widehat m_{j:j} \quad (0 \leq a<j), \qquad \widehat m_{j:b} > \widehat m_{j:j} \quad (j < b\leq A_n).
\end{align}
Then $\{j\}$ is a maximal constant block of $\widehat f$ on $\{0,\ldots,A_n\}$, and $\widehat f(j)=\widehat m_{j:j}$.
\end{lemma}
\begin{proof}
Let $[a,b]$ be the maximal constant block containing $j$. The weighted isotonic regression optimality conditions (see \cite[Lemma 1]{jana2023empirical} and its proof) give $\widehat f(j)\leq\widehat m_{a:j}$ and $\widehat f(j)\geq\widehat m_{j:b}$. Combining these with (\ref{eq:monoLB-singleton-sufficient-condition}) gives
\begin{align*}
\widehat f(j) \leq\widehat m_{a:j} \overset{(i)}{\leq} \widehat m_{j:j} \overset{(ii)}{\leq} \widehat m_{j:b} \leq \widehat f(j),
\end{align*}
where $(i)$ is strict if $a<j$, and $(ii)$ is strict if $b>j$. Hence $a=b=j$ and $\widehat f(j) = \widehat m_{j:j}$.
\end{proof}

For an interval $I=[a,b]$, write $m_I=m_{a:b}$ and
$\widehat m_I=\widehat m_{a:b}$. For each $j\in\mathcal J_M$, define the collection of sets
\begin{align*}
\mathcal I_{M,j} :=\big\{[a,j]:0\leq a\leq j\big\} \cup \big\{[j,b]:j\leq b\leq 7M/8 - 1\big\}.
\end{align*}
Moreover, define the event
\begin{align}\label{eq:event_E_j}
E_{1,j}:= \Big\{\frac{n}{4M}\leq N_j\leq\frac{2n}{M}, \quad |\widehat m_I-m_I| \leq \frac{1}{32} \quad\text{for all }I\in\mathcal I_{M,j}, \quad \frac{1}{n}\sum_{y=j}^{7M/8}(y+1)N_{y+1} \geq \frac{M}{3} - \frac{1}{128} \Big\}.
\end{align}
Note that since every $I\in\cI_{M,j}$ contains $j$, $\{\widehat m_I: I \in \cI_{M,j}\}$ are well defined as the denominator in (\ref{eq:emp_block_ratio}) is strictly positive thanks to the condition $N_j \geq n/(4M)$. We first show that the event $E_{1,j}$ guarantees that $\{j\}$ is a maximal constant block.

\begin{lemma}\label{lem:monoLB-j-singleton}
For all sufficiently large $M$ and every $j\in\mathcal J_M$, on $E_{1,j}$ the set $\{j\}$ is a maximal constant block of $\widehat f$ on $\{0,\ldots,\max_{1\leq i\leq n}Y_i\}$, and
\begin{align*}
\widehat f(j) = \widehat m_{j:j} = (j+1)\frac{N_{j+1}}{N_j}.
\end{align*}
\end{lemma}
\begin{proof}
On $E_{1,j}$, for every $0\leq a<j$, Lemma \ref{lem:monoLB-margin-control-at-j} and the definition of $E_{1,j}$ imply
\begin{align*}
\widehat m_{a:j} \leq m_{a:j} + \frac{1}{32} \leq m_{j:j} -\frac{11}{32} < \widehat m_{j:j}.
\end{align*}
Similarly, for $j < b\leq 7M/8 - 1$,
\begin{align*}
\widehat m_{j:b} \geq m_{j:b} - \frac{1}{32} \geq m_{j:j} + \frac{11}{32} > \widehat m_{j:j}.
\end{align*}
It remains to prove that $\widehat m_{j:b} > \widehat m_{j:j}$ for $b \geq 7M/8$ as well, after which the result follows directly by Lemma \ref{lem:monoLB-singleton-criterion}. Since $0<\sum_{y=j}^b N_y\leq n$, the last condition in
$E_{1,j}$ gives
\begin{align*}
\widehat m_{j:b} = \frac{\sum_{y=j}^b(y+1)N_{y+1}}{\sum_{y=j}^bN_y} \geq \frac{1}{n}\sum_{y=j}^{7M/8}(y+1)N_{y+1} \geq\frac M3-\frac1{128}.
\end{align*}
On the other hand, since $m_{j:j} = \theta_j$, (\ref{eq:monoLB-interior-mean}) of Lemma \ref{lem:monoLB-interior-flatness} gives
\begin{align*}
\widehat m_{j:j} \leq m_{j:j}+\frac1{32}
\leq j+1+\frac1{32}
\leq\frac M4+\frac{33}{32}.
\end{align*}
Thus for sufficiently large $M$ ($M \geq 16$ is enough), $\widehat m_{j:b} > \widehat m_{j:j}$ also holds for every $b \geq 7M/8$, concluding the proof.
\end{proof}

Next, we show that uniformly over $j \in \mathcal J_M$, the event $E_{1,j}$ of (\ref{eq:event_E_j}) holds with probability close to one when $n/M^3$ is large.
\begin{lemma}\label{lem:monoLB-E1}
There exists some universal $c>0$ such that, for all sufficiently large $M$, every $n\geq1$, and every $j\in\mathcal J_M$,
\begin{align*}
\P(E_{1,j}^c) \leq \frac{8}{\exp(cn/M^3)-1}.
\end{align*}
\end{lemma}

\begin{proof}
Fix $j\in\mathcal J_M$. For a nonempty interval
$I=[a,b]$ with $0\leq a\leq b \leq 7M/8$, set
\begin{align*}
v_I :=\sum_{y\in I}p_y, \quad u_I:=\sum_{y\in I}(y+1)p_{y+1}, \quad \widehat v_I :=\frac1n\sum_{i=1}^n\bm{1}\{Y_i\in I\}, \quad \widehat u_I :=\frac{1}{n}\sum_{i=1}^nY_i\bm{1}\{Y_i-1\in I\},
\end{align*}
so that $m_I=u_I/v_I$ and, whenever $\widehat v_I>0$,
$\widehat m_I=\widehat u_I/\widehat v_I$. Define the auxiliary event
\begin{align*}
F_I:=\left\{
|\widehat v_I-v_I|\leq\frac{v_I}{128M},
\quad
|\widehat u_I-u_I|\leq\frac{v_I}{128}
\right\}.
\end{align*}

We will apply to both $\widehat v_I$ and $\widehat u_I$ Bernstein's inequality: if $X_1,\ldots,X_n$ are independent and centered, with $|X_i|\leq B$ and $\E[X_i^2]\leq\sigma^2$, then
\begin{align*}
\P\Big(\Big|\frac1n\sum_{i=1}^nX_i\Big|>t\Big) \leq 2\exp\Big(-\frac{nt^2}{2(\sigma^2+Bt/3)}\Big).
\end{align*}
For $\widehat v_I$, apply this inequality to $X_i=\bm{1}\{Y_i\in I\}-v_I$, with $B=1$, $\sigma^2=v_I$, and $t=v_I/(128M)$. For $\widehat u_I$, let $W_i=Y_i\bm{1}\{Y_i-1\in I\}$. Since $I=[a,b] \subset [0, 7M/8]$, we have $0\leq W_i\leq M$. Moreover, we have
\begin{align*}
\E[W_i^2]\leq M\E[W_i] = Mu_I\leq M^2v_I,
\end{align*}
where the last step follows from $u_I=\sum_{y\in I}p_y\theta_y\leq Mv_I$ via $\theta_y \in [0,M]$. Thus we can apply Bernstein's inequality to $W_i-u_I$, with $B=M$, $\sigma^2=M^2v_I$, and $t=v_I/128$. These two applications give, for a universal constant $C>0$,
\begin{align*}
\P\Big(|\widehat v_I-v_I|>\frac{v_I}{128M}\Big) \vee \P\Big(|\widehat u_I-u_I|>\frac{v_I}{128}\Big) \leq 2\exp\Big(-C\frac{nv_I}{M^2}\Big),
\end{align*}
and hence
\begin{align}\label{eq:F_inequality}
\P(F_I^c) \leq 4\exp\Big(-C\frac{nv_I}{M^2}\Big) \leq 4\exp\Big(-C\frac{n|I|}{2M^3}\Big),
\end{align}
where the second inequality follows from $v_I\geq |I|/(2M)$ via Lemma \ref{lem:monoLB-interior-flatness}.

We next verify that $\cap_{I\in\mathcal I_{M,j}}F_I\subseteq E_{1,j}$. On this intersection, for every $I\in\mathcal I_{M,j}$, we have $\widehat v_I \geq v_I/2 > 0$ for large enough $M$, which further implies that
\begin{align*}
|\widehat m_I-m_I| \leq \frac{2|\widehat u_I-u_I|}{v_I} + \frac{2u_I|\widehat v_I-v_I|}{v_I^2} \leq \frac{2}{128} + \frac{2}{128} = \frac{1}{32}.
\end{align*}
For $I=[j,j]$, the bound $|\widehat v_I - v_I|\leq v_I/(128 M)$ entails that
\begin{align*}
p_j\Big(1-\frac1{128M}\Big) \leq\frac{N_j}{n} \leq p_j\Big(1+\frac1{128M}\Big).
\end{align*}
Since $1/(2M)\leq p_j\leq1/M$ by Lemma \ref{lem:monoLB-interior-flatness}, it follows that $n/(4M)\leq N_j\leq 2n/M$, as desired. For the last condition in (\ref{eq:event_E_j}),  (\ref{eq:monoLB-interior-mass}) gives
\begin{align*}
u_{[j,7M/8-1]} = \sum_{k=j+1}^{7M/8}kp_k \geq \frac{1-e^{-M/128}}{2M} \Big(\frac{7M}{8}\Big(\frac{7M}{8}+1\Big)-j(j+1)\Big) \overset{(\ast)}{\geq} (1-e^{-M/128}) \Big(\frac{45M}{128}+\frac{5}{16}\Big) \geq\frac {M}{3}
\end{align*}
for all sufficiently large $M$, where we used $j\leq M/4$ in $(\ast)$. Since $v_{[j,7M/8-1]}\leq1$, the event $F_{[j,7M/8-1]}$ implies
\begin{align*}
\frac{1}{n}\sum_{y=j}^{7M/8}(y+1)N_{y+1} \geq \widehat u_{[j,7M/8-1]} \geq u_{[j,7M/8-1]}-\frac{v_{[j,7M/8-1]}}{128} \geq \frac M3-\frac{1}{128}.
\end{align*}
This proves the inclusion $\cap_{I\in\mathcal I_{M,j}}F_I\subseteq E_{1,j}$.

Finally, note that for each length $\ell$, there are at most two intervals in $\cI_{M,j}$, one ending at $j$ and one starting at $j$. Hence we have as desired that
\begin{align*}
\P(E_{1,j}^c) \leq\sum_{I\in\mathcal I_{M,j}}\P(F_I^c) \leq 8\sum_{\ell=1}^{\infty} \exp\Big(-C\frac{n\ell}{2M^3}\Big) = \frac{8}{\exp\big(Cn/(2M^3)\big)-1}.
\end{align*}
\end{proof}

\subsection{Fluctuation of a singleton block}\label{subsec:singleton_fluctuation}

\begin{lemma}\label{lem:monoLB-single-cordinate-control}
There are universal constants $A\geq1$, $C>0$, and
$M_0\in\bN$ such that, for every $M\geq M_0$,
$n\geq\ceil{AM^3}$, and $j\in\mathcal J_M$,
\begin{align*}
\E\big[(\widehat f(j)-\theta_j)^2\big]
\geq C\frac{M^3}{n}.
\end{align*}
\end{lemma}

\begin{proof}
Let $c>0$ be the constant in Lemma \ref{lem:monoLB-E1}. Choose $A\geq1$ such that $8/(e^{cA}-1)\leq 1/224$, and choose $M_0\geq16$ so that Lemmas
\ref{lem:monoLB-interior-flatness},
\ref{lem:monoLB-j-singleton}, and \ref{lem:monoLB-E1}
hold for every $M\geq M_0$, and $e^{-M_0/128}\leq1/2$.
Fix $M\geq M_0$, $n\geq\ceil{AM^3}$, and
$j\in\mathcal J_M$. Then by Lemma \ref{lem:monoLB-E1}, the event $E_{1,j}$ in (\ref{eq:event_E_j}) satisfies $\P(E_{1,j}^c)\leq\frac1{224}$.

Set
\begin{align*}
D := N_{j+1}-\frac{p_{j+1}}{p_j}N_j = \sum_{i=1}^nZ_i, \qquad Z_i = \bm{1}\{Y_i=j+1\} - \frac{p_{j+1}}{p_j}\bm{1}\{Y_i=j\}.
\end{align*}
The summands $Z_i$'s are independent and centered. By Lemma \ref{lem:monoLB-interior-flatness}, $0<p_{j+1}/p_j\leq1$ and $1/(2M)\leq p_j,p_{j+1}\leq1/M$. Thus each $Z_i$ is bounded in absolute value by one, and
\begin{align*}
\frac{n}{2M} \leq\E[D^2] = n\Big(p_{j+1}+\frac{p_{j+1}^2}{p_j}\Big) \leq\frac{2n}{M}.
\end{align*}
Moreover, expanding the fourth moment and using $\E[Z_i^4] \leq \E[Z_i^2]$, we have
\begin{align*}
\E[D^4] \leq\E[D^2]+3\big(\E[D^2]\big)^2 \leq\frac{2n}{M}+\frac{12n^2}{M^2} \leq\frac{14n^2}{M^2},
\end{align*}
where the last inequality uses $n\geq AM^3\geq M$. Consequently, by Cauchy--Schwarz, 
\begin{align*}
\E\big[D^2\bm{1}_{E_{1,j}}\big] =\E[D^2]-\E\big[D^2\bm{1}_{E_{1,j}^c}\big] \geq\E[D^2]-\sqrt{\E[D^4]\P(E_{1,j}^c)} \geq\frac{n}{2M}-\sqrt{\frac{14}{224}}\frac{n}{M} = \frac{n}{4M}.
\end{align*}

On $E_{1,j}$, $\{j\}$ is a singleton block by  Lemma \ref{lem:monoLB-j-singleton}, and applying
$\theta_j=(j+1)p_{j+1}/p_j$ yields
\begin{align*}
\widehat f(j)-\theta_j = (j+1)\Big(\frac{N_{j+1}}{N_j} -\frac{p_{j+1}}{p_j}\Big) = \frac{j+1}{N_j}D.
\end{align*}
Since $j+1\geq M/8$ and the definition of $E_{1,j}$ gives $0<N_j\leq2n/M$ on this event, it follows that
\begin{align*}
\E\big[(\widehat f(j)-\theta_j)^2\big] \geq\E\big[(\widehat f(j)-\theta_j)^2\bm{1}_{E_{1,j}}\big] \geq\frac{(M/8)^2}{(2n/M)^2} \E\big[D^2\bm{1}_{E_{1,j}}\big]\geq\frac{M^4}{256n^2}\frac{n}{4M} = \frac{M^3}{1024n},
\end{align*}
completing the proof.
\end{proof}

\subsection{Completing the proof}\label{subsec:monotone_conclusion}

\begin{proof}[Proof of Theorem \ref{thm:monotone-class-lower-bound}]
Choose $A,M_0$ as in Lemma \ref{lem:monoLB-single-cordinate-control}. For a fresh $Y\sim f_{U_M}$ independent of $Y^n$, (\ref{eq:EB_regret}) gives
\begin{align*}
\Reg(\widehat f;U_M) = \E\Big[\E\big[(\widehat f(Y)-\theta_Y)^2\mid Y^n\big]\Big] = \sum_{y\geq0}p_y\E\big[(\widehat f(y)-\theta_y)^2\big].
\end{align*}
Restricting the sum to
$j\in\mathcal J_M$ defined in (\ref{eq:def_JM}), and using Lemmas \ref{lem:monoLB-interior-flatness} and
\ref{lem:monoLB-single-cordinate-control}, we obtain
\begin{align}\label{eq:monoLB-oos-regret}
\Reg(\widehat f;U_M) \geq \sum_{j\in\mathcal J_M} p_j\E\big[(\widehat f(j)-\theta_j)^2\big] \geq C\frac{|\mathcal J_M|}{M}\frac{M^3}{n}.
\end{align}
Finally, we have $|\mathcal J_M| = \floor{M/4} - \ceil{M/8} + 1 \geq M/16$ for sufficiently large $M$, so substitution into (\ref{eq:monoLB-oos-regret}) proves the claimed lower bound.
\end{proof}

\section{Proof of Theorem \ref{thm:comp_light} (Compound light-tailed)}\label{section:comp_light_proof}

Throughout this section, we work under the assumptions of Theorem \ref{thm:comp_light}, and assume without loss of generality that $y_{\max}\geq f_{\max}$ and $y_{\max}$ is an integer. Replacing $y_{\max}$ by $\floor{y_{\max}\vee f_{\max}}+1$ changes the right side of \eqref{eq:comp-light-regret} by at most a universal factor. Since $\{Y\geq\floor{y_{\max}\vee f_{\max}}+1\}\subseteq\{Y>y_{\max}\}$, \eqref{eq:comp-light-conditions} holds with $Y\geq y_{\max}$ at the new cutoff. Consequently, $y_{\max}\geq f_{\max}\geq\theta_{\max}\geq1$. We also use the shorthand $\E$ to denote $\E_{\theta^n}$.

\subsection{EB regret under compound model}


For any function $g:\bN\times\R_+\to\R$, define
\begin{align}\label{eq:expectation_notation}
\E_n[g] :=\frac{1}{n}\sum_{i=1}^n g(Y_i,\theta_i), \qquad \E_{G_n}[g] := \frac{1}{n}\sum_{i=1}^n \E_{\theta_i}[g(Y,\theta_i)].
\end{align}
Here $\E_{G_n}$ denotes expectation under the joint distribution $\theta\sim G_n$ and $Y\mid\theta\sim\Poi(\theta)$. When $g$ depends only on $y$, these definitions agree with the usual empirical and $f_{G_n}$ mixture expectations.

Let $I(y):=\bm{1}\{y\leq y_{\max}\}$, and define
\begin{align}\label{eq:E_compound_event}
\cA := \big\{\pnorm{\widehat f}{\infty}\leq f_{\max}\big\},\qquad \cE := \cA\cap\Big\{\max_{i\in[n]}Y_i\leq y_{\max}\Big\}.
\end{align}
By the condition (\ref{eq:comp-light-conditions}) in Theorem \ref{thm:comp_light}, we have $\P(\cA^c)\leq \delta/(6n)$, and the union bound gives
\begin{align}\label{eq:comp-light-good-event}
\P(\cE^c) \leq \P(\cA^c) + \sum_{i=1}^n\P_{\theta_i}(Y_i>y_{\max}) = \P(\cA^c) + n\P_{G_n}(Y>y_{\max}) \leq (n+1)\frac{\delta}{6n}\leq\frac{\delta}{3}.
\end{align}

We first adapt the proof of Theorem~\ref{thm:eb_light} to independent observations with different distributions. For $0<t<1$, let
\begin{align*}
\Lambda_n(t):= \frac{y_{\max}^2\theta_{\max}+y_{\max}f_{\max}\log(1/t)}{n}.
\end{align*}

\begin{lemma}\label{lem:compound-1.1}
For any $0<t<1$, with probability at least $1-5t$,
\begin{align}\label{eq:comp-light-1.1}
\bm{1}_{\cE}\Big(\E_{G_n}\big[(\widehat f-\theta_{G_n})^2\big]\vee \E_n\big[(\widehat f-\theta_{G_n})^2\big]\Big)
\leq C\Lambda_n(t)
\end{align}
for some universal $C>0$.
\end{lemma}

\begin{proof}
We use $q$ as a shorthand for $\theta_{G_n}$. Since $q\in\cF$, the argument of Lemma \ref{lem:basic_light} (with $q$ in place of $\theta_{\bar G_\star}$) gives
\begin{align}\label{eq:comp-light-2.3-ineq}
\E_n(\widehat f-q)^2\leq2\E_nH_{\widehat f} + \eta_n,\qquad H_f(y) := q(y)\big(q(y) - f(y)\big) + y\big(f(y-1) - q(y-1)\big),
\end{align}
where the second term is understood as zero at $y=0$. For every fixed bounded $f$, Poisson integration by parts and the definition of $q$ imply
\begin{align*}
\E_{G_n}H_f
=\E_{G_n}\big[(q(Y)-\theta)(q(Y)-f(Y))\big]=0.
\end{align*}
Define as in (\ref{eq:def_W_hat}) (with $G_n$ replacing $\bar G_\star$ therein)
\begin{align*}
W(r):=\sup\Big\{(\E_n-\E_{G_n})H_f: \E_n(f-q)^2\leq r^2,\quad 0\leq f\leq f_{\max}\Big\},
\end{align*}
where the supremum is over all functions $f:\bN\to\R_+$ (ignoring the structural constraint $\cF$). The proof of Lemma \ref{lem:Wbound-implies-error-bound} applies verbatim with $(G_n, q)$ in place of $(\bar G_\star, \theta_{\bar G_\star})$: the map $r \mapsto W(r)/r$ is non-increasing, and on $\cE$ defined in (\ref{eq:E_compound_event}), every $r_0 > 0$ with $W(r_0) \leq r_0^2/2$ satisfies
\begin{align*}
\E_n(\widehat f-q)^2\leq r_0^2 + 2\eta_n.
\end{align*}

We next verify the empirical-process bounds used in Section \ref{section:eb_light_proof}. The average law of the observations $Y^n$ is the Poisson mixture $f_{G_n}$, and $G_n\in\cP([0,\theta_{\max}])$. Lemma \ref{lem:constraint_light} with $G=G_n$ therefore gives, with probability at least $1-t$,
\begin{align}\label{eq:comp-light-constraint}
\E_{G_n}\big[(f-q)^2I\big] \leq 2\E_n\big[(f-q)^2I\big] + C\frac{f_{\max}^2}{n}\Big(\theta_{\max} + \log(1/t)\Big)
\end{align}
simultaneously over the class $\{f: \bN \rightarrow \R_+: \pnorm{f}{\infty} \leq f_{\max}\}$. Decompose $H_f=H_{f,1}+H_{f,2}$ as in (\ref{eq:ep_decomposition_light}), where
\begin{align*}
H_{f,1}(y) := y\big(f(y-1)-q(y-1)\big),\qquad H_{f,2}(y) := q(y)\big(q(y)-f(y)\big).
\end{align*}
Define the two empirical processes $W_i(r), i=1,2$ as in (\ref{eq:W_decomp_light}), which we now bound following the proof of Propositions \ref{prop:W1_light} and \ref{prop:W2_light} (both Lemma \ref{lemma:cauchy-schwarz} and Theorem \ref{thm:talagrand} allow independent observations with different distributions). In particular, for the application of Theorem \ref{thm:talagrand}, we have the uniform envelope bound
\begin{align*}
\pnorm{H_{f,1}I}{\infty}\leq y_{\max}f_{\max}, \qquad \pnorm{H_{f,2}I}{\infty}\leq\theta_{\max}f_{\max},
\end{align*}
and the variance bound that, for $j=1,2$,
\begin{align*}
\frac1n\sum_{i=1}^n\Var_{\theta_i}\big(H_{f,j}(Y_i)I(Y_i)\big) \leq \E_{G_n}[H_{f,j}^2I],
\end{align*}
where for $\pnorm{f}{\infty} \leq f_{\max}$, the truncated second moments satisfy
\begin{align*}
\E_{G_n}[H_{f,1}^2I] &\leq y_{\max}\E_{G_n}\big[\theta(f(Y)-q(Y))^2I(Y+1)\big] \leq y_{\max}\theta_{\max}\E_{G_n}\big[(f-q)^2I\big],\\
\E_{G_n}[H_{f,2}^2I] &\leq\theta_{\max}^2\E_{G_n}\big[(f-q)^2I\big],
\end{align*}
using Poisson integration by parts and $I(y+1)\leq I(y)$ in the first bound. Finally, as in (\ref{eq:light_(II)_bound}), the tail assumption (\ref{eq:comp-light-conditions}) gives
\begin{align*}
&\sup_{0\leq f\leq f_{\max}} \E_{G_n}\big[(|H_{f,1}|+|H_{f,2}|)(1-I)\big]\\
&\quad\leq f_{\max}\E_{G_n}\big[Y\bm{1}_{Y>y_{\max}}\big]
+\theta_{\max}f_{\max}\P_{G_n}(Y>y_{\max})\\
&\quad\leq 2f_{\max}\theta_{\max}\P_{G_n}(Y\geq y_{\max})
\leq \frac{\delta f_{\max}\theta_{\max}}{3n}.
\end{align*}
Thus the bounds in Propositions~\ref{prop:W1_light} and~\ref{prop:W2_light} hold with the event $\cE$ in place of $\cE_1$ and the same $R$ as in (\ref{eq:def_R1}).

Combining the two propositions, applying Young's inequality, and using $1\leq\theta_{\max}\leq f_{\max}\leq y_{\max}$, we obtain, for each deterministic $r>0$,
\begin{align}\label{eq:comp-light-W-bound}
\bm{1}_{\cE} W(r)\leq\frac{r^2}{4}+C\Lambda_n(t)
\end{align}
with probability at least $1-4t$. Taking $r_t^2 = 4C\Lambda_n(t)$ in (\ref{eq:comp-light-W-bound}) gives $W(r_t)\leq r_t^2/2$ on $\cE$, and hence $\E_n(\widehat f-q)^2\leq r_t^2 + 2\eta_n$ by the argument of Lemma \ref{lem:Wbound-implies-error-bound}.

Intersecting the event of (\ref{eq:comp-light-W-bound}) at $r=r_t$ with that of (\ref{eq:comp-light-constraint}) gives an event of probability at least $1-5t$. On this event intersected with $\cE$, we have
\begin{align*}
\E_{G_n}\big[(\widehat f-q)^2\big]
&\leq 2\E_n\big[(\widehat f-q)^2\big]+C\frac{f_{\max}^2}{n}\big(\theta_{\max}+\log(1/t)\big)
+f_{\max}^2\P_{G_n}(Y>y_{\max})\\
&\leq C\Lambda_n(t),
\end{align*}
where the last step uses (\ref{eq:comp-light-conditions}) and $\eta_n=n^{-3}$. This proves (\ref{eq:comp-light-1.1}).
\end{proof}




\subsection{Fluctuation of compound loss}\label{subsec:flucutation_light}


The goal of this section is to bound the fluctuation of the compound loss, defined for any $f:\bN\to\R_+$ by
\begin{align}\label{eq:phi_def}
\phi_{f}(y,\theta) := \big(f(y)-\theta\big)^2 - \big(\theta_{G_n}(y)-\theta\big)^2.
\end{align}
We start with a fluctuation bound for its truncated version. For any $f:\bN\to\R_+$, let $\bar f:=f\land f_{\max}$ and
\begin{align}\label{eq:psi_process}
\psi_f(y,\theta) := \Big((\bar f(y)-\theta)^2 -(\theta_{G_n}(y)-\theta)^2\Big)I(y).
\end{align}

\begin{lemma}\label{lem:compound-cs}
For any $0<t<1$, with probability at least $1-t$,
\begin{align}\label{eq:comp-light-uniform-process}
(\E_n - \E_{G_n})\psi_f \leq \E_n\big[(\bar f - \theta_{G_n})^2 I\big] + C\frac{y_{\max}\theta_{\max}^2+\theta_{\max}f_{\max}\log(1/t)}{n}
\end{align}
simultaneously for all $f:\bN\to\R_+$, where $C>0$ is a universal constant.
\end{lemma}
\begin{proof}
Recall that $q=\theta_{G_n}$ as a shorthand and $\bar f=f\wedge f_{\max}$. For each $y\in\bN$, let $p_i(y) := \P_{\theta_i}(Y_i=y)$ and $p(y) := \frac{1}{n}\sum_{i=1}^np_i(y) = f_{G_n}(y)$. By the definition of $q$, we have
\begin{align}\label{eq:comp-light-posterior-identity}
q(y)p(y) = \frac1n\sum_{i=1}^n \theta_i p_i(y).
\end{align}
Define
\begin{align*}
D:=\{y\in\bN:y\leq y_{\max},\ p(y)>0\},
\end{align*}
so that $|D| \leq \floor{y_{\max}} + 1 \leq 2y_{\max}$. We also note that counts with $p(y)=0$ contribute nothing to the empirical or population quantities below.

Expanding the square in (\ref{eq:psi_process}), we have
\begin{align*}
\psi_f(y,\theta) = \Big(\big(\bar f(y)-q(y)\big)^2 + 2\big(q(y)-\theta\big)\big(\bar f(y)-q(y)\big)\Big)I(y).
\end{align*}
Since $q(Y)=\E_{G_n}[\theta\mid Y]$, the cross term has mean zero under $\E_{G_n}$ by first conditioning on $Y$, so that
\begin{align}\label{eq:psi_expectation}
\E_{G_n}[\psi_f] = \E_{G_n}\big[(\bar f-q)^2I\big].
\end{align}
Hence, with $N_{Y^n}(y)=\sum_{i=1}^n\bm{1}\{Y_i=y\}$,
\begin{align*}
(\E_n-\E_{G_n})\psi_f = \sum_{y\in D}\Big(\Big(\frac{N_{Y^n}(y)}{n}-p(y)\Big)\big(\bar f(y)-q(y)\big)^2 + 2B(y)\big(\bar f(y)-q(y)\big)\Big),
\end{align*}
where
\begin{align*}
B(y) := \frac1n\sum_{i=1}^n \big(q(y)-\theta_i\big)\bm{1}\{Y_i=y\}
\end{align*}
has mean zero by (\ref{eq:comp-light-posterior-identity}). Since $|\bar f(y)-q(y)|\leq f_{\max}$, for every $y\in D$,
\begin{align*}
2B(y)\big(\bar f(y)-q(y)\big)
\leq p(y)\big(\bar f(y)-q(y)\big)^2
+\sup_{|a|\leq f_{\max}}\big\{2B(y)a-p(y)a^2\big\}.
\end{align*}
Summing over $y\in D$, the terms $p(y)(\bar f(y)-q(y))^2$ cancel, and we obtain, simultaneously for all $f$,
\begin{align*}
(\E_n-\E_{G_n})\psi_f
&\leq \sum_{y\in D}\frac{N_{Y^n}(y)}{n}\big(\bar f(y)-q(y)\big)^2+U
=\E_n\big[(\bar f-q)^2I\big]+U,
\end{align*}
where the nonnegative random variable
\begin{align*}
U:=\sum_{y\in D}\sup_{|a|\leq f_{\max}}\big\{2B(y)a-p(y)a^2\big\}
=\sup_{|a_y|\leq f_{\max}}\sum_{y\in D}\big(2B(y)a_y-p(y)a_y^2\big)
\end{align*}
does not depend on $f$.

It remains to bound $U$ with high probability. For $r>0$, let
\begin{align*}
Z(r):=\sup\Big\{\sum_{y\in D}B(y)a_y:\ |a_y|\leq f_{\max},\ \sum_{y\in D}p(y)a_y^2\leq r^2\Big\}.
\end{align*}
Dropping the constraint $|a|\leq f_{\max}$ in each summand of $U$ gives $U_\infty:=\sum_{y\in D}B(y)^2/p(y)$. By Cauchy--Schwarz,
\begin{align*}
Z(r)\leq r\sqrt{U_\infty}.
\end{align*}
By independence of the $Y_i$ and $0\leq q,\theta_i\leq\theta_{\max}$, we have
\begin{align*}
\E[B(y)^2] &= \frac{1}{n^2}\sum_{i=1}^n (q(y)-\theta_i)^2p_i(y)\big(1-p_i(y)\big) \leq\frac{\theta_{\max}^2p(y)}n,
\end{align*}
which implies that
\begin{align}\label{eq:comp-light-count-moments}
\E U\leq \E U_\infty=\sum_{y\in D}\frac{\E[B(y)^2]}{p(y)}
\leq\frac{\theta_{\max}^2|D|}n \leq\frac{2y_{\max}\theta_{\max}^2}n,
\end{align}
and hence $\E[Z(r)]\leq r\theta_{\max}\sqrt{2y_{\max}/n}$.

To apply Theorem \ref{thm:talagrand}, extend $a_y$ by zero outside $D$. Then $\sum_{y\in D}B(y)a_y$ is the average of the independent variables $(q(Y_i)-\theta_i)a_{Y_i}$, whose means sum to zero. Their absolute values are bounded by $\theta_{\max}f_{\max}$, and
\begin{align*}
\frac1n\sum_{i=1}^n\Var_{\theta_i}\big((q(Y_i)-\theta_i)a_{Y_i}\big)
\leq\theta_{\max}^2\sum_{y\in D}p(y)a_y^2\leq\theta_{\max}^2r^2.
\end{align*}
Since $D$ is finite, the supremum may be taken over a countable dense subset. Thus, for each fixed $r>0$, with probability at least $1-t$,
\begin{align*}
2Z(r)\leq C\bigg(r\theta_{\max}\sqrt{\frac{y_{\max}+\log(1/t)}{n}}
+\frac{\theta_{\max}f_{\max}\log(1/t)}{n}\bigg).
\end{align*}
Taking $r^2=C_0(y_{\max}\theta_{\max}^2+\theta_{\max}f_{\max}\log(1/t))/n$ for a sufficiently large universal $C_0$ gives $2Z(r)\leq r^2$. 

On this event, for every $a$ with $|a_y|\leq f_{\max}$, writing $s^2=\sum_{y\in D}p(y)a_y^2$, we have
\begin{align*}
2\sum_{y\in D}B(y)a_y\leq 2(1\vee(s/r))Z(r)\leq r^2\vee(rs)\leq r^2+s^2,
\end{align*}
where the first inequality follows by scaling $a$ by $r/s$ when $s>r$. Subtracting $s^2$ and taking the supremum over $|a_y|\leq f_{\max}$ gives, with probability at least $1-t$,
\begin{align*}
U\leq r^2=C_0\frac{y_{\max}\theta_{\max}^2+\theta_{\max}f_{\max}\log(1/t)}{n}.
\end{align*}
This proves (\ref{eq:comp-light-uniform-process}).
\end{proof}

We now apply this result to bound the fluctuation of the original compound loss (\ref{eq:phi_def}).

\begin{lemma}\label{lem:comp-light-transfer}
For any $0<t<1$, with probability at least $1-t$,
\begin{align}\label{eq:comp-light-transfer-bound}
\bm{1}_{\cE}(\E_n-\E_{G_n})\phi_{\widehat f}
\leq \bm{1}_{\cE}\E_n\big[(\widehat f-\theta_{G_n})^2\big]
+ C\frac{y_{\max}\theta_{\max}^2+\theta_{\max}f_{\max}\log(1/t)}{n}
\end{align}
for some universal $C>0$.
\end{lemma}
\begin{proof}
Throughout the proof, we use $q$ as a shorthand for $\theta_{G_n}$. For every fixed $f$ with finite second moment, we have
\begin{align}\label{eq:comp-light-diff-of-squares}
\E_{G_n}[\phi_f] =\E_{G_n}\big[(f(Y)-q(Y))^2\big]
+2\E_{G_n}\big[(f(Y)-q(Y))(q(Y)-\theta)\big] = \E_{G_n}\big[(f-q)^2\big],
\end{align}
where the cross term is 0 by first conditioning on $Y$. On the event $\cE$ of (\ref{eq:E_compound_event}), we have $\widehat f \wedge f_{\max} = \widehat f$ and $\max_{i\in[n]}Y_i\leq y_{\max}$, hence $\E_n\phi_{\widehat f}=\E_n\psi_{\widehat f}$ and $\E_n[(\widehat f-q)^2I]=\E_n[(\widehat f-q)^2]$. Applying (\ref{eq:comp-light-diff-of-squares}), (\ref{eq:psi_expectation}) and Lemma \ref{lem:compound-cs}, we obtain on the intersection of $\cE$ with the event of (\ref{eq:comp-light-uniform-process}) that
\begin{align*}
(\E_n-\E_{G_n})\phi_{\widehat f} &= (\E_n - \E_{G_n})\psi_{\widehat f}
+ \E_{G_n}\big[(\widehat f - q)^2 I\big] - \E_{G_n}\big[(\widehat f-q)^2\big]\\
&\leq (\E_n - \E_{G_n})\psi_{\widehat f}
\leq \E_n\big[(\widehat f-q)^2\big]+C\frac{y_{\max}\theta_{\max}^2+\theta_{\max}f_{\max}\log(1/t)}{n}.
\end{align*}
This proves (\ref{eq:comp-light-transfer-bound}).
\end{proof}

\subsection{Completing the proof}

\begin{proof}[Proof of Theorem \ref{thm:comp_light}]
We use $q=\theta_{G_n}$ as a shorthand. With $\phi_f$ defined in (\ref{eq:phi_def}), we have by (\ref{eq:comp-light-diff-of-squares})
\begin{align*}
\frac{1}{n}\Big(\bigpnorm{\widehat\theta^n-\theta^n}{}^2-\bigpnorm{\widehat\theta^{S,n}-\theta^n}{}^2\Big)
&=\E_n\phi_{\widehat f}\\
&=(\E_n-\E_{G_n})\phi_{\widehat f}+\E_{G_n}\big[(\widehat f-q)^2\big].
\end{align*}
Set $t=\delta/10$. On $\cE$ intersected with the events of Lemmas \ref{lem:compound-1.1} and \ref{lem:comp-light-transfer}, we obtain
\begin{align*}
\E_n\phi_{\widehat f}
&\leq \E_n\big[(\widehat f-q)^2\big]+\E_{G_n}\big[(\widehat f-q)^2\big]+C\frac{y_{\max}\theta_{\max}^2+\theta_{\max}f_{\max}\log(1/t)}{n}\\
&\leq C\Lambda_n(t)
\leq C'\frac{y_{\max}^2\theta_{\max}+y_{\max}f_{\max}\log(1/\delta)}{n},
\end{align*}
where we used $1\leq\theta_{\max}\leq f_{\max}\leq y_{\max}$. By (\ref{eq:comp-light-good-event}) and a union bound, the total failure probability is at most $6t+\delta/3\leq\delta$, as desired.
\end{proof}

\section{Proof of Theorem \ref{thm:comp_finite_moment} (Compound heavy-tailed)}\label{section:comp_heavy_proof}

\subsection{EB regret under compound model}


Throughout this section, assume that $n\geq2$ and $0<\rho\leq e^{-2}$. Let $\cF=\cF^{\Bayes,\rho}$ and let $\widehat f=\widehat f^{\Bayes,\rho}$ be the approximate SURE minimizer satisfying (\ref{eq:sure_heavy_tail}). Accordingly, $\widehat\theta^n$ denotes the compound estimator $\widehat\theta^{\Bayes,\rho,n}$ in (\ref{eq:compound_def_ht}). We use the notation $\E_n$ and $\E_{G_n}$ introduced in (\ref{eq:expectation_notation}). For any deterministic $\log(1/\rho)\leq M<\infty$, let
\begin{align}\label{eq:comp-heavy-parameters}
A:=\ceil{C_A M},
\qquad L:=\log(nA/\rho),
\end{align}
where $C_A$ is a sufficiently large universal constant, and define
\begin{align}\label{eq:comp-heavy-remainder}
\mathcal R_M
:=\frac{A^{3/2}L^{11/2}}{n}
+L^2\E_{G_n}[\theta\bm{1}_{\theta>M}]
+\rho^2(A+L^3)^3.
\end{align}

We first record a corollary of Lemma \ref{lem:comparison} in the current compound setup. 

\begin{lemma}\label{lem:comp_heavy_lemma1}
There exists some universal $C > 0$ such that, for every deterministic $q\in\cF$, 
\begin{align}\label{eq:comp-heavy-comparison}
\E\Big[\E_{G_n}\big[(\widehat f-\theta_{G_n})^2+(\widehat f-q)^2\big]\Big] \leq C\E_{G_n}\big[(q-\theta_{G_n})^2\big] + C\mathcal R_M.
\end{align}

\end{lemma}
\begin{proof}
Since $\frac{1}{n}\sum_{i=1}^n\P_{\theta_i}(Y_i=y)=f_{G_n}(y)$, Lemma \ref{lem:comparison} applies with $G_\star=G_n$. It remains to bound the remainder $R$ in (\ref{eq:heavy_remainders}). Since $A\geq4M$ by the definition in (\ref{eq:comp-heavy-parameters}), Lemma \ref{lem:heavy_approximation} gives
\begin{align*}
\E_{G_n}\big[(Y+1)\bm{1}_{Y>A}\big]
\leq C\E_{G_n}[\theta\bm{1}_{\theta>M}]+C(A+1)e^{-cA}.
\end{align*}
Since $A\geq C_A M\geq C_A\log(1/\rho)$, taking $C_A$ sufficiently large ensures that $e^{-cA}\leq\rho^2$. Therefore, we have
\begin{align*}
R \leq C\bigg(\frac{A^{3/2}L^{11/2}}{n} + L^2\E_{G_n}[\theta\bm{1}_{\theta>M}] + \rho^2L^2(A+1) + \rho^2(A+L^3)^3\bigg) \leq C\mathcal R_M,
\end{align*}
as desired.
\end{proof}

\subsection{Fluctuation of compound loss}

Fix a deterministic $q\in\cF$. Analogous to (\ref{eq:phi_def}), define the compound loss relative to $q$ by
\begin{align}\label{eq:comp-heavy-phi-def}
\phi_f(y,\theta):=(f(y)-\theta)^2-(q(y)-\theta)^2,
\qquad f\in\cF.
\end{align}

As in Section \ref{subsec:flucutation_light}, we start with a fluctuation bound for a truncated version of this loss. For a sufficiently large universal constant $D$, let
\begin{align}
T := \Big\{(y,\theta)\in\bN\times\R_+: \theta\leq M,\ y\leq A,\ |y-\theta|\leq a(\theta)\Big\},\qquad a(\theta) := D\big(\sqrt{(\theta+1)L}+L\big).
\end{align}
Define the truncated loss $\psi_f: \bN \times \R_+ \rightarrow \R$ as
\begin{align}\label{eq:comp-heavy-truncation}
\psi_f(y,\theta) := \phi_f(y,\theta)\bm{1}_T(y,\theta).
\end{align}

\begin{lemma}\label{lem:comp-heavy-uniform-process}
There exists a nonnegative random variable $U$, not depending on $f$, such that almost surely,
\begin{align}\label{eq:comp-heavy-uniform-process}
\big|(\E_n-\E_{G_n})\psi_f\big|
\leq\frac12\E_{G_n}\big[(f-q)^2\bm{1}_T\big]+U,
\qquad\text{for all }f\in\cF,
\end{align}
and $\E[U]\leq CA^{3/2}L^{9/2}/n$ for some universal $C>0$.
\end{lemma}
\begin{proof}
By the difference of squares,
\begin{align}\label{eq:comp-heavy-phi-alt}
\phi_f(y,\theta)
=\big(f(y)-q(y)\big)\big(f(y)+q(y)-2\theta\big).
\end{align}
Applying Lemma \ref{lem:diff_ineq} with $\log(1/\rho)\leq L$, it holds for $(y,\theta) \in T$ that
\begin{align}\label{eq:comp-heavy-bayes-diff}
|f(y)-q(y)| \leq C\sqrt A L, \qquad  |f(y)+q(y)-2\theta| \leq C\sqrt A L,
\end{align}
where for the second bound, we add and subtract $2(y+1)$ and use $|y-\theta|\leq a(\theta)\leq C\sqrt A L$. Consequently,
\begin{align}\label{eq:comp-heavy-loss-envelope}
\sup_{f\in\cF}\sup_{y,\theta}|\psi_f(y,\theta)|\leq CAL^2,
\end{align}
and independence gives the variance bound
\begin{align}\label{eq:comp-heavy-variance}
\frac1n\sum_{i=1}^n\Var_{\theta_i}\big(\psi_f(Y_i,\theta_i)\big)
\leq\E_{G_n}[\psi_f^2]
\leq CAL^2\E_{G_n}\big[(f-q)^2\bm{1}_T\big].
\end{align}

Let $\eps=e^{-10L}$. Applying Lemma \ref{lem:reg_rho_entropy} at radius $\eps/2$ and choosing a member of $\cF$ in each covering ball gives a proper $\eps$-net $\{f_1,\ldots,f_J\}$ of $\cF$ under $\pnorm{\cdot}{\infty,A}$, with
\begin{align}\label{eq:comp-heavy-net-size}
\log(2J) \leq C\sqrt A\Big(\log\frac{CA}{\rho\eps}\Big)^{5/2} \leq C\sqrt A L^{5/2}.
\end{align}
By Bernstein's inequality with the bounds (\ref{eq:comp-heavy-loss-envelope}), (\ref{eq:comp-heavy-variance}), and a further union bound, for every $t\geq0$, with probability at least $1-e^{-t}$, it holds simultaneously for all $j\in[J]$ that
\begin{align*}
\big|(\E_n-\E_{G_n})\psi_{f_j}\big| &\leq C\sqrt{\frac{AL^2\big(\log(2J)+t\big)}{n} \E_{G_n}\big[(f_j-q)^2\bm{1}_T\big]} + \frac{CAL^2}{n}\big(\log(2J)+t\big)\\
&\leq\frac12\E_{G_n}\big[(f_j-q)^2\bm{1}_T\big] + \frac{CAL^2}{n}\big(\log(2J)+t\big),
\end{align*}
where the second inequality uses Young's inequality. Define
\begin{align*}
U_0:=\max_{j\in[J]}\Big(\big|(\E_n-\E_{G_n})\psi_{f_j}\big| - \frac{1}{2}\E_{G_n}\big[(f_j-q)^2\bm{1}_T\big]\Big)_+,
\end{align*}
which does not depend on $f$. Integrating the preceding tail bound gives
\begin{align}\label{eq:comp-heavy-net-remainder}
\E[U_0]
\leq\frac{CAL^2}{n}\big(\log(2J)+1\big)
\leq C\frac{A^{3/2}L^{9/2}}{n}.
\end{align}

We next extend the bound from the net to the entire class. For any $f\in\cF$, choose $f_j$ such that $\pnorm{f-f_j}{\infty,A}\leq\eps$. By (\ref{eq:comp-heavy-bayes-diff}),
\begin{align*}
\sup_{y,\theta}|\psi_f(y,\theta)-\psi_{f_j}(y,\theta)| &\leq C\sqrt A L\eps,\\
\Big|\E_{G_n}\big[(f-q)^2\bm{1}_T\big] - \E_{G_n}\big[(f_j-q)^2\bm{1}_T\big]\Big| &\leq C\sqrt A L\eps.
\end{align*}
It follows that, simultaneously for all $f\in\cF$,
\begin{align*}
\big|(\E_n-\E_{G_n})\psi_f\big| \leq\big|(\E_n-\E_{G_n})\psi_{f_j}\big|+C\sqrt A L\eps \leq \frac{1}{2}\E_{G_n}\big[(f-q)^2\bm{1}_T\big] + U_0 + C\sqrt A L\eps.
\end{align*}
Taking $U:=U_0+C\sqrt A L\eps$, and using (\ref{eq:comp-heavy-net-remainder}) and $\eps=e^{-10L}$, we obtain
\begin{align*}
\E[U]\leq C\frac{A^{3/2}L^{9/2}}{n}+C\sqrt A L\eps \leq C\frac{A^{3/2}L^{9/2}}{n},
\end{align*}
which completes the proof.
\end{proof}

We now apply this result to bound the fluctuation of the original compound loss (\ref{eq:comp-heavy-phi-def}).

\begin{lemma}\label{lem:comp-heavy-transfer-2}
For every deterministic $q\in\cF$, we have
\begin{align}\label{eq:comp-heavy-transfer-bound}
\E\big[(\E_n-\E_{G_n})\phi_{\widehat f}\big] \leq\frac12\E\Big[\E_{G_n}\big[(\widehat f-q)^2\big]\Big] + C\mathcal R_M.
\end{align}
\end{lemma}
\begin{proof}
Let $Q(y,\theta):=\sup_{f\in\cF}|\phi_f(y,\theta)|$. By  (\ref{eq:comp-heavy-phi-alt}) and Lemma \ref{lem:diff_ineq},
\begin{align}\label{eq:comp-heavy-q-bound}
Q(y,\theta)
\leq C\big((y+1)L^2+L\sqrt{y+1}\,|y-\theta|\big).
\end{align}
Using the Poisson moment identities
\begin{align*}
\E_\theta[(Y+1)^2]=\theta^2+3\theta+1,
\qquad
\E_\theta[(Y+1)(Y-\theta)^2]=\theta^2+2\theta,
\end{align*}
we obtain
\begin{align}\label{eq:heavy_comp_tail_expect_q_bdd}
\E_\theta[Q(Y,\theta)^2]\leq CL^4(\theta+1)^2,
\qquad
\E_\theta[Q(Y,\theta)]\leq CL^2(\theta+1).
\end{align}
Thus the coordinates with $\theta_i>M\geq1$ contribute at most
\begin{align*}
\frac1n\sum_{i:\theta_i>M}\E_{\theta_i}[Q(Y_i,\theta_i)]
\leq CL^2\E_{G_n}[\theta\bm{1}_{\theta>M}].
\end{align*}
For $\theta\leq M$, Poisson Chernoff bounds and $A\geq4M$ give
\begin{align*}
\P_\theta(Y>A)\leq e^{-cA},
\qquad
\P_\theta\big(|Y-\theta|>a(\theta)\big)\leq2e^{-cDL}.
\end{align*}
Together with Cauchy--Schwarz and (\ref{eq:heavy_comp_tail_expect_q_bdd}), these imply
\begin{align}\label{eq:comp-heavy-bad-tail}
\E_\theta\big[Q(Y,\theta)\bm{1}_{T^c}(Y,\theta)\big] \leq CL^2(M+1)\big(e^{-cA}+e^{-cDL}\big) \leq C\rho^2(A+L^3)^3+Cn^{-20},
\end{align}
for large enough universal constants $C_A$ and $D$. Averaging over the two groups of coordinates, we have
\begin{align}\label{eq:comp-heavy-tail-expectation}
\E_{G_n}[Q\bm{1}_{T^c}] = \frac{1}{n}\sum_{i:\theta_i > M} \E_{\theta_i}[Q(Y_i,\theta_i)] + \frac{1}{n}\sum_{i:\theta_i\leq M} \E_{\theta_i}[Q(Y_i,\theta_i)\bm{1}_{T^c}]  \leq C\mathcal R_M.
\end{align}

For every realization of $\widehat f$, we have
\begin{align*}
\big|(\E_n-\E_{G_n})(\phi_{\widehat f}-\psi_{\widehat f})\big|
\leq(\E_n+\E_{G_n})[Q\bm{1}_{T^c}].
\end{align*}
Since $Q$ and $T$ are deterministic, taking expectations gives
\begin{align*}
\E\big[\big|(\E_n-\E_{G_n})(\phi_{\widehat f}-\psi_{\widehat f})\big|\big]
\leq2\E_{G_n}[Q\bm{1}_{T^c}]
\leq C\mathcal R_M.
\end{align*}
On the other hand, evaluating Lemma \ref{lem:comp-heavy-uniform-process} at $\widehat f$ gives
\begin{align*}
\E\big[\big|(\E_n-\E_{G_n})\psi_{\widehat f}\big|\big] \leq \frac{1}{2}\E\Big[\E_{G_n}\big[(\widehat f-q)^2\bm{1}_T\big]\Big] + C\frac{A^{3/2}L^{9/2}}{n} \leq \frac{1}{2}\E\Big[\E_{G_n}\big[(\widehat f-q)^2\big]\Big] + C\frac{A^{3/2}L^{9/2}}{n}.
\end{align*}
Combining the two bounds proves (\ref{eq:comp-heavy-transfer-bound}).
\end{proof}

\subsection{Completing the proof}

We first combine the prediction and fluctuation bounds for a general truncation level $M$.

\begin{lemma}\label{lem:comp-regret-plug-in}
For every $\log(1/\rho)\leq M<\infty$, with $A,L$ defined in (\ref{eq:comp-heavy-parameters}),
\begin{align}\label{eq:comp-heavy-shared-oracle}
\TotReg(\widehat\theta^{n};\theta^n) \leq C\Big(\frac{A^{3/2}L^{11/2}}{n} + L^2\E_{G_n}[\theta\bm{1}_{\theta>M}] + \rho A^2 + \rho^2(A+L^3)^3\Big).
\end{align}
\end{lemma}
\begin{proof}
Take $q=\theta_{G_n}(\cdot;\rho)\in\cF$. With $\phi_f$ defined in \eqref{eq:comp-heavy-phi-def}, conditioning on $Y$ gives, for every fixed $f\in\cF$,
\begin{align*}
\E_{G_n}[\phi_f] = \E_{G_n}\big[(f-\theta_{G_n})^2\big] - \E_{G_n}\big[(q-\theta_{G_n})^2\big].
\end{align*}
Consequently, the compound regret decomposes as
\begin{align}\label{eq:TotReg-Decomp}
\TotReg(\widehat\theta^{n};\theta^n) &= \E\big[\E_n\phi_{\widehat f}\big] + \E_{G_n}\big[(q-\theta_{G_n})^2\big]\notag\\
&=\E\Big[\E_{G_n}\big[(\widehat f-\theta_{G_n})^2\big]\Big] + \E\big[(\E_n-\E_{G_n})\phi_{\widehat f}\big].
\end{align}
Applying Lemmas \ref{lem:comp_heavy_lemma1} and \ref{lem:comp-heavy-transfer-2}, we obtain
\begin{align*}
\TotReg(\widehat\theta^{n};\theta^n) \leq C\E_{G_n}\big[(q-\theta_{G_n})^2\big] + C\mathcal R_M.
\end{align*}
Finally, by Lemma~\ref{lem:heavy_approximation} and the choice of $A$ in \eqref{eq:comp-heavy-parameters},
\begin{align*}
\E_{G_n}\big[(q-\theta_{G_n})^2\big]
&\leq 4\rho A^2+3\E_{G_n}\big[(Y+1)\bm{1}_{Y>A}\big]\\
&\leq C\rho A^2+C\E_{G_n}[\theta\bm{1}_{\theta>M}].
\end{align*}
Substituting this bound and the expression for $\mathcal R_M$ in \eqref{eq:comp-heavy-remainder} completes the proof.
\end{proof}

\begin{proof}[Proof of Theorem \ref{thm:comp_finite_moment}]
Fix $\theta^n\in\Theta_p^n(M_p)$ and let
$\rho=n^{-B}$, where $B>0$ is a sufficiently large
universal constant.

We first consider the case $M_p\geq n^{2p}$. By Lemma \ref{lem:diff_ineq}, almost surely we have $|\widehat f(y)-y|\leq C\sqrt{y+1}\log(1/\rho)$ uniformly over $y\in\bN$. Hence
\begin{align*}
\TotReg(\widehat\theta^n;\theta^n) &\leq\frac1n\sum_{i=1}^n \E\big[(\widehat f(Y_i)-\theta_i)^2\big] \leq C\log^2(1/\rho)\big(m_1(G_n)+1\big)\\
&\leq C\big(M_p^{1/p}+1\big)\log^2 n \leq Cn^{-2(p-1)/(2p+1)}M_p^{3/(2p+1)}\log^2 n,
\end{align*}
where the last inequality uses
\begin{align*}
\frac{n^{-2(p-1)/(2p+1)}M_p^{3/(2p+1)}}{M_p^{1/p}} = \Big(\frac{M_p}{n^{2p}}\Big)^{(p-1)/(p(2p+1))} \geq 1.
\end{align*}

It therefore suffices to assume $M_p<n^{2p}$. Choose
\begin{align}\label{eq:comp-heavy-M-choice}
M :=\max\Big\{C_0\log n, (nM_p)^{2/(2p+1)}\Big\},
\end{align}
where $C_0\geq B$ so that $M\geq B\log n=\log(1/\rho)$, and let $A,L$ be as in \eqref{eq:comp-heavy-parameters}. Since $(nM_p)^{2/(2p+1)}<n^2$, we have
\begin{align*}
M\leq Cn^2,\qquad A\leq CM,\qquad L\leq C\log n.
\end{align*}
In particular, $A+L^3\leq Cn^2$, so for sufficiently large $B$,
\begin{align*}
\rho A^2+\rho^2(A+L^3)^3 \leq C\big(n^{4-B}+n^{6-2B}\big)\leq C/n.
\end{align*}
Moreover,
\begin{align*}
\E_{G_n}[\theta\bm{1}_{\theta>M}] = \frac1n\sum_{i:\theta_i>M}\theta_i \leq M_pM^{1-p} \leq\frac{M^{3/2}}n,
\end{align*}
where the last inequality follows from
$M^{p+1/2}\geq nM_p$. Substituting these estimates into
(\ref{eq:comp-heavy-shared-oracle}) gives
\begin{align*}
\TotReg(\widehat\theta^n;\theta^n) &\leq C\frac{M^{3/2}}{n}\log^{11/2} n\\
&\leq C\Big(n^{-2(p-1)/(2p+1)}M_p^{3/(2p+1)} + \frac{\log^{3/2} n}{n}\Big)\log^{11/2} n\\
&\leq C\Big(n^{-2(p-1)/(2p+1)}M_p^{3/(2p+1)} + \frac{1}{n}\Big)\log^7 n,
\end{align*}
where the second inequality follows from \eqref{eq:comp-heavy-M-choice} and the last uses $\log n\geq1$. Taking the supremum over $\theta^n\in\Theta_p^n(M_p)$ completes the proof.
\end{proof}

\appendix 

\section{Auxiliary results}\label{sec:auxiliary}

Let $X_1,\ldots,X_n$ be independent observations with respective laws $P_1,\ldots,P_n$ on a common measurable space, and write
\begin{align*}
\bar P:=\frac1n\sum_{i=1}^nP_i, \qquad \E_n [h]:= \frac{1}{n}\sum_{i=1}^nh(X_i), \qquad \E_{\bar P}[h] := \frac{1}{n}\sum_{i=1}^n\E[h(X_i)], \qquad \pnorm{h}{2,\bar P}^2 := \E_{\bar P}[h^2].
\end{align*}
For a class $\cF$ of measurable real-valued
functions and $\delta>0$,
define its localized population Rademacher complexity by \footnote{We assume that all function classes appearing below, including their localized subclasses, are pointwise measurable, so that the relevant empirical-process suprema are measurable. In particular, this condition holds for the classes of functions on $\bN$ considered in this paper, since $\bN$ is countable.}
\begin{align}\label{eq:pop_rad_complexity}
\bar R_n(\delta,\mathcal{F}) := \E\Big[ \sup_{f\in\cF:\pnorm{f}{2,\bar P}\leq\delta}\Big|\frac1n\sum_{i=1}^n\eps_i f(X_i)\Big|\Big],
\end{align}
where $\{\eps_i\}_{i=1}^n$ are i.i.d. Rademacher variables independent of $\{X_i\}_{i=1}^n$, and the expectation is taken over both collections. 

We use the following one-sided form of Talagrand's concentration inequality for independent observations, which follows from \cite[Theorem 1.1]{klein2005concentration}.

\begin{thm}\label{thm:talagrand}
Let $\cF$ be a nonempty countable class of measurable functions satisfying $\sup_{f\in\cF}\pnorm{f}{\infty}\leq b$ for some $b>0$, and let $X_1,\ldots,X_n$ be independent. Define
\begin{align*}
Z := \sup_{f\in\cF} \sum_{i=1}^n\big(f(X_i)-\E[f(X_i)]\big).
\end{align*}
There exists a universal constant $C>0$ such that, for every $t>0$, with $\sigma^2 :=
\sup_{f\in\cF}\sum_{i=1}^n\Var(f(X_i))$,
\begin{align}\label{eq:Talagrand-Inequality}
\P\Big(Z>2\E[Z]+C(\sigma\sqrt t+bt)\Big)\leq e^{-t}.
\end{align}
\end{thm}

\begin{proof}
Apply \cite[Theorem 1.1(c)]{klein2005concentration} to the centered
functions $(f-\E_{P_i}f)/(2b)$. After rescaling, it yields
\begin{align*}
\P\Big(
Z>\E[Z]+\sqrt{2(\sigma^2+4b\E[Z])t}+6bt
\Big)
\leq e^{-t}.
\end{align*}
Since
$\sqrt{8b\E[Z]t}\leq\E[Z]+2bt$,
this implies (\ref{eq:Talagrand-Inequality}).
\end{proof}



Recall the class $\cF^{\Bayes,\rho}=\big\{\theta_G(\cdot;\rho):G\in\cP(\R_+)\big\}$ of $\rho$-regularized Bayes rules. For $A\geq0$ and $g:\bN\to\R$, define the truncated supremum seminorm by
\begin{align*}
\pnorm{g}{\infty,A} := \max_{y\in\bN\cap[0,A]}|g(y)|.
\end{align*}
For $\eta>0$, let $\N(\eta,\cF^{\Bayes,\rho},\pnorm{\cdot}{\infty,A})$ denote the covering number at radius $\eta$ in this seminorm. The following lemma extends \cite[Lemma 29]{shen2022empirical} to the regularization in \eqref{eq:reg_bayes_rule} and removes the lower bound on the truncation level imposed therein.
\begin{lemma}\label{lem:reg_rho_entropy}
There exists a universal constant $C>0$ such that, for all $A\geq1$, $0<\rho\leq e^{-1}$, and $0<\eta<10^{-3}$,
\begin{align*}
\log\N\big(\eta,\cF^{\Bayes,\rho},\pnorm{\cdot}{\infty,A}\big) \leq C\sqrt A\left(\log\frac{A}{\rho\eta}\right)^{5/2}.
\end{align*}
The covering centers can be chosen in $\cF^{\Bayes,\rho}$.
\end{lemma}
\begin{proof}
The result follows by a minor modification of
\cite[Lemma 29]{shen2022empirical}. The lower bound on $A$ in the cited lemma can be removed by applying Taylor expansion to the Poisson pmf in the square-root mean parameter within the proof of \cite[Lemma 9]{shen2022empirical} (as opposed to in the original mean parameter).
\end{proof}

\section{Background on Poisson--Charlier polynomials}
\label{sec:poisson_charlier}

For $\theta>0$ and $k\in\bN$, define the normalized
Poisson--Charlier polynomial by
\begin{align*}
C_k^\theta(y) = \frac{\theta^{k/2}}{\sqrt{k!}} \frac{\nabla^k\Poi(y;\theta)}{\Poi(y;\theta)}, \qquad y\in\bN,
\end{align*}
where $\nabla f(y)=f(y)-f(y-1)$ and $\Poi(y;\theta)=0$ for $y<0$. Then $C_0^\theta\equiv1$, and $C_k^\theta$ is a polynomial of degree $k$. The family $\{C_k^\theta\}_{k\geq0}$ is an orthonormal basis of $L^2(\Poi(\theta))$; in particular,
\begin{align}\label{eq:orthonormality}
\E_{Y\sim\Poi(\theta)} [C_k^\theta(Y)C_\ell^\theta(Y)] = \bm{1}_{\{k=\ell\}}.
\end{align}
Writing $\Delta f(y)=f(y+1)-f(y)$ for the forward difference, we also have
\begin{align}\label{eq:charlier-forward}
\Delta^j C_k^\theta(y) = (-1)^j\sqrt{\frac{(k)_j}{\theta^j}}C_{k-j}^\theta(y), \qquad 0\leq j\leq k,
\end{align}
where $(k)_j=k(k-1)\cdots(k-j+1)$ and $(k)_0=1$.

The following lemma gives a reverse Poincar\'e inequality for polynomials, with a remainder for general square-integrable functions.

\begin{lemma}\label{lemma:reverse-Poincare}
Let $\theta>0$, $Y\sim\Poi(\theta)$, and $f\in L^2(\Poi(\theta))$ have the expansion
\begin{align*}
f = \sum_{k\geq0}a_kC_k^\theta, \qquad a_k=\E[f(Y)C_k^\theta(Y)].
\end{align*}
Then, for every integer $D\geq0$,
\begin{align*}
\E[Y(f(Y)-f(Y-1))^2] \leq D\Var(f(Y))+\sum_{k>D}ka_k^2,
\end{align*}
where the integrand on the left is understood as zero when $Y=0$. 
\end{lemma}
\begin{proof}
For $K\geq0$, let $f_K=\sum_{k=0}^Ka_kC_k^\theta$.
The Poisson identity $\E[Yh(Y-1)]=\theta\E[h(Y)]$, together with (\ref{eq:charlier-forward}) and (\ref{eq:orthonormality}), gives
\begin{align*}
\E[Y(f_K(Y)-f_K(Y-1))^2] = \theta\E[(\Delta f_K(Y))^2] = \theta\E\Big[\Big(-\sum_{k=1}^Ka_k\sqrt{\frac{k}{\theta}}C_{k-1}^\theta(Y)\Big)^2\Big] = \sum_{k=1}^Kka_k^2.
\end{align*}
Since $f_K\to f$ in $L^2(\Poi(\theta))$ and the Poisson mass is positive at every $y\in\bN$, we also have $f_K(y)\to f(y)$ for every such $y$. Fatou's lemma therefore yields
\begin{align*}
\E[Y(f(Y)-f(Y-1))^2] \leq \sum_{k\geq1}ka_k^2.
\end{align*}
By Parseval's identity and $C_0^\theta\equiv1$, $\Var(f(Y))=\sum_{k\geq1}a_k^2$. Consequently,
\begin{align*}
\sum_{k\geq1}ka_k^2 = \sum_{k=1}^Dka_k^2+\sum_{k>D}ka_k^2 \leq D\Var(f(Y))+\sum_{k>D}ka_k^2,
\end{align*}
completing the proof.
\end{proof}

\section{Compound regret of Robbins' estimator}
\label{section:Robbins_Compound_Regret}

Fix $M>0$ and $\theta^n\in[0,M]^n$, and let $Y_i\sim\Poi(\theta_i)$ independently. Write
\begin{align*}
N(y):=N_{Y^n}(y)=\sum_{i=1}^n\bm{1}_{\{Y_i=y\}}, \qquad G_n:=\frac1n\sum_{i=1}^n\delta_{\theta_i}.
\end{align*}
Robbins' classical estimator is
\begin{align}\label{eq:robbins_def}
\widehat\theta_i^{\Rob,n} := (Y_i+1)\frac{N(Y_i+1)}{N(Y_i)}, \qquad i=1,\ldots,n,
\end{align}
which is almost surely well-defined as $N(Y_i) \geq 1$.

\begin{thm}\label{thm:compound_robbins}
There exist constants $C_M>0$ and $n_0(M)>0$ such that, for all $n\geq n_0(M)$,
\begin{align}\label{eq:regret}
\sup_{\theta^n\in[0,M]^n} \TotReg(\widehat\theta^{\Rob,n};\theta^n) \leq \frac{C_M}{n} \Big(\frac{\log n}{\log\log n}\Big)^2.
\end{align}
\end{thm}


The rest of the section is devoted to the proof of Theorem \ref{thm:compound_robbins}. It will be helpful to extend (\ref{eq:robbins_def}) to every $y\in\bN$ by setting
\begin{align*}
\widehat f^{\Rob}(y;Y^n):=
\begin{cases}
(y+1)N(y+1)/N(y), & N(y)>0,\\
M, & N(y)=0,\ N(y+1)>0,\\
0, & N(y)=N(y+1)=0.
\end{cases}
\end{align*}
This agrees with Robbins' rule $\widehat f^{\Rob}$ of (\ref{eq:robbins_intro}) on $S$ (in particular, $\widehat\theta^{\Rob,n}_i = \widehat f^{\Rob}(Y_i;Y^n)$), and differs from the unstructured SURE estimator $\widehat f^{\Rob,M}$, which is also capped at $M$ on $S$. For the rest of the proof, it suffices to consider the case $\theta^n \neq 0$ so that $f_{G_n}(y)>0$ for every $y\in\bN$, because otherwise $\widehat\theta^{\Rob,n} = 0$ and $\theta_{G_n}(\cdot) \equiv 0$, so (\ref{eq:regret}) is immediate.

\subsection{Basic inequality}

Consider the data-dependent class
\begin{align*}
\mathcal H(Y^n):= \Big\{ h:\bN\to\R_+:
h(y)\leq M\ \text{whenever }N(y)=0,\ N(y+1)>0 \Big\}.
\end{align*}
We note that the only difference between $\cH(Y^n)$ and $\cF^{\Rob,M}$ of (\ref{eq:robbins_class}) is that the former only imposes a constraint on unobserved counts (i.e., $N(y)$ = 0 and $N(y+1) > 0$), while the constraint of the latter is global. Consequently, following the discussion of unstructured SURE subsequent to \eqref{eq:sure_equivalent}, $\widehat f^{\Rob}(\cdot;Y^n)$ minimizes the SURE objective (\ref{eq:SURE_def}) over $\mathcal H(Y^n)$. Since $0\leq\theta_{G_n}\leq M$, we have $\theta_{G_n}\in\mathcal H(Y^n)$, and hence
\begin{align}\label{eq:min-def}
\SURE(\widehat f^{\Rob}(\cdot;Y^n)) \leq \SURE(\theta_{G_n}).
\end{align}

For $Y_i\geq1$, let
\begin{align*}
Y^n_{-1,i} := (Y_1,\ldots,Y_{i-1},Y_i-1,Y_{i+1},\ldots,Y_n).
\end{align*}
Applying the Poisson integration-by-parts identity conditionally on $\{Y_j\}_{j\neq i}$, we have
\begin{align*}
\E[\theta_i\widehat f^{\Rob}(Y_i;Y^n)] = \E[Y_i\widehat f^{\Rob}(Y_i-1;Y^n_{-1,i})],
\end{align*}
where the integrand on the right is defined to be zero when $Y_i=0$. Applying the same identity to $\theta_{G_n}$ and using (\ref{eq:min-def}), we obtain
\begin{align}\label{eq:basic_ineq}
\TotReg(\widehat\theta^{\Rob,n};\theta^n) &= \frac{1}{n}\sum_{i=1}^n \E\Big[\widehat f^{\Rob}(Y_i;Y^n)^2 - \theta_{G_n}(Y_i)^2 - 2\theta_i \widehat f^{\Rob}(Y_i;Y^n) + 2\theta_i\theta_{G_n}(Y_i)\Big] \nonumber\\
&= \frac1n\sum_{i=1}^n \E\Big[2Y_i\big(\theta_{G_n}(Y_i-1) - \widehat f^{\Rob}(Y_i-1;Y^n_{-1,i})\big) + \widehat f^{\Rob}(Y_i;Y^n)^2-\theta_{G_n}(Y_i)^2 \Big]\nonumber\\
&\leq \frac2n\sum_{i=1}^n \E\Big[Y_i\big(\widehat f^{\Rob}(Y_i-1;Y^n) - \widehat f^{\Rob}(Y_i-1;Y^n_{-1,i}) \big) \Big].
\end{align}
Thus, it remains to control how $\widehat f^{\Rob}(\cdot;Y^n)$ changes with the data, when a single count $Y_i$ is decreased by one.

\subsection{Sensitivity analysis}

On the event $\{Y_i=y\}$, for $y\geq1$ and $N(y-1)>0$,
\begin{align*}
\widehat f^{\Rob}(y-1;Y^n)-\widehat f^{\Rob}(y-1;Y^n_{-1,i}) = y\Big(\frac{N(y)}{N(y-1)} - \frac{N(y)-1}{N(y-1)+1}\Big) = y\frac{N(y)+N(y-1)}{N(y-1)(N(y-1)+1)}.
\end{align*}
If $N(y-1)=0$, then $\widehat f^{\Rob}(y-1;Y^n) = M$, and the difference equals $M-y(N(y)-1) \leq M$. Let $p_i(y):=\Poi(y;\theta_i)$, and
\begin{align*}
N_{-i}(y) := \sum_{j\neq i}\bm{1}_{Y_j=y}, \qquad N_{-(i,j)}(y):= \sum_{k\notin\{i,j\}}\bm{1}_{Y_k=y}.
\end{align*}
On the event $\{Y_i=y\}$ with $y\geq1$, we have $N(y)=N_{-i}(y)+1$ and $N(y-1)=N_{-i}(y-1)$, and hence
\begin{align*}
&\widehat f^{\Rob}(y-1;Y^n)-\widehat f^{\Rob}(y-1;Y^n_{-1,i})\\
&\quad = y\frac{N(y)+N(y-1)}{N(y-1)(N(y-1)+1)}\bm{1}_{N(y-1) > 0} + \big(M - y(N(y) - 1)\big)\bm{1}_{N(y-1) = 0}\\
&\quad\leq y\frac{N_{-i}(y)+1+N_{-i}(y-1)}{N_{-i}(y-1)(N_{-i}(y-1)+1)}\bm{1}_{N_{-i}(y-1) > 0} + M\bm{1}_{N_{-i}(y-1) = 0}\\
&\quad\overset{(\ast)}{\leq} 2y\frac{N_{-i}(y)+1+N_{-i}(y-1)}{(N_{-i}(y-1)+1)^2} + M\bm{1}_{N_{-i}(y-1) = 0}\\
&\quad= 2y\frac{N_{-i}(y)}{(N_{-i}(y-1)+1)^2} + 2y\frac{1}{N_{-i}(y-1)+1} + M\bm{1}_{N_{-i}(y-1) = 0},
\end{align*}
where in $(\ast)$ we used $1/[m(m+1)]\leq2/(m+1)^2$
for integers $m\geq1$, and then dropped the indicator
$\bm{1}_{N_{-i}(y-1)>0}$. Together with (\ref{eq:basic_ineq}), we have
\begin{align}\label{eq:target}
\TotReg(\widehat\theta^{\Rob,n};\theta^n) \leq 4\cdot(I) + 4\cdot(\II) + 2M \cdot (\III),
\end{align}
where
\begin{align*}
(I) &:= \sum_{y\geq1}\frac{y^2}{n}\sum_{i=1}^n p_i(y)\E\Big[\frac1{N_{-i}(y-1)+1}\Big],\\
(\II) &:= \sum_{y\geq1}\frac{y^2}{n}\sum_{i=1}^n p_i(y)\E\Big[\frac{N_{-i}(y)}{(N_{-i}(y-1)+1)^2}\Big],\\
(\III) &:= \sum_{y\geq1}\frac yn\sum_{i=1}^n p_i(y)\P\big(N_{-i}(y-1)=0\big).
\end{align*}

\paragraph{Bound of ($I$).} We need the following elementary bounds.

\begin{lemma}\label{lem:robbins-inverse-moments}
Let $S$ be a sum of independent Bernoulli random variables and let $\mu=\E[S]$. There exists a universal constant $K>0$ such that
\begin{align*}
\E\Big[\frac1{S+1}\Big] \leq \frac K{1+\mu}, \qquad \E\Big[\frac1{(S+1)^2}\Big] \leq \frac K{(1+\mu)^2}, \qquad \P(S=0)\leq\frac1{1+\mu}.
\end{align*}
\end{lemma}

\begin{proof}
For $0\leq t\leq1$, independence gives
\begin{align*}
\E[t^S] = \prod_j(1-p_j+p_jt) \leq \exp\big(-\mu(1-t)\big).
\end{align*}
Consequently, for $\mu \geq 0$,
\begin{align*}
\E\Big[\frac1{S+1}\Big] &= \int_0^1\E[t^S]\d t \leq\min\{1,\mu^{-1}\},\\
\E\Big[\frac1{(S+1)^2}\Big] &\leq 2\E\Big[\frac1{(S+1)(S+2)}\Big] = 2\int_0^1(1-t)\E[t^S]\d t \leq \min\{1,2\mu^{-2}\}.
\end{align*}
Finally, $\P(S=0)\leq e^{-\mu}\leq(1+\mu)^{-1}$, completing the proof.
\end{proof}

Since
\begin{align}\label{eq:f_identity}
1 + nf_{G_n}(y-1) =1+\E[N_{-i}(y-1)]+p_i(y-1) \leq 2(1+\E[N_{-i}(y-1)]),
\end{align}
Lemma \ref{lem:robbins-inverse-moments} gives $\E\big[\frac1{N_{-i}(y-1)+1}\big]
\leq \frac{2K}{1+nf_{G_n}(y-1)}$, and hence
\begin{align*}
(I) \leq 2K\sum_{y\geq1} \frac{y^2f_{G_n}(y)}{1+nf_{G_n}(y-1)}.
\end{align*}

Set $y_{\max}:= \lceil\frac{8\log n}{\log\log n}\rceil$. We claim that, for all sufficiently large $n$ depending on $M$,
\begin{align}\label{eq:Robbins-Poisson-tail}
\sum_{y>y_{\max}}y^2f_{G_n}(y)\leq n^{-3}.
\end{align}
Indeed, let $Z\sim\Poi(M)$. Since $\theta_i\leq M$, stochastic domination gives
\begin{align*}
\sum_{y>y_{\max}}y^2f_{G_n}(y) \leq \E[Z^2\bm{1}_{\{Z>y_{\max}\}}] \overset{(\ast)}{=} M^2\P(Z\geq y_{\max}-1) + M\P(Z\geq y_{\max}) \leq (M^2+M)\P(Z\geq y_{\max}-1),
\end{align*}
where $(\ast)$ follows by the fact that $\E[Z(Z-1)\bm{1}_{Z> k}] = M^2\P(Z\geq k-1)$ and $\E[Z\bm{1}_{Z> k}] = M\P(Z\geq k)$. By the Chernoff bound, we have $\P(Z\geq y_{\max}-1) \leq n^{-7/2}$. Since $(M^2+M)n^{-7/2}\leq n^{-3}$ for sufficiently large $n$, this proves \eqref{eq:Robbins-Poisson-tail}.

Finally, using $yf_{G_n}(y)/f_{G_n}(y-1) = \theta_{G_n}(y-1)\leq M$, we have
\begin{align}\label{eq:A-bound}
(I) \leq \frac{2K}{n}\sum_{y=1}^{y_{\max}}y\theta_{G_n}(y-1) + 2K\sum_{y>y_{\max}}y^2f_{G_n}(y) \leq \frac{KM y_{\max}(y_{\max}+1)}{n} + 2Kn^{-3}.
\end{align}

\paragraph{Bound of ($\II$).} We start by noting that
\begin{align*}
\E\Big[\frac{N_{-i}(y)}{(N_{-i}(y-1)+1)^2}\Big] = \sum_{j\neq i} \E\Big[\frac{\bm{1}_{\{Y_j=y\}}}{(N_{-(i,j)}(y-1)+\bm{1}_{\{Y_j=y-1\}}+1)^2}\Big] =
\sum_{j\neq i}p_j(y)\E\Big[\frac1{(N_{-(i,j)}(y-1)+1)^2}\Big],
\end{align*}
where the last step holds since $Y_j=y$ forces $\bm{1}_{\{Y_j=y-1\}}=0$, and $Y_j$ is independent of $N_{-(i,j)}(y-1)$. Since
\begin{align*}
1+nf_{G_n}(y-1) = 1+\E[N_{-(i,j)}(y-1)]+p_i(y-1) + p_j(y-1)\leq 3(1+\E[N_{-(i,j)}(y-1)]),
\end{align*}
Lemma \ref{lem:robbins-inverse-moments} yields
\begin{align*}
\E\Big[\frac{N_{-i}(y)}{(N_{-i}(y-1)+1)^2}\Big]\leq\frac{9Kn f_{G_n}(y)}
{(1+nf_{G_n}(y-1))^2}.
\end{align*}
Consequently,
\begin{align*}
(\II) \leq 9Kn\sum_{y\geq1} \frac{y^2f_{G_n}(y)^2}{(1+nf_{G_n}(y-1))^2} \leq \frac{9K}{n}\sum_{y=1}^{y_{\max}}\theta_{G_n}(y-1)^2 + 9Kn\sum_{y>y_{\max}}y^2f_{G_n}(y)^2 \leq \frac{9KM^2y_{\max}}{n} +9Kn^{-2}.
\end{align*}

\paragraph{Bound of ($\III$).} By (\ref{eq:f_identity}) and Lemma \ref{lem:robbins-inverse-moments}, we have
\begin{align*}
\P(N_{-i}(y-1)=0) \leq \frac{1}{1+\E[N_{-i}(y-1)]} \leq \frac{2}{1+nf_{G_n}(y-1)}.
\end{align*}
Consequently, using
$yf_{G_n}(y)/f_{G_n}(y-1)
=\theta_{G_n}(y-1)\leq M$
and \eqref{eq:Robbins-Poisson-tail}, we obtain
\begin{align*}
(\III) \leq 2\sum_{y\geq1}
\frac{yf_{G_n}(y)}{1+nf_{G_n}(y-1)} \leq \frac{2}{n}\sum_{y=1}^{y_{\max}} \theta_{G_n}(y-1) + 2\sum_{y>y_{\max}}yf_{G_n}(y) \leq \frac{2My_{\max}}{n}+2n^{-3}.
\end{align*}

Plugging the bounds of $(I),(\II),(\III)$ into (\ref{eq:target}), we have
\begin{align*}
\TotReg(\widehat\theta^{\Rob,n};\theta^n) \leq C\Big(\frac{y_{\max}^2 + y_{\max}}{n} + n^{-2}\Big)
\end{align*}
for some $C = C(M) > 0$. Since  $y_{\max}\asymp\log n/\log\log n$, this proves (\ref{eq:regret}) uniformly over $\theta^n\in[0,M]^n$.

\section{Proofs of Corollaries \ref{cor:light-EB-examples} and \ref{cor:light-comp-examples}}\label{sec:light-cor-proofs}

We first record a deterministic envelope for an approximate monotone minimizer $\widetilde f^{\mono}$ of (\ref{eq:erm_obj}). Write $A_n:=\max_{i\in[n]}Y_i$ and
$h:=(\widetilde f^{\mono}-A_n)_+$. Since
$\widetilde f^{\mono}\wedge A_n\in\cF^{\mono}$, (\ref{eq:erm_obj}) gives
\begin{align*}
\eta_n &\geq \SURE(\widetilde f^{\mono})
-\SURE(\widetilde f^{\mono}\wedge A_n) =\frac1n\sum_{i=1}^n
\Big[h(Y_i)^2+2A_nh(Y_i)-2Y_ih(Y_i-1)\Big]\\
&\overset{(\ast)}{\geq} \frac{1}{n}\sum_{i=1}^nh(Y_i)^2 \geq \frac{h(A_n)^2}{n},
\end{align*}
where the term involving $h(Y_i-1)$ is zero when $Y_i=0$, and $(\ast)$ uses $Y_i\leq A_n$ and monotonicity of $h$. By the post-processing rule (\ref{eq:extension}), it follows that
\begin{align}\label{eq:mono-approx-envelope}
\pnorm{\widehat f^{\mono}}{\infty} = \widetilde f^{\mono}(A_n) \leq A_n+\sqrt{n\eta_n} = A_n+n^{-1}.
\end{align}
We prove the two corollaries together. Let $G$ stand for $G_\star$ in the EB setting and $G_n$ in the compound setting. For $0<\delta<1$, let $L=\log(n/\delta)$ and recall that $K_n=C_0\log n$. We use the following levels in Theorems~\ref{thm:eb_light} and~\ref{thm:comp_light}, where $C_M$ and $C_s>C_0$ are sufficiently large constants depending only on $M$ and $s$, respectively.
\begin{center}
\begin{tabular}{@{}llccc@{}}
\toprule
EB and compound classes & Fitting class $\cF$ & $\theta_{\max}$ & $y_{\max}$ & $f_{\max}$\\
\midrule
$\cP([0,M])$, $\Theta_M^n$ & $\cF^{\Rob,K}$, $\cF^{\Bayes,K}$ & $M$ & $C_M L/\log L$ & $K$\\
$(0<\delta<1)$ & $\cF^{\mono}$ & $M$ & $C_M L/\log L$ & $y_{\max}$\\
\addlinespace
$\cG_{\subExp(s)}$, $\Theta_{\subExp(s)}^n$ & $\cF^{\Rob,K_n}$, $\cF^{\Bayes,K_n}$ & $K_n$ & $C_s L$ & $K_n$\\
$(n^{-2}\leq\delta<1)$ & $\cF^{\mono}$ & $C_0 L$ & $C_s L$ & $y_{\max}$\\
\bottomrule
\end{tabular}
\end{center}

The unstructured and Bayes-form estimators are bounded by $K$ or $K_n$ as indicated in the table. For the monotone estimator, \eqref{eq:mono-approx-envelope} and a union bound give in both settings
\begin{align*}
\P\big(\pnorm{\widehat f^{\mono}}{\infty}>y_{\max}\big)
\leq \P(A_n>y_{\max}-1)
\leq n\P_G(Y>y_{\max}-1).
\end{align*}
Thus for the last two conditions in \eqref{eq:number_condition} and \eqref{eq:comp-light-conditions}, it suffices to show that $\P_G(Y>y_{\max}-1)\leq \delta/(6n^2)$.

Let $Z$ denote the left side of \eqref{eq:light_EB_hp} or \eqref{eq:comp-light-regret}, so that $\E[Z]$ is the corresponding regret. Writing $Q(\delta):=\inf\{z\geq0:\P(Z>z)\leq\delta\}$ for the upper quantile of $Z_+$, we have
\begin{align*}
\E[Z]\leq \E[Z_+]=\int_0^1 Q(\delta)\,\d\delta.
\end{align*}

\subsection{Compactly supported classes}

Suppose that $G$ is supported on $[0,M]$. Then $\theta_{\max}=M$ and the Bayes rule belongs to all three fitting classes since $K\geq M$. For $y\geq M$, the Poisson Chernoff bound gives
\begin{align}\label{eq:poisson_chernoff}
\P_G(Y\geq y)\leq \P\big(\Poi(M)\geq y\big)\leq \exp\Big(-y\log\frac{y}{eM}\Big).
\end{align}
Taking $y_{\max}=C_M L/\log L$ with $C_M$ sufficiently large gives $\P_G(Y>y_{\max}-1)\leq e^{-3L}\leq\delta/(6n^2)$ for all $0<\delta<1$ and all sufficiently large $n$.

For $\delta=e^{-t}$ we have $L=\log n+t$ and $L/\log L\leq(1+t)\log n/\log\log n$. Substituting the first two rows of the table into \eqref{eq:light_EB_hp} and \eqref{eq:comp-light-regret} gives, for every $t>0$,
\begin{align*}
Q(e^{-t})\leq \frac{C(1+t)^3}{n}
\begin{cases}
\big(\frac{\log n}{\log\log n}\vee K\big)^2, & \cF^{\Rob,K},\ \cF^{\Bayes,K},\\
\big(\frac{\log n}{\log\log n}\big)^2, & \cF^{\mono}.
\end{cases}
\end{align*}
Integrating over the full range of $\delta$ and using
\begin{align*}
\int_0^1 Q(\delta)\,\d\delta=\int_0^\infty Q(e^{-t})e^{-t}\,\d t
\end{align*}
gives the first claim of each corollary.

\subsection{Subexponential classes}

Suppose that $G\in\cG_{\subExp(s)}$. We first take $n^{-2}\leq\delta<1$, so that $\log n\leq L\leq 3\log n$. In the last two rows of the table, $\theta_{\max}\geq K_n=C_0\log n$. For sufficiently large $C_0=C_0(s)$,
\begin{align*}
\P_G(\theta>\theta_{\max})\leq\P_G(\theta>K_n)\leq 2e^{-K_n/s}\leq n^{-4}\leq\frac{\delta}{6n}.
\end{align*}
In the compound setting this implies $\max_i\theta_i\leq K_n$ since $G_n$ assigns mass at least $1/n$ to each $\theta_i$. Thus $\theta_{G_n}$ belongs to all three fitting classes. In the EB setting, $\theta_{\bar G_\star}$ belongs to the corresponding fitting class, and integrating the subexponential tail gives
\begin{align*}
\E_{G_\star}\big[\theta^2\bm{1}_{\theta>\theta_{\max}}\big]
\leq 2e^{-K_n/s}\big(K_n^2+2sK_n+2s^2\big)\leq Cn^{-2}.
\end{align*}

For $y>0$, the Poisson Chernoff bound gives
\begin{align}\label{eq:example-light-ymax}
\P_G(Y\geq y)\leq \P_G(\theta>y/2)+\P\big(\Poi(y/2)\geq y\big)
\leq 2e^{-y/(2s)}+e^{-(\log 2-1/2)y}.
\end{align}
Thus $y_{\max}=C_s L$ with $C_s$ sufficiently large gives $\P_G(Y>y_{\max}-1)\leq e^{-3L}\leq\delta/(6n^2)$ for every $0<\delta<1$. For $n^{-2}\leq\delta<1$, \eqref{eq:light_EB_hp} and \eqref{eq:comp-light-regret} give $Q(\delta)\leq CL^3/n\leq C'\log^3 n/n$, so
\begin{align*}
\int_{n^{-2}}^1 Q(\delta)\,\d\delta\leq C\frac{\log^3 n}{n}.
\end{align*}

For $0<\delta<n^{-2}$, the same count bound and $K_n\leq y_{\max}$ give $\P(\pnorm{\widehat f}{\infty}>y_{\max})\leq\delta$ for all three estimators. In both settings $Z_+\leq\pnorm{\widehat f}{\infty}^2+\E_G[\theta^2]$, by Jensen's inequality in the EB setting and by dropping the oracle loss in the compound setting. Since $\E_G[\theta^2]\leq 4s^2$, we obtain $Q(\delta)\leq C\log^2(n/\delta)$ and hence
\begin{align*}
\int_0^{n^{-2}}Q(\delta)\,\d\delta
\leq C\int_0^{n^{-2}}\log^2(n/\delta)\,\d\delta
=\frac{C}{n^2}\int_0^\infty(3\log n+t)^2e^{-t}\,\d t
\leq C'\frac{\log^2 n}{n^2}.
\end{align*}
Combining the two integrals proves the second claim of each corollary. \qed

\section{Details of the numerical experiments}\label{app:exp_details}

\subsection{Wasserstein--Fisher--Rao gradient descent}\label{app:exp_algorithm}

Recall from Section~\ref{sec:exp_algorithm} that $A_n=\max_{i\in[n]}Y_i$ and $\cL(G)=\SURE(\theta_G(\cdot;\rho))$, and let $\Poi(y;\theta):=e^{-\theta}\theta^y/y!$. For $G\in\cP([0,A_n])$ and $\theta\in[0,A_n]$, define
\begin{align}\label{eq:exp_fv}
\Psi_G(\theta):=\frac2n\sum_{y=0}^{A_n}\Big(N_{Y^n}(y)\theta_G(y;\rho)-(y+1)N_{Y^n}(y+1)\Big)\frac{\Poi(y;\theta)}{f_G(y)+\rho}\big(\theta-\theta_G(y;\rho)\big).
\end{align}
By \eqref{eq:sure_equivalent}, this is the first variation of $\cL$ at $G$, in the sense that
\begin{align*}
\frac{\d}{\d\varepsilon}\cL\big((1-\varepsilon)G+\varepsilon\delta_\theta\big)\Big|_{\varepsilon=0}=\Psi_G(\theta)-\int\Psi_G\,\d G.
\end{align*}
For $G=\sum_jq_j\delta_{u_j}$, the Wasserstein--Fisher--Rao gradient flow of $\cL$ \cite{chizat2018interpolating,yan2024learning} is
\begin{align}\label{eq:exp_flow}
\dot u_j=-\Psi_G'(u_j),\qquad \dot q_j=-\frac{q_j}{\bar Y}\Big(\Psi_G(u_j)-\int\Psi_G\,\d G\Big),
\end{align}
where the factor $\bar Y:=n^{-1}\sum_{i=1}^nY_i$ makes the step size independent of the scale of the counts. Algorithm~\ref{alg:wfr} discretizes \eqref{eq:exp_flow}, and differs from \cite[Algorithm~1]{yan2024learning} in three ways: (i) the weights are updated by an entropic mirror step \cite{beck2003mirror}; (ii) the step size $h$ is chosen by backtracking and capped so that $h\max_j|\Psi_G(u_j)|\leq\bar Y$, which prevents a single step from making some weights numerically zero on heavy-tailed data; (iii) since the flow \eqref{eq:exp_flow} cannot place mass where $G$ has no atom, every $50$ iterations an atom is added at a minimizer $\theta^\star$ of $\Psi_G$ over $[0,A_n]$, as in the vertex direction method for the NPMLE \cite{simar1976maximum,bohning1982convergence}, which decreases $\cL$ whenever $\Psi_G(\theta^\star)<\int\Psi_G\,\d G$.

\begin{algorithm}[!htbp]
\caption{Wasserstein--Fisher--Rao (WFR) algorithm for the Bayes-form SURE estimator}\label{alg:wfr}
\begin{algorithmic}[1]
\Require $T=2000$, $\rho=n^{-2}$; \ $u_j\gets A_n(j-1)/99$ and $q_j\gets1/100$ for $j=1,\ldots,100$; \ $h\gets1$
\For{$s=1,\dots,T$}
  \State $h\gets\min\big\{h,\ \bar Y/\max_j|\Psi_G(u_j)|\big\}$
  \Repeat \ (at most $40$ times; otherwise stop)
    \State $u'_j\gets\Pi_{[0,A_n]}\big(u_j-h\Psi'_G(u_j)\big)$, where $\Pi_{[0,A_n]}$ is the projection onto $[0,A_n]$
    \State $q'_j\propto q_j\exp\big\{-h\Psi_{\widetilde G}(u'_j)/\bar Y\big\}$, where $\widetilde G=\sum_jq_j\delta_{u'_j}$; \ $G'\gets\sum_jq'_j\delta_{u'_j}$
    \State \textbf{if} $\cL(G')>\cL(G)$ \textbf{then} $h\gets h/2$
  \Until{$\cL(G')\le\cL(G)$}
  \State $G\gets G'$, \ $h\gets\min\{1.5h,1\}$
  \If{($s\equiv0\bmod 50$ or $s$ is the last iteration) and $\int\Psi_G\,\d G-\min_{[0,A_n]}\Psi_G>10^{-9}\bar Y$}
    \State $\theta^\star\gets\argmin_{[0,A_n]}\Psi_G$; \ $G\gets(1-\eps)G+\eps\delta_{\theta^\star}$, where $\eps=2^{-k}$ for the smallest $k\in\{1,\dots,40\}$ such that $\cL$ decreases (if any)
  \EndIf
\EndFor
\State \Return $\theta_G(\cdot;\rho)$
\end{algorithmic}
\end{algorithm}

Since $\cL$ is not convex, Algorithm~\ref{alg:wfr} need not return a minimizer of $\cL$, and we check its output in two ways. First, every minimizer $G$ of $\cL$ over $\cP([0,A_n])$ satisfies the first-order condition $\kappa(G)=0$, where
\begin{align*}
\kappa(G):=\int\Psi_G\,\d G-\min_{\theta\in[0,A_n]}\Psi_G(\theta)\geq0
\end{align*}
is the quantity in line~9 of Algorithm~\ref{alg:wfr}. At $n=6400$, the output $G$ satisfies $\kappa(G)\leq10^{-3}\bar Y$ on $1198$ of the $1200$ samples from the six light-tailed priors of Section~\ref{sec:exp_classes}, whereas $\kappa(G)>10^{-3}\bar Y$ on $94\%$ of the Pareto samples and $79\%$ of the log-normal samples. Second, for these two priors, running $10^4$ iterations decreases $\cL$ further on $97$ to $99\%$ of the samples but increases the mean regret by $3.5\%$ and $1.1\%$, respectively. For these two priors, the Bayes-form SURE estimator in Section~\ref{sec:exp_classes} is therefore the output of Algorithm~\ref{alg:wfr} after $T=2000$ iterations and not a minimizer of $\cL$, and running the algorithm longer does not close the gap to the NPMLE in Table~\ref{tab:exp_classes}.

\subsection{Comparison with other solvers}\label{app:exp_checks}

\paragraph{The NPMLE.}
We apply Algorithm~\ref{alg:wfr} to the negative log-likelihood $-\frac1n\sum_{i=1}^n\log f_G(Y_i)$, whose first variation is $\Psi_G(\theta)=1-n^{-1}\sum_{i=1}^n\Poi(Y_i;\theta)/f_G(Y_i)$, with two changes: the transport step is preconditioned by the Fisher information $1/\theta$ of $\Poi(\theta)$, that is, $\dot u_j=-u_j\Psi_G'(u_j)$, and $\bar Y$ is replaced by $1$. All results for the NPMLE in the tables and figures of the main text are computed in this way. As a check, we also computed the NPMLE by the fully corrective Frank--Wolfe solver of \cite{han2025besting}, with the default parameters of its implementation, on ten independent samples $Y^n$ from each of the eight priors of Section~\ref{sec:exp_classes} at $n=6400$. Algorithm~\ref{alg:wfr} reaches a higher likelihood on all $80$ samples, whereas Frank--Wolfe is faster, with a median running time of $0.02$ to $0.18$\,s per sample against $1.1$ to $4.3$\,s. The higher likelihood does not give a smaller regret: in the simulations of Section~\ref{sec:exp_classes}, the Frank--Wolfe fit has $22$ to $24\%$ less regret on the uniform and gamma priors, and about the same regret on the others. At the sample sizes of Table~\ref{tab:exp_uniform}, however, the Frank--Wolfe fit no longer approximates the NPMLE well, and its $n\cdot\Reg$ grows like $M^{2.63}$ ($49.7$, $167$, $1110$ and $11500$ for $M=8$, $16$, $32$ and $64$).

\paragraph{SURE-PM.}
SURE-PM \cite{ghosh2025stein} is the counterpart of the Bayes-form SURE estimator in the Gaussian model, which minimizes the Gaussian SURE over posterior mean by Adam, with the prior represented by atoms and softmax-parametrized weights. We apply the same optimizer to $\cL$ and compare it with Algorithm~\ref{alg:wfr} at $n=6400$. On the light-tailed priors (medians over five samples per prior), Algorithm~\ref{alg:wfr} reaches the value of the best of $2000$ Adam iterates after $0.04$ to $0.25$\,s, which is $2$ to $20\%$ of the running time of SURE-PM. On the heavy-tailed priors it is slower: it reaches the value of SURE-PM on $7$ of $10$ samples, after a median of $3.4$\,s against $1.5$ to $1.6$\,s for SURE-PM.

\subsection{Details of the NBA analysis}\label{app:exp_other}

\paragraph{Data.}
In each season and at each split, we keep the players with at least $30$ minutes before the split and $100$ minutes after it, which leaves $n$ between $319$ and $414$. Minutes are measured in units of $36$. Points are estimated by $2\widehat\theta^{\mathrm{2PM}}+3\widehat\theta^{\mathrm{3PM}}+\widehat\theta^{\mathrm{FTM}}$, from separate fits for two-pointers, three-pointers and free throws.

\paragraph{Models.}
The gamma regression takes $\theta_i\sim\mathrm{Gamma}$ with shape $a$ and mean $\mu_i=e^{b_0}m_i^{b_1}$, whose Bayes rule is $f(y;m_i)=(y+a)/(1+a/\mu_i)$; the gamma model without minutes is the case $b_1=0$. Its likelihood fit is the negative binomial regression MLE, and its SURE fit minimizes
\begin{align}\label{eq:nba_sure}
\frac1n\sum_{i=1}^n\Big[f(X_i;m_i)^2-2X_if(X_i-1;m_i)\Big]
\end{align}
over $(a,b_0,b_1)$ by Adam. The nonparametric model with minutes takes $X_i\mid\lambda_i\sim\Poi(m_i\lambda_i)$ with $\lambda_i\sim G$, whose Bayes rule is $f(y;m)=(y+1)f_G(y+1;m)/f_G(y;m)$ with $f_G(y;m)=\int\Poi(y;m\lambda)\,G(\d\lambda)$. Its SURE fit minimizes \eqref{eq:nba_sure} over $G$ by Algorithm~\ref{alg:wfr}, with the rule regularized by $\rho=n^{-2}$ as in \eqref{eq:reg_bayes_rule}, and its likelihood fit is computed by EM on a grid of $300$ points, without regularization.

\begin{figure}[!htbp]
\centering
\includegraphics[width=\linewidth]{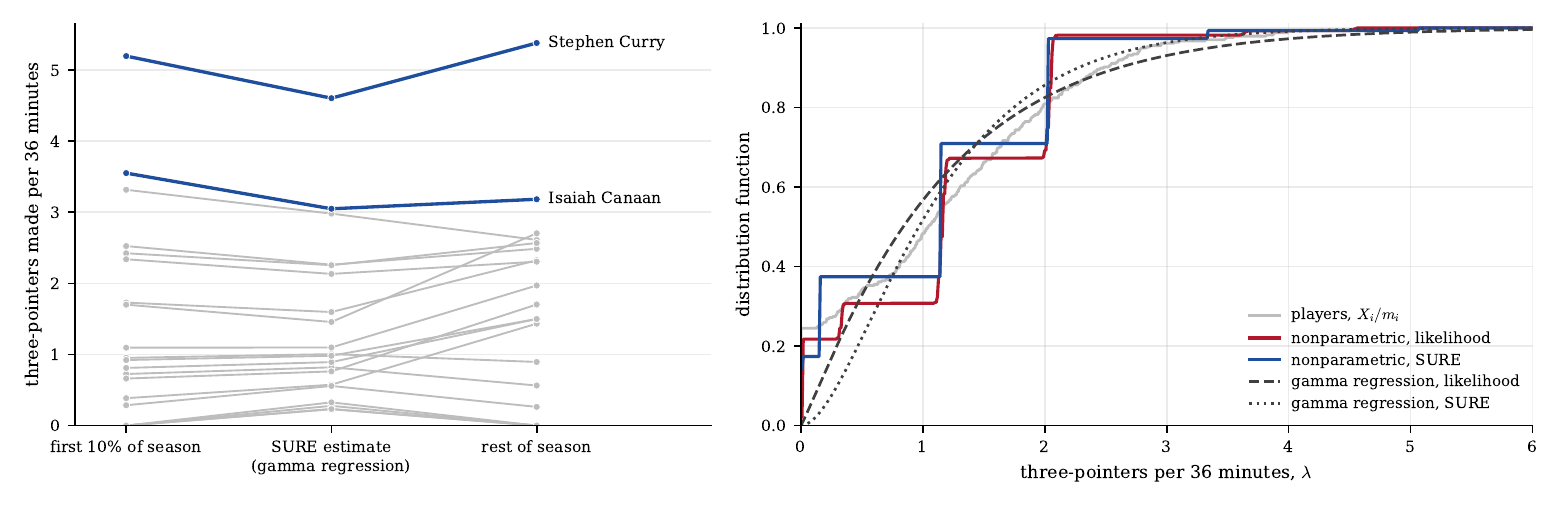}
\caption{Three-pointers in 2015--16, first $10\%$ of the season. Left: early rate, SURE gamma-regression estimate and rest-of-season rate (per $36$ minutes) for $20$ random players, with Stephen Curry in place of the last. Right: distribution functions of the rate per $36$ minutes estimated by the two models with minutes, each fitted by likelihood and by SURE (the gamma regressions at the median minutes), and the empirical distribution of $X_i/m_i$.}
\label{fig:exp_nba_season}
\end{figure}

None of the three models that restrict the prior is exactly right. Better shooters play more minutes: the correlation between the per-minute field-goal rate and the minutes played is about $0.4$, which the nonparametric model with minutes rules out. Moreover, many players rarely shoot threes, and the gamma regression puts much less mass near zero than the nonparametric fits (Figure~\ref{fig:exp_nba_season}, right): in each of the $42$ datasets ($14$ seasons and $3$ splits), its likelihood fit predicts $4$ to $9$ percentage points fewer players without a three before the split than are observed.

\paragraph{Results.}
Table~\ref{tab:exp_nba} gives the gains behind Figure~\ref{fig:exp_nba_pairs}. The largest gains over the MLE come from using the minutes: after $10\%$ of the season, the best model with minutes removes $20$ to $24\%$ of the error of the MLE, and the models without minutes at most $10.1\%$. Without minutes, both nonparametric fits are worse than the MLE once half of the season is observed, and on field goals and points already at a quarter. Figure~\ref{fig:exp_nba_season} shows one season in detail: shrinkage brings fewer than half of the players closer to their rest-of-season rate, and its gain comes from a few hot starts that did not last, such as Isaiah Canaan's, while it also pulls down real outliers such as Stephen Curry.

\begin{table}[!htbp]
\centering\small
\caption{NBA: gain over the MLE ($\%$ of its error removed), mean over $14$ seasons. First row: the MLE's estimated MSE. Third line of each block: SURE minus likelihood, with the number of seasons in which SURE was more accurate. Bold: the difference exceeds two standard errors.}
\label{tab:exp_nba}
\setlength{\tabcolsep}{3.5pt}
\resizebox{\linewidth}{!}{%
\begin{tabular}{llrrrrrrrrr}
\toprule
& & \multicolumn{3}{c}{three-pointers} & \multicolumn{3}{c}{field goals} & \multicolumn{3}{c}{points}\\
\cmidrule(lr){3-5}\cmidrule(lr){6-8}\cmidrule(lr){9-11}
& fraction of season observed & $10\%$ & $25\%$ & $50\%$ & $10\%$ & $25\%$ & $50\%$ & $10\%$ & $25\%$ & $50\%$\\
\midrule
\multicolumn{2}{l}{MLE $\widehat\theta_i=X_i$: estimated MSE} & 9.0 & 24.2 & 65.0 & 31.9 & 90.5 & 244.1 & 211.8 & 643.5 & 1824.2 \\
\midrule
\multicolumn{11}{l}{\emph{nonparametric prior, counts only}} \\
& likelihood fit & 9.7 & 0.2 & -3.9 & 0.5 & -4.8 & -6.0 & 1.7 & -4.9 & -3.1 \\
& SURE fit & 8.9 & -0.3 & -4.4 & -0.8 & -6.3 & -6.7 & 1.1 & -5.3 & -3.2 \\
& \quad SURE $-$ likelihood & -0.8\,{\scriptsize(6/14)} & -0.5\,{\scriptsize(6/14)} & -0.5\,{\scriptsize(4/14)} & -1.2\,{\scriptsize(6/14)} & \textbf{-1.5}\,{\scriptsize(2/14)} & -0.6\,{\scriptsize(5/14)} & \textbf{-0.6}\,{\scriptsize(3/14)} & -0.4\,{\scriptsize(6/14)} & -0.1\,{\scriptsize(8/14)} \\
\midrule
\multicolumn{11}{l}{\emph{nonparametric prior, with minutes}} \\
& likelihood fit & 22.6 & 7.9 & 4.0 & 16.7 & 4.3 & -1.4 & 15.5 & 2.2 & 0.6 \\
& SURE fit & 22.4 & 7.4 & 4.0 & 16.3 & 3.8 & -1.8 & 14.1 & 1.6 & 0.9 \\
& \quad SURE $-$ likelihood & -0.2\,{\scriptsize(4/14)} & -0.5\,{\scriptsize(3/14)} & -0.1\,{\scriptsize(5/14)} & -0.4\,{\scriptsize(8/14)} & -0.5\,{\scriptsize(7/14)} & -0.3\,{\scriptsize(5/14)} & \textbf{-1.3}\,{\scriptsize(2/14)} & -0.6\,{\scriptsize(4/14)} & +0.3\,{\scriptsize(9/14)} \\
\midrule
\multicolumn{11}{l}{\emph{gamma prior, counts only}} \\
& likelihood fit & 9.5 & 2.3 & 0.8 & 5.6 & 0.7 & 0.3 & 4.2 & 0.0 & 0.1 \\
& SURE fit & 10.1 & 2.3 & 0.9 & 5.4 & 0.5 & 0.2 & 3.6 & -0.3 & 0.1 \\
& \quad SURE $-$ likelihood & +0.6\,{\scriptsize(10/14)} & -0.0\,{\scriptsize(7/14)} & +0.1\,{\scriptsize(8/14)} & -0.1\,{\scriptsize(6/14)} & \textbf{-0.2}\,{\scriptsize(2/14)} & -0.1\,{\scriptsize(7/14)} & \textbf{-0.6}\,{\scriptsize(4/14)} & -0.3\,{\scriptsize(5/14)} & -0.0\,{\scriptsize(6/14)} \\
\midrule
\multicolumn{11}{l}{\emph{gamma prior, with minutes}} \\
& likelihood fit & 14.9 & 5.6 & 2.1 & 24.4 & 10.8 & 5.6 & 17.5 & 6.2 & 2.9 \\
& SURE fit & 16.4 & 6.7 & 2.7 & 24.0 & 10.8 & 5.6 & 20.2 & 8.3 & 4.1 \\
& \quad SURE $-$ likelihood & \textbf{+1.4}\,{\scriptsize(11/14)} & \textbf{+1.1}\,{\scriptsize(9/14)} & +0.7\,{\scriptsize(10/14)} & \textbf{-0.4}\,{\scriptsize(2/14)} & -0.0\,{\scriptsize(7/14)} & +0.0\,{\scriptsize(6/14)} & \textbf{+2.7}\,{\scriptsize(14/14)} & \textbf{+2.0}\,{\scriptsize(14/14)} & \textbf{+1.2}\,{\scriptsize(14/14)} \\
\bottomrule
\end{tabular}}
\end{table}

\clearpage

\bibliographystyle{alpha}
\bibliography{refs}
\end{document}